\documentclass[bj,authoryear,noshowframe]{imsart}
\usepackage{amsmath,amssymb}
\usepackage{booktabs}
\usepackage{longtable}
\usepackage{graphicx}
\startlocaldefs
\newtheorem{theorem}{Theorem}
\newtheorem{proposition}{Proposition}
\newtheorem{lemma}{Lemma}
\newtheorem{corollary}{Corollary}
\theoremstyle{definition}
\newtheorem{assumption}{Assumption}

\theoremstyle{definition}

\numberwithin{equation}{section}
\newcommand{\R}{\mathbb{R}}
\newcommand{\Prob}{\mathbb{P}}
\newcommand{\E}{\mathbb{E}}

\newcommand{\cR}{\mathcal{R}}
\newcommand{\Hclass}{\mathcal{H}}
\newcommand{\Eclass}{\mathcal{E}}
\newcommand{\cA}{\mathcal{A}}
\newcommand{\cG}{\mathcal{G}}
\newcommand{\Mconst}{8.75}
\newcommand{\benchRatioLarge}{0.85--0.96}
\newcommand{\benchRatioSmall}{1.04--1.36}
\newcommand{\benchReps}{400}
\newcommand{\benchResultSentence}{Decision rule D1 (coverage of $C$ at least 0.85 in all 20 settings within $\cR$) passed: the smallest coverage was 0.917. Decision rule D2 (median length of $C$ at most that of $I$ in at least 14 settings) failed, with 10 of 20 settings and median ratio 1.00. The snooping interval covered as little as 0.930 for Burr with $\rho=-0.5$.}

\newcommand{\coupMaxRatio}{1.13}
\newcommand{\danishC}{$[0.25,\,0.73]$}
\newcommand{\danishCvone}{$[0.51,\,0.93]$}
\newcommand{\danishGH}{84}
\newcommand{\danishHill}{$[0.49,\,0.70]$}
\newcommand{\danishI}{$[0.37,\,0.83]$}
\newcommand{\danishKs}{\{9,18,36,73,147\}}
\newcommand{\danishN}{2167}
\newcommand{\danishOverlap}{$[0.51,\,0.73]$}
\newcommand{\danishSW}{$[0.49,\,0.82]$}
\newcommand{\ellalpha}{2.658}

\newcommand{\limDraws}{1500}
\newcommand{\limRatioMaxC}{2.95}
\newcommand{\limRatioMaxHull}{17202}
\newcommand{\pvCovMax}{0.957}
\newcommand{\pvCovMin}{0.917}
\newcommand{\pvRatioMax}{1.06}
\newcommand{\pvRatioMed}{0.93}
\newcommand{\pvRatioMin}{0.86}
\newcommand{\pvSWmin}{0.127}
\newcommand{\sensChanged}{0}
\newcommand{\sensWorlds}{9600}
\newcommand{\CoverHmax}{2.1}

\newcommand{\HgridCells}{188}
\newcommand{\HgridMax}{33.0}
\newcommand{\HstrongGap}{1.6}
\newcommand{\HweakLen}{31.8--32.4}
\newcommand{\Vlower}{30.44}
\newcommand{\arraylossMax}{1.040}
\newcommand{\arraylossMin}{1.028}
\newcommand{\benchEmptyMax}{0.030}

\newcommand{\rvBCcovMin}{0.91}
\newcommand{\rvBHcovMin}{0.96}
\newcommand{\rvCcovMax}{0.965}
\newcommand{\rvCcovMin}{0.895}
\newcommand{\rvCells}{40}
\newcommand{\rvEmptyMax}{0.035}

\newcommand{\rvFailures}{270}
\newcommand{\rvHcovMax}{0.985}
\newcommand{\rvHcovMin}{0.943}
\newcommand{\rvOutCcov}{0.92--0.95}
\newcommand{\rvRatioMax}{3.3}
\newcommand{\rvRatioMin}{2.8}
\newcommand{\rvReps}{400}
\newcommand{\rvSWcovMinSmall}{0.00}
\newcommand{\rvSWratioBig}{9}
\newcommand{\rvSWratioSmall}{1.4--1.7}
\newcommand{\rvShorterCells}{1}
\newcommand{\rvShorterCond}{8.2}
\newcommand{\rvShorterRatio}{0.85}
\newcommand{\rvStressCcov}{0.69}
\newcommand{\rvStressCond}{65}
\newcommand{\rvStressHcov}{0.94}
\newcommand{\rvStressHmin}{0.915}
\newcommand{\rvValidCells}{20}
\newcommand{\sensKSentence}{With $K=\lfloor n^{e}\rfloor$, $e\in\{0.5,0.65,0.75,0.85\}$ and $n\in\{2000,20000\}$, the coverage of $C$ was between 0.90 and 0.99 in the 16 settings, the smallest at $n=20000$, $e=0.85$, $\rho=-0.5$, where $K^{1/2}(n/K)^{2\rho}=15.2$ and the condition of Theorem~\ref{thm:cov} is far from met; the median length decreased with $K$ roughly as $K^{-1/2}$.}
\newcommand{\sensRSentence}{Widening the range from $[-2,-0.5]$ to $[-4,-0.25]$ multiplied the median length by 1.8--1.9 with coverage at least 0.95; with the range $[-1.1,-0.9]$, which excludes the true $\rho=-0.5$, coverage was 0.87.}
\newcommand{\sensRemSentence}{Adding a third-order term with exponent $1.2\rho$ or $1.5\rho$ and coefficient $1$ or $5$, which violates the remainder exponent $2|\rho|$, gave coverage between 0.92 and 0.97 in 8 settings. The Monte Carlo standard error of a coverage is about 0.019. One family and one value of $\xi$ were used, and these runs do not establish robustness beyond the settings shown.}
\newcommand{\sensReps}{300}

\newcommand{\hoBigCmin}{0.652}
\newcommand{\hoBigTwoMin}{0.963}
\newcommand{\hoCells}{32}
\newcommand{\hoCovMax}{0.983}
\newcommand{\hoCovMin}{0.932}
\newcommand{\hoEmptyMax}{0.022}
\newcommand{\hoRatioMax}{2.16}
\newcommand{\hoRatioMin}{1.97}
\newcommand{\hoReps}{400}
\newcommand{\hoValid}{22}
\newcommand{\priceOne}{7.97}

\newcommand{\priceTwo}{15.95}
\newcommand{\rnCells}{135}
\newcommand{\rnCovFixedBelow}{16}
\newcommand{\rnCovFixedMin}{0.00}
\newcommand{\rnCovHillBelow}{42}
\newcommand{\rnCovHillMin}{0.00}
\newcommand{\rnCovKnownOneBelow}{10}
\newcommand{\rnCovKnownOneMin}{0.36}

\newcommand{\rnCovOneMin}{0.87}
\newcommand{\rnCovSWBelow}{9}

\newcommand{\rnCovTwoMin}{0.89}
\newcommand{\rnEmptyInOne}{0.096}
\newcommand{\rnEmptyInTwo}{0.040}

\newcommand{\rnFreeOneMin}{0.69}
\newcommand{\rnFreeTwoMax}{0.96}
\newcommand{\rnFreeTwoMin}{0.95}

\newcommand{\rnInfTwoSmall}{0.81}
\newcommand{\rnInside}{80}
\newcommand{\rnLogOneMin}{0.02}

\newcommand{\rnLogTwoMin}{0.78}

\newcommand{\rnNotComp}{15}
\newcommand{\rnOutOneMin}{0.02}

\newcommand{\rnOutTwoMin}{0.33}
\newcommand{\rnParOneMin}{10.6}
\newcommand{\rnParRatioMax}{3.51}
\newcommand{\rnParRatioMin}{2.14}
\newcommand{\rnParTwoMin}{21.1}
\newcommand{\rnRatioMax}{3.86}
\newcommand{\rnRatioMed}{2.21}
\newcommand{\rnRatioMin}{0.90}
\newcommand{\rnReps}{2000}
\newcommand{\sigmaOneHi}{3.00}
\newcommand{\sigmaTwoHi}{6.36}
\endlocaldefs
\begin{document}
\begin{frontmatter}
\title{Honest confidence sets for the tail index under second-order bias of unknown exponent}
\runtitle{Honest confidence sets for the tail index}
\begin{aug}
\author[A]{\inits{Z.}\fnms{Ziyi}~\snm{Zhou}\ead[label=e1]{ellen.zy.syuu@gmail.com}}
\address[A]{Independent Researcher, Montr\'eal, Canada\printead[presep={,\ }]{e1}}
\end{aug}
\begin{abstract}
Confidence intervals for the tail index of a heavy-tailed distribution are computed from the $K$ largest observations and lose coverage when the second-order bias is not negligible. Intervals that are uniformly valid over nonparametric second-order classes need a bound on that bias. We study the case in which the leading second-order term is a power with unknown exponent in a known range and unknown coefficient, and only a higher-order remainder is nonparametric; the exponent is then a weakly identified nuisance parameter. Inverting a test that profiles the exponent over its range gives a confidence set whose asymptotic coverage is at least nominal uniformly over the class, whether the standardised bias is negligible or diverges more slowly than $K^{1/4}$, and whose length is of order $K^{-1/2}$ in probability. Projecting out $p$ terms of the expansion raises that rate to $K^{p/(2p+2)}$. The cost of robustness is explicit: in the local experiment, every procedure that is valid when $p$ power terms of unknown exponent are allowed has, at the Pareto law, expected length at least a fixed multiple of a product given by the M\"untz distance formula, which grows without bound in $p$. Simulations and Danish fire insurance losses illustrate the results.
\end{abstract}
\end{frontmatter}

\section{Introduction}\label{sec:intro}

Let $X_1,\dots,X_n$ be independent with distribution function $F$ in the Fr\'echet domain of attraction, $1-F(x)=x^{-1/\xi}\ell(x)$, $\xi>0$. Inference on $\xi$ uses the $K$ largest observations, and the interval reported at a chosen $K$ assumes that the bias at that $K$ is negligible. Under the condition of \citet{hallwelsh1985}, $1-F(x)=Cx^{-1/\xi}\{1+Dx^{\rho/\xi}+o(x^{\rho/\xi})\}$ with $\rho<0$, the Hill estimator at $K$ has bias of order $(n/K)^{\rho}$ and standard deviation of order $K^{-1/2}$. Whenever $K$ is large enough for the interval to be informative, the bias may be of the same order as the standard deviation, or larger.

Two routes are available. The first removes the leading bias with the extended Pareto or exponential regression models \citep{feuervergerhall1999,beirlant1999,bjs2009} or with reduced-bias estimators \citep{gomesmartins2002,cgp2005,gomes2008}, all of which need $\rho$; consistent estimators of $\rho$ exist \citep{fagh2003} but converge slowly. The recent bias-corrected empirical-likelihood interval of \citet{liangnolde2026} fixes $\rho$ at a canonical value, as \citet{feuervergerhall1999} suggested, and requires the bias that remains to be negligible; its $\chi^2$ limit is pointwise in $F$. The second route bounds the bias. \citet{drees2001} proved that local experiments around a Pareto law converge to a Gaussian white-noise model in which the tail index is the value at the origin of the drift, and derived from it sharp asymptotic minimax risks under zero--one loss over envelope classes, together with fixed-length confidence intervals of almost minimal length. \citet{sasakiwang2024}, working in a local nonparametric class taken from \citet{drees2001}, in which the deviation of the quantile function from the Pareto form is bounded by an envelope $At^{\rho}$, prove that uniformly valid intervals must be at least as long as a constant multiple of the worst-case bias and construct intervals that add a user-supplied bias bound. \citet{carpentierkim2014} construct honest intervals over a union of envelope classes with unknown exponent, with length adapting to the exponent up to logarithmic factors; their procedure uses a bound on the envelope constant and a separation condition between the classes. In a first version of this work \citep{zhou2026v1} we analysed the hull, over a finite mesh of working values of $\rho$, of simultaneous bands along a grid of thresholds; its coverage is bounded below, but its length grows linearly in the bias.

\emph{The weak-identification problem.} With a power-form second-order term the $K$ largest observations follow, to first order, a model with three local parameters: the tail index, the exponent $\rho$, and the size $\Lambda$ of the bias in units of the standard error. The bias enters the data only through the product of $\Lambda$ and a known function of $\rho$. When $\Lambda$ is bounded the data carry no consistent information about $\rho$; when $|\Lambda|\to\infty$ the exponent is identified at rate $1/|\Lambda|$. This is the structure studied in econometrics under the name of weak identification \citep{andrewscheng2012}, with $\Lambda$ the identification strength. For bounded $\Lambda$ the laws of the data under different values of $\rho$ are mutually contiguous (Section~\ref{sec:lb}), so no estimator of $\rho$ is consistent there and a plug-in interval has no uniform justification; fixing a working value of $\rho$ leaves a bias proportional to $\Lambda$.

\emph{Contributions.} The paper has one subject: confidence sets for $\xi$ that are honest over a class with a power-form second-order term of unknown exponent and unbounded standardised size, and what such sets must cost.
\begin{enumerate}
\item \emph{A representation valid along every intermediate sequence} (Theorem~\ref{thm:rep}). A quantile coupling writes the array of extended-Pareto estimators along a grid of thresholds and two working values as an exact Pareto array, plus a random multiple $\Lambda_n$ of a known direction $b(\rho)$, plus a remainder that is small whenever the next-order term is negligible at $K$.
\item \emph{A confidence set valid when the bias is not negligible} (Theorems~\ref{thm:cov}--\ref{thm:len}). For each candidate $\rho'$ the direction $b(\rho')$ is projected out of the array; the union of the resulting intervals over the $\rho'$ that pass a specification test has asymptotic coverage at least $1-\alpha$, uniformly over the class, whether the standardised leading bias $\Lambda_n$ is bounded or diverges more slowly than $K^{1/4}$, and its length is $O_P(K^{-1/2})$ uniformly. No estimate of $\rho$ and no bias bound is used.
\item \emph{What the assumptions buy} (Proposition~\ref{prop:classes}, Theorem~\ref{thm:rate}). The class lies strictly between the envelope class of its remainder and the envelope class of its leading term. Every honest set over the smaller class has length of order at least $n^{-\tau_*/(2\tau_*+1)}$, and the proposed set attains this order in probability up to an arbitrarily slowly growing factor.
\item \emph{The price of an unknown exponent} (Theorems~\ref{thm:lb} and \ref{thm:width}). In the local experiment every procedure valid at all local alternatives has expected length at least an explicit functional of $(\rho,\Lambda)$, equal to the known-$\rho$ bound at the least favourable $\rho$ when $\Lambda=0$ and tending to the bound for joint estimation as $|\Lambda|\to\infty$; in the Gaussian limit the proposed set is within a bounded factor of it. Under strong identification a refinement of the set attains the minimax length of the Gaussian array (Theorem~\ref{thm:minimax}); over the whole parameter space the minimax length is not determined.
\item \emph{Further orders and their price} (Theorems~\ref{thm:orderp} and \ref{thm:price}). Projecting out $p$ terms of the tail expansion extends coverage and length to standardised bias $o(K^{p/(2p+2)})$. Through the white-noise representation, the local cost of allowing $p$ terms with unknown exponent is a distance from the constants to a space of M\"untz polynomials; the M\"untz distance formula gives it as the product $\prod_{q\le p}s(q\rho_{\rm hi})$, $s(r)=(1-r)/|r|$. Every procedure valid at all local alternatives of order $p$ pays $\ell_\alpha$ times this product at the Pareto law, in units of $K^{-1/2}$, so no procedure whose expected length at the Pareto law is $O(K^{-1/2})$ is valid in the local experiments of every order.
\end{enumerate}

\emph{What is not new.} The union of tests over a confidence set for a nuisance parameter is due to \citet{bergerboos1994} and \citet{silvapulle1996}. The two-step refinement of Section~\ref{sec:strong}, a first-step confidence set for a weakly identified nuisance parameter followed by a statistic orthogonalised with respect to it, is the refined projection method of \citet{chaudhurizivot2011}, whose asymptotic size and efficiency under strong identification are proved there and, with a data-dependent second-step level, by \citet{andrews2017}; we add exact statements for a Gaussian experiment with a curve of nuisance directions. The reduction of tail-index inference to inference on the value at the origin of a drift in a Gaussian white-noise model is due to \citet{drees2001}; our local experiments perturb the Pareto law in finitely many power directions, where his are nonparametric, and the lower bounds of Sections~\ref{sec:lb} and \ref{sec:orderp} combine \citet{pratt1961} with local asymptotic normality. The M\"untz distance formula is classical \citep{borweinerdelyi1995}, and for $p=1$ the constants $s(\rho)$ and $s(\rho)^2$ correspond to the familiar variance inflation of bias-reduced estimators with $\rho$ known and with $\rho$ estimated jointly (cf.\ \citealp{feuervergerhall1999,beirlant1999,bjs2009}); we prove both from scratch. The mixture lower bound used for Theorem~\ref{thm:minimax} is the confidence-set form of the bound of \citet{emw2015}. The lower bound of Theorem~\ref{thm:rate} uses the perturbation of \citet{hallwelsh1984} and is of the same kind as the expected-length bound of \citet[Theorem~1]{sasakiwang2024}; we claim only its explicit form for the envelope class used here. The extended-Pareto estimator is that of \citet{bjs2009}.

\section{Setting and representation}\label{sec:setting}

\begin{assumption}\label{ass:H}
There are $\xi>0$, $\rho<0$, $C>0$, $D\in\R$, $\tau>0$, $M<\infty$ and $x_0\ge1$ such that $F$ has a density with
$f(x)=C\xi^{-1}x^{-1/\xi-1}\{1+D(1-\rho)x^{\rho/\xi}+r(x)\}$ and $|r(x)|\le Mx^{-\tau/\xi}$ for $x\ge x_0$.
\end{assumption}

The case $\tau=2|\rho|$ is the Hall--Welsh class with a remainder of the next natural order, to which the Burr, Fr\'echet and absolute Student-$t$ distributions belong (Supplement, Lemma~S1). Only a lower bound on $\tau$ will be used. The coefficient $D$ may be zero. Put $\varepsilon(x)=Dx^{\rho/\xi}$, so that $1-F(x)=Cx^{-1/\xi}\{1+\varepsilon(x)+O(x^{-\tau/\xi})\}$, and $\varpi(x)=x^{-\tau/\xi}$.

Fix the largest threshold $K=K_n$ with $K\to\infty$ and $K/n\to0$, and a grid $k_j=\lfloor t_jK\rfloor$, $0<t_1<\dots<t_m=1$, $m\ge3$. For a working value $r<0$, let $\hat\xi_j(r)$ be the extended-Pareto estimator of \citet{bjs2009} at threshold $k_j$ with its second-order parameter fixed at $r$. With $E\sim\mathrm{Exp}(1)$ and $a_r(E)=(1-r)e^{rE}-1$, its asymptotic standard deviation under Pareto tails is $\xi s(r)$, $s(r)=(1-r)/|r|$, and when the truth is $\rho$ its bias per unit of $\varepsilon$ is $\beta(\rho,r)=\rho(1-r)(r-\rho)/\{r(1-\rho)(1-\rho-r)\}$. We use two working values $r_1\ne r_2$. Put $T_{jl}=k_j^{1/2}\{\hat\xi_j(r_l)-\xi\}/\xi$ and $b_{jl}(\rho)=t_j^{1/2-\rho}\beta(\rho,r_l)$, and let $T^*$ be the same array computed from an exact Pareto sample; its Gaussian limit $G$ has a covariance $\Sigma$ in closed form, which is positive definite (Supplement, Proposition~S1).

\begin{theorem}[representation]\label{thm:rep}
Under Assumption~\ref{ass:H}, for every $K\to\infty$ with $K/n\to0$, there is, on a suitable probability space, an array $T^*$ with exactly the Pareto law such that, jointly in $(j,l)$,
\[
T=T^*+\Lambda_n b(\rho)+R,\qquad R=O_P\bigl\{|\varepsilon_n|+K^{1/2}(\varepsilon_n^2+\varpi_n)\bigr\},\qquad \Lambda_n=K^{1/2}\varepsilon(X_{n-K,n}),
\]
where $\varepsilon_n=\varepsilon\{U(n/K)\}$, $\varpi_n=\varpi\{U(n/K)\}$ and $U$ is the quantile function $U(t)=F^{-1}(1-1/t)$.
\end{theorem}

The coupling sets $E^*_i=-\log\{\bar F(uY_i)/\bar F(u)\}$ for the relative excesses $Y_i$ over $u=X_{n-K,n}$; these are exactly independent standard exponential for every $u$, and $\xi^{-1}\log Y_i=E^*_i+\varepsilon(u)(e^{\rho E^*_i}-1)+O\{\varepsilon(u)^2+\varpi(u)\}$ uniformly in $i$ (Supplement, Lemma~S3). The bias term then comes from a transport derivative of the estimator functional. Neither contiguity nor a finite limit of $\Lambda_n$ is needed, and the random threshold is handled exactly. A direct check through the same coupling, for Burr samples with $K$ up to $10^5$ and $\Lambda$ up to $50$, gave $\max_{jl}|T-T^*-\Lambda b|$ at most \coupMaxRatio{} times $|\varepsilon|+K^{1/2}\varepsilon^2$ (Supplement, \S S9).

\section{A confidence set valid when the bias is not negligible}\label{sec:set}

Let $\cR=[\rho_{\rm lo},\rho_{\rm hi}]\subset(-\infty,0)$ and take the working values to be its end points, so the array has $N=2m$ entries. Put $Y_{jl}=k_j^{1/2}\hat\xi_j(r_l)$, $d_{jl}=t_j^{1/2}$, and write $\Sigma^{-1}=W^{\rm T}W$. By Theorem~\ref{thm:rep}, $Y=\xi\{K^{1/2}d+T^*+\Lambda_nb(\rho)+R\}$, where $R$ now also contains the rounding of $k_j$: the data are a scaled linear model in the unknown $\xi K^{1/2}$ and $\xi\Lambda_n$, with design $D(\rho)=[d,b(\rho)]$ known up to $\rho$. For $\rho'\in\cR$ let $\hat\xi(\rho')$ be the generalized least squares coefficient of $d$ divided by $K^{1/2}$, $\sigma(\rho')^2=\{(D^{\rm T}\Sigma^{-1}D)^{-1}\}_{11}$ with $D=D(\rho')$, and
\[
J(\rho')=\bigl\|\{I-P_{WD(\rho')}\}WY\bigr\|^2/\hat\xi(\rho')^2 ,
\]
the residual sum of squares after projecting on the design, scaled by the estimated $\xi$. Given $\alpha_2\in(0,\alpha)$, let $1-\alpha_1=(1-\alpha)/(1-\alpha_2)$, $c_1=z_{1-\alpha_1/2}$ and $c_2=\chi^2_{N-2,1-\alpha_2}$, and define
\begin{equation}\label{eq:C}
C=\bigcup_{\rho'\in\cR:\ J(\rho')\le c_2}\Bigl[\frac{\hat\xi(\rho')}{1+c_1\sigma(\rho')K^{-1/2}},\ \frac{\hat\xi(\rho')}{1-c_1\sigma(\rho')K^{-1/2}}\Bigr],
\end{equation}
where the upper end point is read as $+\infty$ if $c_1\sigma(\rho')\ge K^{1/2}$ and indices with $\hat\xi(\rho')\le0$ are discarded. The set is empty when no $\rho'$ passes the test; under the model this has asymptotic probability at most $\alpha_2$, and an empty set is counted as a failure to cover. In computations and in all reported lengths we use the smallest interval containing $C$.

\begin{theorem}[coverage under non-negligible bias]\label{thm:cov}
Let Assumption~\ref{ass:H} hold with $\rho\in\cR$, and let $K\to\infty$, $K/n\to0$ and $K^{1/2}(\varepsilon_n^2+\varpi_n)\to0$. Then $\liminf_n\Prob(\xi\in C)\ge1-\alpha$. The standardised bias $\Lambda_n$ need not be bounded and need not converge; since $K^{1/2}\varepsilon_n^2=\Lambda_n^2K^{-1/2}\{1+o_P(1)\}$, the condition allows any $\Lambda_n=o_P(K^{1/4})$.
\end{theorem}

At the true $\rho$ the projection annihilates $\Lambda_nb(\rho)$ whatever the size of $\Lambda_n$, so the pivot $K^{1/2}\{\hat\xi(\rho)/\xi-1\}$ and $J(\rho)$ converge to a normal and an independent $\chi^2_{N-2}$ variable; on the event that both are within their critical values the true $\rho$ is in the index set of the union and $\xi$ is in its interval. The guarantee holds at the true $\rho$ on the continuum $\cR$; no mesh and no bracketing argument is involved. This is why the set remains valid when the leading bias dominates the standard error: the bias is never estimated or bounded, it is removed exactly along the one direction in which it can act, and the specification test decides only which directions are compatible with the data.

For the uniform statement let $\tau_*>0$ and let $\Hclass$ be the set of distributions satisfying Assumption~\ref{ass:H} with $\rho\in\cR$, $\tau\ge\tau_*$, $\xi\in[\xi_{\rm lo},\xi_{\rm hi}]\subset(0,\infty)$, $C\in[C_{\rm lo},C_{\rm hi}]\subset(0,\infty)$, $|D|\le\bar D$, $M\le\bar M$ and $x_0\le\bar x$. Put $\tau^\circ=\min(\tau_*,2|\rho_{\rm hi}|)$.

\begin{theorem}[uniform coverage]\label{thm:unif}
If $K^{1/2}(n/K)^{-\tau^\circ}\to0$, then $\liminf_n\inf_{F\in\Hclass}\Prob_F\{\xi(F)\in C\}\ge1-\alpha$.
\end{theorem}

\begin{theorem}[length under non-negligible bias]\label{thm:len}
Under the condition of Theorem~\ref{thm:unif}, for every $\eta>0$ there is $B<\infty$ such that
\[
\limsup_n\sup_{F\in\Hclass}\Prob_F\bigl\{C\not\subset[\xi e^{-BK^{-1/2}},\,\xi e^{BK^{-1/2}}]\bigr\}\le\eta .
\]
In particular the length of $C$ is $O_P(K^{-1/2})$ uniformly over $\Hclass$; the bound does not involve $\Lambda_n$.
\end{theorem}

\emph{Quantifiers.} Theorems~\ref{thm:unif} and \ref{thm:len} hold for every fixed choice of the constants $(\cR,\tau_*,\xi_{\rm lo},\xi_{\rm hi},C_{\rm lo},C_{\rm hi},\bar D,\bar M,\bar x)$ and every sequence $K=K_n$ satisfying the rate condition; equivalently, for every sequence $F_n\in\Hclass$, including sequences with $D_n\to0$, with $\rho_n$ converging to an end point of $\cR$, or with varying $\tau_n\ge\tau_*$. The procedure uses $\cR$ and, through the choice of $K$, the lower bound $\tau_*$; it uses none of the other constants. They must be finite for the statements to hold: the bounds $\bar D$, $\bar M$, $\bar x$, $\xi_{\rm lo}>0$, $\xi_{\rm hi}<\infty$ and $C_{\rm lo}>0$ each enter the uniform control of the remainder or of the random threshold, and without a bound on $\bar M$ the conclusion is false (Section~\ref{sec:classes}). The guarantees are asymptotic: how large $n$ must be for the coverage to be close to nominal depends on these unknown bounds.

\emph{Bounded coefficients, unbounded standardised bias.} The coefficient $D$ of the leading term is bounded over the class, $|D|\le\bar D$. What is unbounded is the standardised bias $\Lambda_n=K^{1/2}\varepsilon(X_{n-K,n})$, of order $K^{1/2}D(n/K)^{\rho}$: for every $\rho\in\cR$ with $|\rho|<\tau^\circ$ and $D\ne0$ there are sequences $K$ satisfying the condition of Theorem~\ref{thm:unif} along which it diverges. The condition does restrict its growth: $K^{1/2}\varepsilon_n^2\to0$ means $\Lambda_n=o(K^{1/4})$. Theorem~\ref{thm:unif} does not contradict the impossibility result of \citet{sasakiwang2024}: their class leaves the shape of the whole second-order term free under an envelope, whereas $\Hclass$ fixes the form of its leading part and puts the envelope on the remainder. Section~\ref{sec:classes} makes the comparison precise. The analyst need not select a threshold within the grid, because $C$ uses the whole grid; what remains to be chosen is $K$ and $\cR$.

\section{What the assumptions buy}\label{sec:classes}

For $\beta>0$ and $A<\infty$ let $\Eclass(\beta,A)$ be the \emph{envelope class}: the distributions with density $f(x)=C\xi^{-1}x^{-1/\xi-1}\{1+r(x)\}$, $|r(x)|\le Ax^{-\beta/\xi}$ for $x\ge x_0$, with $(\xi,C,x_0)$ in the same ranges as in $\Hclass$. The shape of $r$ is free. Integrating, every member satisfies $|1-F(x)-Cx^{-1/\xi}|\le CA(1+\beta)^{-1}x^{-(1+\beta)/\xi}$ for $x\ge x_0$, which is the second-order Pareto condition of \citet[eq.~(2)]{carpentierkim2014} with second-order exponent $\beta$, restricted to $x\ge x_0$; classes of this type go back to \citet{hallwelsh1984}.

\begin{proposition}[the class between two envelope classes]\label{prop:classes}
Let $\tau_*>|\rho_{\rm hi}|$ and $A_1=\bar D(1+|\rho_{\rm lo}|)+\bar M$. Then
\[
\Eclass(\tau_*,\bar M)\ \subset\ \Hclass\ \subset\ \Eclass(|\rho_{\rm hi}|,A_1),
\]
and both inclusions are strict: a member of $\Hclass$ with $D\ne0$ and $|\rho|<\tau_*$ belongs to $\Eclass(\beta,A)$ for no $\beta>|\rho|$ and no $A$; and the distribution on $[1,\infty)$ with density proportional to $x^{-1/\xi-1}\{1+c\sin(\log x)x^{\rho_{\rm hi}/\xi}\}$, $0<|c|<1$, belongs to $\Eclass(|\rho_{\rm hi}|,|c|)$ but to $\Hclass$ for no choice of the constants.
\end{proposition}

\begin{theorem}[honest rate]\label{thm:rate}
Let $\beta>0$, $A>0$, $\xi_0\in(\xi_{\rm lo},\xi_{\rm hi})$ and $C_{\rm lo}<1<C_{\rm hi}$, and let $F_0$ be the Pareto distribution with index $\xi_0$ on $[1,\infty)$. Let $C_n$ be confidence sets, functions of the whole sample, with $\liminf_n\inf_{F\in\Eclass(\beta,A)}\Prob_F\{\xi(F)\in C_n\}\ge1-\alpha$. Then
Then, with $c_\beta=\min(1,\beta/4)$ and $\theta_n(\eta)=\xi_0(2\eta)^{2\beta/(2\beta+1)}(c_\beta A)^{1/(2\beta+1)}n^{-\beta/(2\beta+1)}$:

(a) $\displaystyle\liminf_n\ n^{\beta/(2\beta+1)}\,\E_{F_0}\mathrm{Leb}(C_n)\ \ge\ \xi_0\,(c_\beta A)^{1/(2\beta+1)}\sup_{0<\eta<1-\alpha}(1-\alpha-\eta)(2\eta)^{2\beta/(2\beta+1)}$;

(b) for every $\eta>0$, $\displaystyle\liminf_n\Prob_{F_0}\bigl\{\mathrm{Leb}(C_n)\ge\tfrac12\theta_n(\eta)\bigr\}\ge1-2(\alpha+\eta)$.

Here $C_n$ is any random subset of $(0,\infty)$ such that $\{(x,t):t\in C_n(x)\}$ is measurable; it need not be an interval, and the class may be restricted to $x_0=1$.
\end{theorem}

The proof perturbs the Pareto tail beyond a level $x_n$ to a neighbouring index, as in \citet{hallwelsh1984}, and integrates the two-point testing bound over the perturbation as in \citet{pratt1961}. Part (a) is a bound on expected length and part (b) a bound in probability; both are stated at the single distribution $F_0$ and therefore bound the corresponding worst cases. Together with Theorems~\ref{thm:unif} and \ref{thm:len} they give the following picture.

\emph{(i) Lower bounds.} Since $\Hclass\supset\Eclass(\tau_*,\bar M)$, every set that is honest over $\Hclass$ in the sense of Theorem~\ref{thm:unif} has, already at the Pareto distribution, expected length at least a constant multiple of $n^{-\tau_*/(2\tau_*+1)}$, and length at least a constant multiple of $n^{-\tau_*/(2\tau_*+1)}$ with probability at least $1-2\alpha-2\eta$ in the limit, which is informative when $\alpha<1/2$. In particular the minimax expected length $\inf_{C_n}\sup_{F\in\Hclass}\E_F\mathrm{Leb}(C_n)$ over honest sets is of order at least $n^{-\tau_*/(2\tau_*+1)}$.

\emph{(ii) What the proposed set attains.} When $\tau_*\le2|\rho_{\rm hi}|$, as in the Hall--Welsh case $\tau_*=2|\rho_{\rm hi}|$, Theorem~\ref{thm:len} with $K=n^{2\tau_*/(2\tau_*+1)}/\omega_n$ gives $\sup_{F\in\Hclass}\Prob_F\{\mathrm{Leb}(C)>B\omega_n^{1/2}n^{-\tau_*/(2\tau_*+1)}\}\le\eta$ eventually, for any $\omega_n\to\infty$. So the order $n^{-\tau_*/(2\tau_*+1)}$ of (i) is attained \emph{in probability, uniformly over $\Hclass$, up to the factor $\omega_n^{1/2}$}. We do not use a stronger term for this: the factor $\omega_n^{1/2}$ is not removed; the upper bound is a stochastic bound and not a bound on expected length, which we have not established for samples (the set can be long on an event of small probability); and constants are not matched. The leading power term, whose standardised size may diverge, does not change the order. For $\rho_{\rm hi}=-1/2$ and $\tau_*=1$ the order is $n^{-1/3}$. When $\tau_*>2|\rho_{\rm hi}|$ our condition on $K$ is governed by the square of the leading term, which the linear projection does not remove, and the order of (i) is not attained.

\emph{(iii) The larger envelope class is strictly harder.} Over $\Eclass(|\rho_{\rm hi}|,A_1)\supset\Hclass$ the same lower bounds hold with $n^{-|\rho_{\rm hi}|/(2|\rho_{\rm hi}|+1)}$, which is $n^{-1/4}$ in the example. The gain comes from the form of the leading term, not from a smaller class of bias sizes.

\emph{(iv) When a bias bound is indispensable.} The constant in Theorem~\ref{thm:rate} increases without bound in $A$. Hence if $K\ge cn^{2\tau_*/(2\tau_*+1)}$, any set that is honest over $\Hclass$ has $\liminf_nK^{1/2}\E_{F_0}\mathrm{Leb}(C_n)\ge c'\bar M^{1/(2\tau_*+1)}$ at the Pareto law, and the corresponding statement holds in probability: a procedure whose length is at most a fixed multiple of $K^{-1/2}$ with high probability cannot be honest for every $\bar M$ at such $K$, and must be told a bound on the remainder. This is the situation of \citet{sasakiwang2024}. Honest sets with length of order $K^{-1/2}$ in probability that use no bound on the bias therefore exist when $K^{1/2}(n/K)^{-\tau^\circ}\to0$ (Theorems~\ref{thm:unif} and \ref{thm:len}) and do not exist when $K\ge cn^{2\tau_*/(2\tau_*+1)}$; what the theorems add is that the parametric part of the bias need not be negligible. The analyst must still know $\cR$ and a lower bound $\tau_*$ on the exponent of the remainder; ``no bias bound'' means that no bound on $D$, $M$ or the size of the bias is used. Some control of the remainder at an order faster than the leading term is essential: if $\tau_*\le|\rho_{\rm hi}|$ the admissible $K$ make the leading term itself negligible for part of the range and the structure brings nothing.

\emph{(v) Comparison with adaptive honest intervals.} For a member of $\Hclass$ with $D\ne0$ the deviation from the Pareto law is of exact order $x^{\rho/\xi}$, so for large $x$ it satisfies the two-sided condition that defines the self-similar part of the model of \citet{carpentierkim2014}, with second-order exponent $|\rho|$; there their interval has width of order $n^{-|\rho|/(2|\rho|+1)}$ in probability up to logarithmic factors and uses a bound on the envelope constant. (Their condition is on the survival function and is imposed for all $x$; ours is on the density for $x\ge x_0$, so the two models are not nested and this comparison concerns orders of magnitude only.) The set $C$ has length of order $n^{-\tau_*/(2\tau_*+1)}$ in probability up to the factor $\omega_n^{1/2}$ and uses no constant. Neither dominates: the order of $C$ is smaller when $|\rho|<\tau_*$ and larger when $|\rho|>\tau_*$, because its threshold is tied to the remainder and does not adapt to $\rho$.

\section{The price of an unknown second-order parameter}\label{sec:lb}

We now work at the scale $K^{-1/2}$ and ask for constants. Consider the local second-order experiment of $K$ independent relative excesses with density $p_\xi(y)\{1+\eta h_{\rho,\xi}(y)\}$, $p_\xi(y)=\xi^{-1}y^{-1/\xi-1}$ on $y\ge1$, $h_{\rho,\xi}(y)=\xi^{-1}\{(1-\rho)y^{\rho/\xi}-1\}$, with local parameters $\theta=(h,\rho,\Lambda)$: $\xi_K=\xi e^{h/K^{1/2}}$, $\eta_K=\xi_K\Lambda K^{-1/2}$. Under Assumption~\ref{ass:H}, given a threshold $u$ with $K^{1/2}\varepsilon(u)\to\Lambda$ and $K^{1/2}\varpi(u)\to0$, the relative excesses over $u$ are within vanishing Hellinger distance of this experiment (Supplement, Lemma~S5). The results of this section concern procedures that are functions of the $K$ relative excesses; a procedure that also used the observations below the threshold is not covered, and over a class that is parametric below the threshold it could do better. In $L^2\{\mathrm{Exp}(1)\}$ let
\[
D_{\rho,\Lambda}(h)=\inf_{\rho^*\in\cR,\ \Lambda^*\in\R}\bigl\|h(E-1)+\Lambda^*a_{\rho^*}(E)-\Lambda a_\rho(E)\bigr\|,\qquad
\mathrm{LB}_\alpha(\rho,\Lambda)=\int_{\R}\Phi\{z_{1-\alpha}-D_{\rho,\Lambda}(h)\}\,dh,
\]
and $\ell_\alpha=2\{z_{1-\alpha}\Phi(z_{1-\alpha})+\phi(z_{1-\alpha})\}$ ($\ell_{0.1}=\ellalpha$). The inner products are $\langle E-1,a_r\rangle=r/(1-r)$ and $\langle a_r,a_{r'}\rangle=rr'/(1-r-r')$.

\begin{theorem}[local lower bound]\label{thm:lb}
Let $C_K$ be confidence sets for $\xi$, with $\{(y,t):t\in C_K(y)\}$ jointly measurable in the $K$ relative excesses $y$ and $t$, and $\liminf_K\Prob_\theta(\xi_K\in C_K)\ge1-\alpha$ for every $\theta\in\R\times\cR\times\R$. Then for every $(\rho,\Lambda)\in\cR\times\R$,
\[
\liminf_{K}K^{1/2}\,\E_{(0,\rho,\Lambda)}\,\mathrm{Leb}(\log C_K)\ \ge\ \mathrm{LB}_\alpha(\rho,\Lambda).
\]
Moreover (a) $\mathrm{LB}_\alpha(\rho,0)=\ell_\alpha\max_{\cR}s$; (b) if $\rho$ is an interior point of $\cR$, $\mathrm{LB}_\alpha(\rho,\Lambda)\to\ell_\alpha s(\rho)^2$ as $|\Lambda|\to\infty$; and (c) the inverse information of the scores $\{E-1,a_\rho,\partial_\rho a_\rho\}$ has $(1,1)$ entry $s(\rho)^4$, so $s(\rho)^2$ is the efficient standard deviation of $\log\xi$ when $\rho$ is a free parameter.
\end{theorem}

The proof is a two-point Neyman--Pearson argument under local asymptotic normality, integrated over $h$. Part (a) says that when the bias vanishes every $\rho^*\in\cR$ is compatible with the data, and a valid procedure must pay the efficiency of the least favourable one. Part (b) says that as the bias grows $\rho$ becomes identified from the bias itself, but only at rate $1/|\Lambda|$, so its estimation error contributes at the order of the standard deviation; the factor $s(\rho)$ by which the limit exceeds the known-$\rho$ bound is the classical variance inflation of joint estimation (cf.\ \citealp{feuervergerhall1999,beirlant1999}). The bound is pointwise in $(\rho,\Lambda)$ and is not claimed to be attained; between the two ends it is not monotone in $\Lambda$ (Table~\ref{tab:limit}).

The Gaussian limit of the array is the experiment $\cG$: $X\sim N\{hd+\Lambda b(\rho),\Sigma\}$ with $(h,\rho,\Lambda)\in\R\times\cR\times\R$, in which $h$ is the local parameter of $\log\xi$ in units of $K^{-1/2}$. In $\cG$ the set \eqref{eq:C} becomes $C_\infty=\bigcup\{[\hat h(\rho')\pm c_1\sigma(\rho')]:J_\infty(\rho')\le c_2\}$ with $\hat h(\rho')$ the generalized least squares coefficient of $d$ and $J_\infty(\rho')=\|\{I-P_{WD(\rho')}\}WX\|^2$.

\begin{lemma}[non-degeneracy]\label{lem:N}
For $m\ge3$ distinct thresholds and two distinct working values, the vectors $d$, $b(\rho)$, $b(\rho')$ are linearly independent for all $\rho\ne\rho'<0$, and $d$, $b(\rho)$, $\partial_\rho b(\rho)$ are linearly independent for every $\rho<0$.
\end{lemma}

\begin{theorem}[bounded expected length in the Gaussian limit]\label{thm:width}
In $\cG$, $\sup_{\rho\in\cR,\Lambda\in\R}\E\,\mathrm{Leb}(C_\infty)<\infty$, and $C_\infty$ has coverage at least $1-\alpha$ at every $(h,\rho,\Lambda)$. Moreover the set $C$ computed from the $K$ relative excesses is valid at every local alternative of Theorem~\ref{thm:lb} (Supplement, Lemma~S4).
\end{theorem}

\begin{corollary}[bounded-factor optimality]\label{cor:opt}
$\sup_{\rho\in\cR,\Lambda\in\R}\E\,\mathrm{Leb}(C_\infty)/\mathrm{LB}_\alpha(\rho,\Lambda)<\infty$. This is a statement about the limit experiment: for the sample we prove the stochastic bound of Theorem~\ref{thm:len}, not convergence of expected lengths. For the hull of \citet{zhou2026v1} the same ratio tends to infinity as $|\Lambda|\to\infty$ for every interior $\rho$.
\end{corollary}

The first statement holds because $\mathrm{LB}_\alpha\ge\ell_\alpha\min_{\cR}s>0$ (take $\rho^*=\rho$ in $D$); the last because that hull contains the bands at the two end working values, whose centres in $\cG$ differ by $\Lambda\{\beta(\rho,\rho_{\rm hi})-\beta(\rho,\rho_{\rm lo})\}$ at the largest threshold, and $\beta(\rho,r)$ has the sign of $r-\rho$, so its length grows linearly in $|\Lambda|$. Lemma~\ref{lem:N} is proved by a zero-counting argument for sums of power functions and replaces the numerical verification of an earlier draft; the constant in Theorem~\ref{thm:width} remains numerical (\Mconst{} for the design below).

\section{Efficiency under strong identification}\label{sec:strong}

The set $C$ centres its intervals at the two-column estimator $\hat\xi(\rho')$, whose bias at a wrong $\rho'$ is linear in $\Lambda(\rho'-\rho)$. Under strong identification the accepted $\rho'$ lie within $O(1/|\Lambda|)$ of $\rho$, so the centres move by an amount of the order of the standard deviation and $C$ is longer than necessary by a factor that does not vanish. The refinement of \citet{chaudhurizivot2011} removes this: at each accepted $\rho'$ use a statistic that is insensitive to first-order errors in the nuisance parameter. Here this is the generalized least squares coefficient in the three-column design $D_3(\rho')=[d,b(\rho'),\partial_\rho b(\rho')]$, with $\sigma_3(\rho')^2=\{(D_3^{\rm T}\Sigma^{-1}D_3)^{-1}\}_{11}$. Let $\hat\xi_3(\rho')$ be that coefficient divided by $K^{1/2}$, $c_1^\circ=z_{1-(\alpha-\alpha_2)/2}$, and
\[
H=\bigcup_{\rho'\in\cR:\ J(\rho')\le c_2}\Bigl[\frac{\hat\xi_3(\rho')}{1+c_1^\circ\sigma_3(\rho')K^{-1/2}},\ \frac{\hat\xi_3(\rho')}{1-c_1^\circ\sigma_3(\rho')K^{-1/2}}\Bigr],
\]
with the same first step as $C$; $H_\infty$ denotes its analogue in $\cG$. Write $\cA=\{\rho'\in\cR:J_\infty(\rho')\le c_2\}$ and $\bar\sigma_3=\max_{\cR}\sigma_3$.

\begin{proposition}[the refined set]\label{prop:refined}
(a) Under the condition of Theorem~\ref{thm:unif}, $\liminf_n\inf_{F\in\Hclass}\Prob_F\{\xi(F)\in H\}\ge1-\alpha$.
(b) In $\cG$, $H_\infty$ has coverage at least $1-\alpha$ at every $(h,\rho,\Lambda)$, and $\sup_{\rho,\Lambda}\E\,\mathrm{Leb}(H_\infty)<\infty$.
(c) In $\cG$ there is a constant $K_1=K_1(\alpha_2)$, given in the Supplement, such that for every $\rho\in\cR$ and $\Lambda\ne0$,
\[
\bigl|\E\,\mathrm{Leb}(H_\infty)-2c_1^\circ\sigma_3(\rho)\Prob(\cA\ne\emptyset)\bigr|\le K_1/|\Lambda|,\qquad 1-\alpha_2\le\Prob(\cA\ne\emptyset)\le1 .
\]
\end{proposition}

Part (c) is the counterpart in $\cG$, with a remainder and uniformly in $\rho$ including the end points, of the asymptotic equivalence to the infeasible efficient test proved by \citet[Theorem~3.2]{chaudhurizivot2011} for moment-condition models. The price of the first step is the factor $c_1^\circ/z_{1-\alpha/2}$, which tends to one as $\alpha_2\to0$, and a remainder that requires $|\Lambda|\gg\log(1/\alpha_2)$; since $\Lambda$ is unknown, $\alpha_2$ must be fixed in advance. \citet{andrews2017} removes the factor with a second-step level that depends on the data; we have not established an exact version of that device in $\cG$.

For $L\ge0$ let $V_L$ be the minimax expected length in $\cG$ over the strongly identified part of the parameter space,
\[
V_L=\inf\ \sup_{h\in\R,\ \rho\in\cR,\ |\Lambda|\ge L}\E_{h,\rho,\Lambda}\,\mathrm{Leb}(S),
\]
the infimum being over (possibly randomised) confidence sets $S$ with coverage at least $1-\alpha$ at every $(h,\rho,\Lambda)$ with $|\Lambda|\ge L$.

\begin{theorem}[minimax length under strong identification]\label{thm:minimax}
In $\cG$, for every $L>0$ and every $\alpha_2\in(0,\alpha)$,
\[
2z_{1-\alpha/2}\,\bar\sigma_3\ \le\ V_L\ \le\ 2z_{1-(\alpha-\alpha_2)/2}\,\bar\sigma_3+K_1(\alpha_2)/L .
\]
Consequently $V_L-2z_{1-\alpha/2}\bar\sigma_3=O(\log L/L)$ as $L\to\infty$. The upper bound is attained by $H_\infty$, which is valid on the whole parameter space, and the same bounds hold if coverage is required everywhere.
\end{theorem}

The lower bound is proved by a mixture argument: a Lagrangian bound for confidence sets in which the average length under one prior on the nuisance parameters is bounded below in terms of a second measure that enforces coverage. For tests this is the bound of \citet[Lemma~1]{emw2015}; integrating it over the parameter of interest and using translation invariance in $h$ reduces it to the nuisance space without appeal to the Hunt--Stein theorem (Supplement, \S S7). Their Section~4 contains the corresponding qualitative statement for tests, that no test improves on the standard one when the nuisance parameter is large.

\emph{The strongly identified regime and samples.} Proposition~\ref{prop:refined}(c) and Theorem~\ref{thm:minimax} are statements about $\cG$ as $|\Lambda|\to\infty$. For samples, the conditions of Theorems~\ref{thm:cov}--\ref{thm:len} force $\Lambda_n=o(K^{1/4})$, and in $\cG$ the refined set approaches its limiting length only for $\Lambda$ in the hundreds to thousands (Section~\ref{sec:num}); both together require $K$ large compared with $\Lambda^4$, which is already $1.6\times10^{9}$ for $\Lambda=200$. The efficiency statements of this section therefore describe a regime that the sample theory reaches only at sample sizes far beyond practice, and in the exploratory sample study of Section~\ref{sec:num} the refined set was longer than $C$ in every setting within the conditions of the theory. We regard this section as a description of the limit experiment and of what the price of the first step is there, not as a recommendation of $H$ over $C$.

\emph{What remains unknown.} Theorem~\ref{thm:minimax} determines the minimax constant only for $|\Lambda|\ge L\to\infty$. For the unrestricted problem we know
\[
2z_{1-\alpha/2}\,\bar\sigma_3\ \le\ V_0\ \le\ \sup_{\rho,\Lambda}\E\,\mathrm{Leb}(H_\infty)<\infty ,
\]
and whether the left inequality is an equality is open. A lower-bound search with mixtures concentrated at moderate $|\Lambda|$ found nothing above the left side, but such a search cannot distinguish the two possibilities and we draw no conclusion from it. Two further facts frame the problem. First, the minimax and the pointwise criteria ask for different things: at $\Lambda=0$ the pointwise bound is $\ell_\alpha\max_{\cR}s$, far below $2z\bar\sigma_3$; in our simulations the mean length of $H_\infty$ stayed within about nine per cent of $2z\bar\sigma_3$ at every point evaluated but was about three times that of $C_\infty$ at $\Lambda=0$, while $C_\infty$ was close to the pointwise bound at small bias and up to about 1.8 times $2z\bar\sigma_3$ at large bias (Section~\ref{sec:num}). Second, the array loses little: for the design of Section~\ref{sec:num}, $\sigma(\rho)$ equals $s(\rho)$ to four digits and $\sigma_3(\rho)/s(\rho)^2$ lies between \arraylossMin{} and \arraylossMax{} on $\cR$.

\section{Further orders of the expansion and their price}\label{sec:orderp}

The condition $\Lambda_n=o(K^{1/4})$ of Theorems~\ref{thm:cov}--\ref{thm:len} arises because the projection removes the first-order bias only. For the distributions used in practice the tail has an expansion in powers of $x^{\rho/\xi}$, and the next terms can be projected out in the same way.

\begin{assumption}\label{ass:Hp}
For an integer $p\ge1$: there are $\xi>0$, $\rho<0$, $C>0$, $D_1,\dots,D_p\in\R$, $\tau>0$, $M<\infty$ and $x_0\ge1$ such that $f(x)=C\xi^{-1}x^{-1/\xi-1}\{1+\sum_{q=1}^pD_q(1-q\rho)x^{q\rho/\xi}+r(x)\}$ and $|r(x)|\le Mx^{-\tau/\xi}$ for $x\ge x_0$.
\end{assumption}

For $p=1$ this is Assumption~\ref{ass:H}. Burr, Fr\'echet and absolute Student-$t$ distributions satisfy it for every $p$ with $\tau=(p+1)|\rho|$. Let $\Hclass_p$ be defined as $\Hclass$ with $|D_q|\le\bar D$ for all $q$, so $\Hclass=\Hclass_1\subset\Hclass_p$. The exponents of the higher terms are tied to multiples of $\rho$; a tail with a free third-order exponent, as allowed by \citet{cgh2009}, is not in $\Hclass_p$ for $p\ge2$ unless the absolute value of that exponent is at least $\tau_*$.

With $L$ working values, let $e_{q,l}(\rho)$ be the array with entries $t_j^{1/2-q\rho}$ in column $l$ and zero elsewhere, $V_p(\rho)=\operatorname{span}\{b(\rho)\}\oplus\operatorname{span}\{e_{q,l}(\rho):2\le q\le p,\,l\le L\}$, and $D_p(\rho')=[d,\text{basis of }V_p(\rho')]$, a design with $n_p=2+L(p-1)$ columns. The \emph{set of order $p$}, $C_p$, is defined as $C$ in \eqref{eq:C} with $D(\rho')$ replaced by $D_p(\rho')$, $\sigma$ by $\sigma_p(\rho')^2=\{(D_p^{\rm T}\Sigma^{-1}D_p)^{-1}\}_{11}$ and $c_2$ by $\chi^2_{N-n_p,1-\alpha_2}$; $C_1=C$. No formula for the bias of order $q\ge2$ is needed, because its coefficients are left free in each column.

\begin{theorem}[sets of order $p$]\label{thm:orderp}
Let $m\ge p+1$ and $N>n_p$. (a) Under Assumption~\ref{ass:Hp} with $\rho\in\cR$, $T=T^*+\mu_n+R$ with $\mu_n\in V_p(\rho)$ and $R=O_P\{\bar u_n+K^{1/2}(\bar u_n^{p+1}+\varpi_n)\}$, $\bar u_n=U(n/K)^{\rho/\xi}$; if $K^{1/2}(\bar u_n^{p+1}+\varpi_n)\to0$, then $\liminf_n\Prob(\xi\in C_p)\ge1-\alpha$. (b) If $K^{1/2}(n/K)^{-\tau_p^\circ}\to0$, $\tau_p^\circ=\min\{\tau_*,(p+1)|\rho_{\rm hi}|\}$, then $\liminf_n\inf_{F\in\Hclass_p}\Prob_F\{\xi(F)\in C_p\}\ge1-\alpha$. (c) If moreover $m\ge2p+1$, the conclusion of Theorem~\ref{thm:len} holds for $C_p$ uniformly over $\Hclass_p$. (d) In the Gaussian limit $C_{p,\infty}$ has coverage at least $1-\alpha$ at every parameter and, if $m\ge2p+1$, bounded expected length uniformly in $(\rho,\mu)\in\cR\times V_p(\rho)$.
\end{theorem}

Provided $K^{1/2}\varpi_n\to0$, the admissible standardised bias becomes $\Lambda_n=o(K^{p/(2p+2)})$. Combined with Theorem~\ref{thm:rate}: for every $\tau_*>0$, the set of order $p\ge\tau_*/|\rho_{\rm hi}|-1$ on a grid of $m\ge2p+1$ thresholds, with $K=n^{2\tau_*/(2\tau_*+1)}/\omega_n$, is honest over $\Hclass_p\supset\Eclass(\tau_*,\bar M)$ and has length $O_P(\omega_n^{1/2}n^{-\tau_*/(2\tau_*+1)})$ uniformly, which removes the restriction $\tau_*\le2|\rho_{\rm hi}|$ of Section~\ref{sec:classes}(ii), with the same caveats; the grid must grow with $\tau_*/|\rho_{\rm hi}|$ and the stability constant $1/\kappa_p$ deteriorates quickly with $p$. The length statement rests on a non-degeneracy lemma for sums of power functions with possibly coincident exponents, proved with divided differences and a zero-counting argument (Supplement, \S S13); it gives the stability constant of $C_p$ as at most $1/\kappa_p$, $\kappa_p$ the smallest distance, in the metric of $\Sigma^{-1}$, from $d$ to $V_p(\rho)+V_p(\rho')$ over $\rho,\rho'\in\cR$. The analyst must choose $p$; the set does not adapt to it.

\emph{The price.} Each additional order costs precision. In the local experiment of order $p$, the $K$ relative excesses are independent with density $p_{\xi_K}(y)\{1+K^{-1/2}\sum_{q\le p}\Lambda_qa_{q\rho}(\xi_K^{-1}\log y)\}$, with local parameters $\theta=(h,\rho,\Lambda_1,\dots,\Lambda_p)\in\R\times\cR\times\R^p$ and $\xi_K=\xi e^{h/K^{1/2}}$. For fixed $\theta$ this is a probability density once $K$ is large enough, which is all the asymptotic statements need. For $p=1$ it is the experiment of Section~\ref{sec:lb}; $\Lambda=0$ is the Pareto law. The following lemma explains the constants.

\begin{lemma}[M\"untz distances]\label{lem:muntz}
For distinct $\lambda_1,\dots,\lambda_p>0$, in $L^2\{\mathrm{Exp}(1)\}$,
\[
\operatorname{dist}\bigl(E-1,\ \operatorname{span}\{a_{-\lambda_1},\dots,a_{-\lambda_p}\}\bigr)=\prod_{k=1}^p\frac{\lambda_k}{1+\lambda_k}.
\]
The Gram matrix of $(E-1,a_{-\lambda_1}/\lambda_1,\dots,a_{-\lambda_p}/\lambda_p)$, up to the sign of the first element, is $[1/(1+\lambda_i+\lambda_j)]_{i,j=0}^p$ with $\lambda_0=0$, the Gram matrix of $(t^{\lambda_0},\dots,t^{\lambda_p})$ in $L^2[0,1]$, so the display is the M\"untz distance of the constant function from $\operatorname{span}\{t^{\lambda_k}\}$.
\end{lemma}

With $\lambda_q=q|\rho|$ the distance is $1/\prod_{q\le p}s(q\rho)$. The lemma is the extreme-value instance of Drees's white-noise picture: power perturbations of the tail are power functions in the drift, the tail index is its value at the origin, and robustness to $p$ terms is a projection onto a space of M\"untz polynomials.

\begin{theorem}[the price of order $p$]\label{thm:price}
Let $C_K$ be confidence sets for $\xi$, with $\{(y,t):t\in C_K(y)\}$ jointly measurable in the $K$ relative excesses $y$ and $t$, and $\liminf_K\Prob_\theta(\xi_K\in C_K)\ge1-\alpha$ for every $\theta$ of the local experiment of order $p$. Then, at the Pareto law,
\[
\liminf_KK^{1/2}\,\E_0\,\mathrm{Leb}(\log C_K)\ \ge\ \ell_\alpha\prod_{q=1}^p s(q\rho_{\rm hi}).
\]
If $\rho$ is known, the bound holds with $\rho$ in place of $\rho_{\rm hi}$, and $\prod_{q\le p}s(q\rho)^2$ is the $(1,1)$ entry of the inverse information matrix of the scores $E-1,a_\rho,\dots,a_{p\rho}$. If $C_K$ is valid in the local experiments of every order, $\liminf_KK^{1/2}\E_0\mathrm{Leb}(\log C_K)=\infty$.
\end{theorem}

The sets $C_p$ are valid at every local alternative of order $p$ (Supplement, \S S13), so the theorem applies to them. For $\rho_{\rm hi}=-1/2$ the factors are $3$, $6$ and $10$ for $p=1,2,3$, and $\prod_{q\le p}s(q\rho_{\rm hi})\sim p^{1/|\rho_{\rm hi}|}/\Gamma(1+1/|\rho_{\rm hi}|)$: honest protection against a second term doubles the lower bound on the length at the Pareto law, and protection against all terms is impossible at the scale $K^{-1/2}$, although every exponent is known up to $\rho$. The array of the paper loses little against these constants: for the design of Section~\ref{sec:num}, $\sigma_p(\rho_{\rm hi})$ equals \sigmaOneHi{} and \sigmaTwoHi{} for $p=1,2$, against $3$ and $6$.

\emph{Strong identification for a fixed tail (not proved for samples).} For $p=1$, Theorem~\ref{thm:lb}(b) gives the constant $s(\rho)^2$ as $|\Lambda|\to\infty$ for interior $\rho$. For $p\ge2$ we have only information calculations, not a lower-bound theorem: if the coefficients $\Lambda_q$ may grow in any proportion, the inverse information of $\log\xi$ in the model with free exponent has worst case $\prod_{q\le p}s(q\rho)^2$; for a fixed distribution with $D_1\ne0$, however, $\Lambda_q/\Lambda_1\to0$ for $q\ge2$, only the derivative of the first term in $\rho$ is identified, and the corresponding constant is $s(\rho)\prod_{q\le p}s(q\rho)$, by the confluent form of Lemma~\ref{lem:muntz} (Supplement, \S S14). The analogue of Theorem~\ref{thm:lb}(b) for $p\ge2$, and any lower bound for samples in this regime, which needs local asymptotic normality along diverging coefficients, are open.

\section{Numerical results}\label{sec:num}

\subsection{The Gaussian limit}

Table~\ref{tab:limit} evaluates, in the Gaussian limit $\cG$ and for the grid $t=(1/16,\dots,1)$ with $\alpha=0.1$ and $\alpha_2=0.02$, the lower bound of Theorem~\ref{thm:lb}, the mean length of $C_\infty$ and of the hull of \citet{zhou2026v1}, and their coverages, in units of $K^{-1/2}$ on the $\log\xi$ scale. The bound is computed with the infimum over a finite set of $\rho^*$, which can only lower it, so the tabulated values are valid lower bounds. In every cell evaluated the coverage of $C_\infty$ was above $1-\alpha$ and its mean length was within a factor \limRatioMaxC{} of the bound; its length levelled off as $\Lambda$ grew, whereas the hull's length at its largest threshold grew linearly and was \limRatioMaxHull{} times the bound at the largest bias evaluated. At moderate bias, $\Lambda$ between about 16 and 64, the intersection $I$ of the hull over the grid was shorter than $C_\infty$ for several values of $\rho$. These are Monte Carlo values with \limDraws{} draws per cell on a finite set of cells; they illustrate Theorem~\ref{thm:width} and Corollary~\ref{cor:opt} and do not bound a supremum.

\begin{table}[t]
\centering\small
\caption{Gaussian limit, nominal $0.90$: lower bound $\mathrm{LB}$, mean length of the profiled set $C$ and of the hull of six bands at $k_{\max}$ and of its intersection $I$ over the grid (units $K^{-1/2}$, $\log\xi$ scale), and coverage. \limDraws{} draws per cell; the grid shape is $t=(1/16,\dots,1)$.}
\label{tab:limit}
\vspace{2pt}
\begin{tabular}{rrrrrrrr}
\toprule
$\rho$ & $\Lambda$ & LB & $C$ & $I$ & hull at $k_{\max}$ & cov.\ $C$ & cov.\ hull\\
\midrule
-2.00 & 0 & 7.97 & 10.42 & 12.28 & 13.3 & 0.936 & 0.955\\
-2.00 & 4 & 7.47 & 11.45 & 12.14 & 14.1 & 0.939 & 0.950\\
-2.00 & 16 & 5.59 & 16.39 & 14.19 & 23.7 & 0.942 & 0.947\\
-2.00 & 64 & 5.09 & 11.91 & 18.03 & 64.8 & 0.943 & 0.948\\
-2.00 & $10^{3}$ & 4.99 & 11.09 & 30.65 & 867.1 & 0.951 & 0.945\\
-2.00 & $10^{5}$ & 4.98 & 11.07 & 364.01 & 85724.3 & 0.944 & 0.950\\
-1.00 & 0 & 7.97 & 10.43 & 12.16 & 13.3 & 0.921 & 0.952\\
-1.00 & 4 & 8.13 & 10.78 & 12.24 & 13.5 & 0.954 & 0.952\\
-1.00 & 16 & 10.47 & 15.30 & 14.86 & 17.7 & 0.985 & 0.955\\
-1.00 & 64 & 11.02 & 31.68 & 23.99 & 41.1 & 0.986 & 0.986\\
-1.00 & $10^{3}$ & 10.63 & 30.47 & 69.71 & 497.4 & 0.991 & 0.999\\
-1.00 & $10^{5}$ & 10.63 & 30.49 & 3086.65 & 48759.9 & 0.989 & 1.000\\
-0.60 & 0 & 7.97 & 10.39 & 12.18 & 13.3 & 0.941 & 0.943\\
-0.60 & 4 & 8.03 & 10.52 & 12.12 & 13.4 & 0.947 & 0.945\\
-0.60 & 16 & 9.15 & 12.09 & 13.22 & 14.6 & 0.960 & 0.955\\
-0.60 & 64 & 13.52 & 23.05 & 20.43 & 27.3 & 0.975 & 0.977\\
-0.60 & $10^{3}$ & 18.92 & 53.99 & 85.40 & 282.2 & 0.984 & 0.997\\
-0.60 & $10^{5}$ & 18.90 & 53.91 & 5199.35 & 27242.1 & 0.989 & 1.000\\
-1.50 & 0 & 7.97 & 10.41 & 12.15 & 13.3 & 0.927 & 0.942\\
-1.50 & 4 & 8.03 & 11.06 & 12.19 & 13.7 & 0.957 & 0.947\\
-1.50 & 16 & 8.27 & 17.95 & 15.47 & 21.2 & 0.985 & 0.955\\
-1.50 & 64 & 7.44 & 20.57 & 22.28 & 54.7 & 0.985 & 0.969\\
-1.50 & $10^{3}$ & 7.38 & 21.11 & 48.36 & 709.9 & 0.990 & 0.991\\
-1.50 & $10^{5}$ & 7.38 & 21.16 & 1133.34 & 70009.9 & 0.987 & 1.000\\
-0.75 & 0 & 7.97 & 10.46 & 12.18 & 13.3 & 0.944 & 0.944\\
-0.75 & 4 & 8.07 & 10.53 & 12.19 & 13.4 & 0.948 & 0.947\\
-0.75 & 16 & 9.92 & 13.42 & 13.88 & 15.7 & 0.983 & 0.965\\
-0.75 & 64 & 14.29 & 27.67 & 23.02 & 32.8 & 0.984 & 0.982\\
-0.75 & $10^{3}$ & 14.48 & 41.49 & 82.53 & 367.0 & 0.983 & 1.000\\
-0.75 & $10^{5}$ & 14.47 & 41.44 & 4503.79 & 35724.1 & 0.992 & 1.000\\
-0.50 & 0 & 7.97 & 10.44 & 12.13 & 13.3 & 0.937 & 0.945\\
-0.50 & 4 & 8.00 & 10.48 & 12.16 & 13.3 & 0.947 & 0.940\\
-0.50 & 16 & 8.63 & 11.51 & 12.75 & 14.0 & 0.951 & 0.948\\
-0.50 & 64 & 11.73 & 20.28 & 18.28 & 23.6 & 0.946 & 0.944\\
-0.50 & $10^{3}$ & 15.47 & 36.83 & 72.63 & 224.2 & 0.945 & 0.938\\
-0.50 & $10^{5}$ & 15.94 & 39.65 & 5376.29 & 21438.6 & 0.953 & 0.954\\
\bottomrule
\end{tabular}
\end{table}

\begin{figure}[t]
\centering
\includegraphics[width=\textwidth]{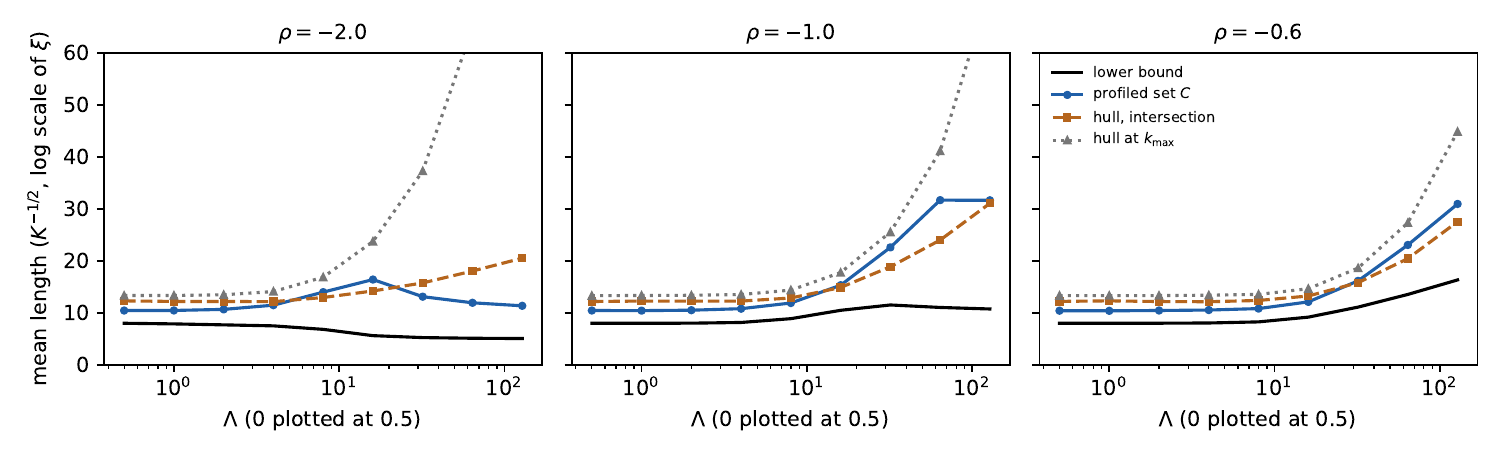}
\caption{Gaussian limit: lower bound and mean lengths against the bias level $\Lambda$ for three values of $\rho$.}
\label{fig:limit}
\end{figure}

\emph{The refined set (exploratory).} For the same design $2z_{1-\alpha/2}\bar\sigma_3=\Vlower$. With $\alpha_2=0.02$ the mean length of $H_\infty$ was \HweakLen{} for $\Lambda\le8$ at every $\rho$ evaluated, against $10.4$ to $11.5$ for $C_\infty$ and about $8$ for the pointwise bound (Table~\ref{tab:limit}); at $\Lambda=10^4$ it was within \HstrongGap{} per cent of $2c_1^\circ\sigma_3(\rho)F_{\chi^2_{N-3}}(c_2)$, the limit of the bound in Proposition~\ref{prop:refined}(c), at the interior values of $\rho$ evaluated, where the mean length of $C_\infty$ at the largest bias in Table~\ref{tab:limit} is about \CoverHmax{} times that limit. The largest mean length of $H_\infty$ over a grid of \HgridCells{} cells was \HgridMax{}. This is a Monte Carlo maximum over a finite grid, not an upper bound on $V_0$. These runs were not part of the pre-registered study.

\subsection{Pre-registered simulation}

The method, the comparators, two decision rules and the test seed were fixed before a single confirmatory run (Supplement, \S S10). Families: Burr with $\rho\in\{-0.5,-0.75,-1\}$, Fr\'echet ($\rho=-1$) and $|t_{1/\xi}|$ ($\rho=-2\xi$), with $\xi\in\{0.5,1\}$ and $n\in\{2000,20000\}$, \benchReps{} replications each; Burr with $\rho=-0.25$, outside $\cR=[-2,-0.5]$, reported but excluded. The grid is $K=\lfloor n^{0.65}\rfloor$ with five doubling thresholds for every method. Comparators: the union band of \citet{zhou2026v1} (frozen code) through its intersection over the grid, which like $C$ is a single set with simultaneous coverage; the snooping interval of \citet[eq.~15]{sasakiwang2024} with their rule-of-thumb bias bound; and, as a reference that uses $\rho$, the known-$\rho$ interval at $K$. The refined set $H$ was not part of the protocol; it is examined on samples in an exploratory study below.

\benchResultSentence{} The length comparison depends on $n$: the ratio of median lengths of $C$ and $I$ was \benchRatioSmall{} at $n=2000$, where $K=139$ and the smallest threshold is $k=8$, and \benchRatioLarge{} at $n=20000$. The union band and $C$ were both conservative, the union band more so. On this smaller grid the bias is smaller than in \citet{zhou2026v1}, and the snooping interval of \citet{sasakiwang2024} covered in all settings within $\cR$ and was the shortest. The set $C$ was empty in at most \benchEmptyMax{} of the replications of a setting. After the run we found that the computation of the union over $\cR$ could miss a narrow accepted interval at very large bias ($\Lambda\gtrsim10^5$); recomputing $C$ with the corrected code changed \sensChanged{} of the \sensWorlds{} confirmatory sets (Supplement, \S S10). Table~\ref{tab:bench} gives all settings.

\begin{table}[t]
\centering\footnotesize
\caption{Pre-registered simulation: coverage and median length (on the $\xi$ scale) of the profiled set $C$, of the intersection $I$ of the union band over the grid, and of the Sasaki--Wang snooping interval $H^S$; coverage of the known-$\rho$ oracle at $K$. Nominal $0.90$. $^\dagger$ outside $\cR$.}
\label{tab:bench}
\setlength{\tabcolsep}{3.5pt}
\begin{tabular}{lrrrrrrrrrrr}
\toprule
 & & & & \multicolumn{2}{c}{$C$} & \multicolumn{3}{c}{union band, $I$} & \multicolumn{2}{c}{$H^S$} & oracle\\
family & $\rho$ & $\xi$ & $n$ & cov. & length & cov. & length & $C/I$ & cov. & length & cov.\\
\midrule
$|t|$ & -1.00 & 0.5 & 2000 & 0.948 & 0.497 & 0.980 & 0.461 & 1.08 & 0.953 & 0.321 & 0.895\\
$|t|$ & -1.00 & 0.5 & 20000 & 0.938 & 0.216 & 0.953 & 0.252 & 0.86 & 0.995 & 0.207 & 0.905\\
$|t|$ & -2.00 & 1.0 & 2000 & 0.940 & 1.050 & 0.983 & 0.773 & 1.36 & 0.920 & 0.619 & 0.920\\
$|t|$ & -2.00 & 1.0 & 20000 & 0.948 & 0.435 & 0.988 & 0.455 & 0.96 & 0.985 & 0.406 & 0.900\\
Burr$^\dagger$ & -0.25 & 0.5 & 2000 & 0.792 & 0.641 & 0.547 & 0.609 & 1.05 & 0.025 & 0.409 & 0.693\\
Burr$^\dagger$ & -0.25 & 0.5 & 20000 & 0.705 & 0.308 & 0.482 & 0.297 & 1.04 & 0.000 & 0.225 & 0.748\\
Burr$^\dagger$ & -0.25 & 1.0 & 2000 & 0.833 & 1.254 & 0.907 & 1.307 & 0.96 & 0.018 & 0.797 & 0.730\\
Burr$^\dagger$ & -0.25 & 1.0 & 20000 & 0.652 & 0.607 & 0.848 & 0.723 & 0.84 & 0.000 & 0.453 & 0.757\\
Burr & -0.50 & 0.5 & 2000 & 0.970 & 0.504 & 0.955 & 0.485 & 1.04 & 0.930 & 0.339 & 0.900\\
Burr & -0.50 & 0.5 & 20000 & 0.935 & 0.223 & 0.948 & 0.242 & 0.92 & 0.995 & 0.215 & 0.910\\
Burr & -0.50 & 1.0 & 2000 & 0.935 & 1.027 & 0.978 & 0.896 & 1.15 & 0.958 & 0.696 & 0.882\\
Burr & -0.50 & 1.0 & 20000 & 0.965 & 0.450 & 0.985 & 0.503 & 0.89 & 0.995 & 0.440 & 0.922\\
Burr & -0.75 & 0.5 & 2000 & 0.950 & 0.506 & 0.965 & 0.464 & 1.09 & 0.950 & 0.325 & 0.927\\
Burr & -0.75 & 0.5 & 20000 & 0.930 & 0.214 & 0.955 & 0.249 & 0.86 & 0.988 & 0.210 & 0.900\\
Burr & -0.75 & 1.0 & 2000 & 0.925 & 1.042 & 0.968 & 0.829 & 1.26 & 0.950 & 0.657 & 0.885\\
Burr & -0.75 & 1.0 & 20000 & 0.940 & 0.433 & 0.975 & 0.467 & 0.93 & 0.990 & 0.422 & 0.885\\
Burr & -1.00 & 0.5 & 2000 & 0.930 & 0.521 & 0.953 & 0.464 & 1.12 & 0.945 & 0.317 & 0.897\\
Burr & -1.00 & 0.5 & 20000 & 0.943 & 0.212 & 0.968 & 0.248 & 0.85 & 0.995 & 0.204 & 0.917\\
Burr & -1.00 & 1.0 & 2000 & 0.920 & 1.012 & 0.980 & 0.791 & 1.28 & 0.927 & 0.633 & 0.890\\
Burr & -1.00 & 1.0 & 20000 & 0.938 & 0.432 & 0.978 & 0.460 & 0.94 & 0.998 & 0.414 & 0.882\\
Fr\'echet & -1.00 & 0.5 & 2000 & 0.945 & 0.520 & 0.973 & 0.465 & 1.12 & 0.938 & 0.314 & 0.897\\
Fr\'echet & -1.00 & 0.5 & 20000 & 0.917 & 0.219 & 0.970 & 0.257 & 0.85 & 0.985 & 0.205 & 0.897\\
Fr\'echet & -1.00 & 1.0 & 2000 & 0.940 & 1.063 & 0.985 & 0.784 & 1.36 & 0.927 & 0.624 & 0.907\\
Fr\'echet & -1.00 & 1.0 & 20000 & 0.950 & 0.434 & 0.983 & 0.460 & 0.94 & 0.993 & 0.411 & 0.927\\
\bottomrule
\end{tabular}
\end{table}

\emph{Post hoc, same samples as \citet{zhou2026v1}.} On the samples of the earlier confirmatory study, regenerated from its seed, the median length of $C$ was between \pvRatioMin{} and \pvRatioMax{} times that of the intersection of the union band (median \pvRatioMed) in the settings within $\cR$, with coverage between \pvCovMin{} and \pvCovMax{}; the snooping interval covered as little as \pvSWmin{} for Burr with $\rho=-0.5$, where its rule-of-thumb bound is too small.

\subsection{Sensitivity (exploratory)}

After the confirmatory study we varied, one at a time, the largest threshold, the range $\cR$ and the next-order term, on samples from the quantile function $U(t)=t^{\xi}(1+t^{\rho}+a_2t^{\rho_2})$ with $\xi=1$, $\rho\in\{-0.5,-1\}$ and \sensReps{} replications per setting (Supplement, \S S11). These runs are exploratory: the settings were chosen after the confirmatory results were known, and they are reported in full. \sensKSentence{} \sensRSentence{} \sensRemSentence{}

\subsection{The refined set on samples (exploratory)}

The refined set was implemented on the extended-Pareto estimators of samples and examined in a study whose protocol was written and committed before the first run but after all other results were known; it is exploratory (Supplement, \S S12). Samples are the $K+1$ largest of $n\in\{10^6,10^9\}$ draws from $U(t)=t^{\xi}(1+at^{\rho}+a_2t^{\rho_2})$, with $K=\lfloor n^{0.6}\rfloor$ and $a$ chosen so that the standardised leading bias at $K$ is $\Lambda\in\{0,1,4,16,64\}$, for $\rho\in\{-0.5,-1,-2\}$; further settings add a third-order term, a logarithmic factor outside the class, a value of $\rho$ outside $\cR$, and $\xi=0.5$; \rvCells{} settings, \rvReps{} replications each. In the \rvValidCells{} settings that satisfy the assumptions with $\Lambda^2/K^{1/2}\le0.5$, the coverage of $H$ was between \rvHcovMin{} and \rvHcovMax{} and that of $C$ between \rvCcovMin{} and \rvCcovMax{} (nominal $0.90$; the 95\% interval of the smallest value contains $0.90$), the largest fraction of empty sets was \rvEmptyMax{}, and the median length of $H$ was \rvRatioMin{} to \rvRatioMax{} times that of $C$, as in the Gaussian limit at weak identification. $H$ was shorter than $C$ in \rvShorterCells{} setting, with ratio \rvShorterRatio{}, at $n=10^9$, $\rho=-2$, $\Lambda=64$, where $\Lambda^2/K^{1/2}=\rvShorterCond$ and the theory does not apply. When that quantity was large the coverage of $C$ fell as low as \rvStressCcov{} (at $\Lambda^2/K^{1/2}=\rvStressCond$, where the coverage of $H$ was \rvStressHcov), which shows that the condition $K^{1/2}\varepsilon_n^2\to0$ cannot simply be dropped; the coverage of $H$ in these settings was at least \rvStressHmin. With a third-order term or a logarithmic factor the coverage was at least \rvBCcovMin{} for $C$ and \rvBHcovMin{} for $H$; with $\rho=-0.25$ outside $\cR$ and $\Lambda\le4$ the coverage of $C$ was \rvOutCcov. The snooping interval with its rule-of-thumb bound, whose length does not shrink with $K$, covered at $n=10^9$ but was at least \rvSWratioBig{} times as long as $C$; at $n=10^6$ it was \rvSWratioSmall{} times as long as $C$ at small bias and its coverage fell to \rvSWcovMinSmall{} at large bias. In one setting ($n=10^6$, $\rho=-2$, $\Lambda=64$) the bias is as large as the Pareto term, the generating quantile function is not monotone at the top threshold, and \rvFailures{} of \rvReps{} samples were rejected as invalid; no numerical failure occurred elsewhere. These runs use one family and do not establish properties beyond the settings shown.

\subsection{The set of order two (exploratory)}

A study whose protocol was committed before its run (Supplement, \S S13) evaluated $C_2$ on the $K+1$ largest of $n\in\{10^6,10^9\}$ draws from $U(t)=t^\xi(1+at^\rho)$, with $a$ set so that the standardised leading bias at $K=\lfloor n^{0.6}\rfloor$ is $\Lambda$ between $0$ and $128$, and on Burr samples; \hoCells{} settings, \hoReps{} replications each. In the \hoValid{} settings with $|\Lambda|^3/K\le1/2$, where the conditions of Theorem~\ref{thm:orderp} are plausible for $p=2$, the coverage of $C_2$ was between \hoCovMin{} and \hoCovMax{} and its empty-set rate at most \hoEmptyMax{}. At small bias ($\Lambda^2/K^{1/2}\le0.05$) the median length of $C_2$ was \hoRatioMin{} to \hoRatioMax{} times that of $C$, close to the ratio $2$ of the M\"untz constants of Theorem~\ref{thm:price} at $\rho_{\rm hi}=-1/2$. At $\Lambda=128$, outside the conditions of Theorem~\ref{thm:cov}, the coverage of $C$ fell to \hoBigCmin{} while that of $C_2$ was at least \hoBigTwoMin{}. These sample sizes test the asymptotic statements; they are not evidence about practice.

\subsection{Realistic sample sizes (exploratory)}\label{sec:realistic}

A study whose protocol was committed before the run (Supplement, \S S15) evaluated, at $n\in\{10^3,10^4,10^5\}$ and $K=\lfloor n^\kappa\rfloor$, $\kappa\in\{0.5,0.65,0.8\}$, with five doubling thresholds and \rnReps{} replications per setting, the sets $C$ and $C_2$, the order-1 interval at the true $\rho$, the Hill interval at $K$, the extended-Pareto interval with $\rho$ fixed at $-1$, and the snooping interval of \citet{sasakiwang2024} with its rule-of-thumb bound. \rnNotComp{} of the \rnCells{} settings ($n=10^3$, $\kappa=0.5$, smallest threshold $k=1$) could not be computed.

In the \rnInside{} remaining settings with a distribution in the class (Burr, Fr\'echet, $|t_\nu|$), the smallest coverage was \rnCovOneMin{} for $C$ and \rnCovTwoMin{} for $C_2$ (nominal $0.90$), against \rnCovKnownOneMin{} for the order-1 interval with the true $\rho$, \rnCovFixedMin{} with $\rho$ fixed at $-1$, and \rnCovHillMin{} for both the Hill interval and the snooping interval; these four fell below $0.85$ in \rnCovKnownOneBelow{}, \rnCovFixedBelow{}, \rnCovHillBelow{} and \rnCovSWBelow{} of the \rnInside{} settings. The price is length: the median length of $C_2$ was \rnRatioMin{} to \rnRatioMax{} times that of $C$ (median \rnRatioMed), and $C$ was itself several times longer than the intervals that failed. Empty sets occurred in at most \rnEmptyInOne{} (for $C$) and \rnEmptyInTwo{} (for $C_2$) of the samples of a setting. With $K\le100$ the set $C_2$ was unbounded in up to \rnInfTwoSmall{} of the samples, as expected when $c_1\sigma_2\ge K^{1/2}$; for $K>100$ it never was. At the Pareto law the mean of $K^{1/2}$ times the length of $\log C$ was at least \rnParOneMin{} over the settings, above the bound $\ell_\alpha s(\rho_{\rm hi})=\priceOne$ of Theorem~\ref{thm:price}, and for $C_2$ at least \rnParTwoMin{}, above $\ell_\alpha s(\rho_{\rm hi})s(2\rho_{\rm hi})=\priceTwo$; the ratio of median lengths was \rnParRatioMin{} to \rnParRatioMax{}, against the ratio $2$ of the bounds.

Outside the class the picture changes. With a free third-order exponent the coverage of $C$ fell to \rnFreeOneMin{} while that of $C_2$ stayed between \rnFreeTwoMin{} and \rnFreeTwoMax{}; with a logarithmic second-order term $C$ fell to \rnLogOneMin{} and $C_2$ to \rnLogTwoMin{}; with $\rho=-0.25\notin\cR$ the coverage of $C$ fell to \rnOutOneMin{} and that of $C_2$ to \rnOutTwoMin{}. All settings are reported in the Supplement, \S S15. The study is exploratory: one seed, few families, and no correction for multiplicity.

\section{Application: Danish fire insurance losses}\label{sec:danish}

The data are the $n=\danishN$ large fire insurance claims of \citet{mcneil1997}, read at run time from the R package \texttt{evir}; no data are redistributed. On the grid $K=\lfloor n^{0.65}\rfloor$ ($k=\danishKs$) the profiled set is \danishC, against \danishI{} for the intersection of the union band and \danishSW{} for the snooping interval; the first-order 90\% interval at the Guillou--Hall threshold $k=\danishGH$ is \danishHill. Every $\rho'\in\cR$ passed the specification test, so the data do not exclude any $\rho$ in the range at these thresholds and $C$ is the union of the intervals over the whole range: this is the weakly identified regime, in which the length of $C$ reflects the least favourable $\rho$. On the larger grid $K=\lfloor n^{0.75}\rfloor$ the profiled set is \danishCvone{}; the two sets overlap on \danishOverlap. That grid is outside the conditions of Theorem~\ref{thm:cov} for $\rho\in[-0.75,-0.5]$, and the difference between the two sets is a reminder that the choice of $K$ remains the analyst's. Independence of the claims is a conventional assumption here, not a verified one.

\section{Discussion}\label{sec:disc}

The results separate three costs. The nonparametric remainder fixes the order of the length, through the largest admissible $K$ (Theorem~\ref{thm:rate}). The power terms of the expansion do not change that order, even when their standardised size diverges, because their directions are known up to $\rho$ and can be projected out (Theorems~\ref{thm:len} and \ref{thm:orderp}). Not knowing $\rho$, and protecting against more terms, costs constants: the efficiency at the least favourable $\rho$ when the bias is small and the efficiency of joint estimation when it is large (Theorem~\ref{thm:lb}), and a M\"untz product for each additional order (Theorem~\ref{thm:price}). A single procedure pays a bounded multiple of these in the Gaussian limit without being told which regime it is in.

\emph{Limitations.} The guarantees for samples are asymptotic: coverage and a stochastic bound on the length, uniformly over a class with a parametric leading part and an envelope on the remainder; we prove no bound on the expected length for samples. The standardised leading bias may diverge, but only more slowly than $K^{p/(2p+2)}$ for the set of order $p$; in simulations with larger bias the coverage of $C$ failed. The class ties the higher exponents to multiples of $\rho$; tails with a free third-order exponent are covered only when that exponent is beyond $\tau_*$. The condition on $K$ involves a lower bound on the exponent of the remainder, which the data cannot check, and the sets do not adapt their threshold, their order or their range to the data. The lower bounds at the scale $K^{-1/2}$ concern procedures based on the relative excesses, hold in local experiments, and are not claimed to be sharp. The refined set of Section~\ref{sec:strong} is efficient under strong identification in the Gaussian limit but about three times as long as $C$ under weak identification, in the limit and on samples. In the pre-registered simulation the length of $C$ was larger than that of the earlier union band at $n=2000$ and smaller at $n=20000$, so the pre-registered length criterion was not met; where the bias is small and a good bias bound is available, the snooping interval of \citet{sasakiwang2024} is shorter. When the second-order term is as large as the Pareto term, no method we evaluated covered.

\emph{Open problems.} (i) The minimax expected length over the whole parameter space of the Gaussian array, $V_0$, lies between $2z_{1-\alpha/2}\bar\sigma_3$ and a finite upper bound; equality on the left is open. (ii) For a fixed tail with several orders, the efficiency constant under strong identification is $s(\rho)\prod_{q\le p}s(q\rho)$ in the local Gaussian picture; a lower bound for samples in that regime needs local asymptotic normality along diverging coefficients, and with it the best attainable constant as a function of the fraction of the sample used would follow. (iii) Choosing $K$, $\cR$ and $p$ from the data with honest guarantees is not addressed; by the results of Section~\ref{sec:classes} and by \citet{carpentierkim2014}, some knowledge about the remainder must enter.

\emph{Reproducibility.} Code, frozen configurations, raw simulation outputs and the scripts that generate every number, table and figure are in the repository of the paper; every numerical statement is generated from stored outputs, and confirmatory and exploratory outputs are kept in separate directories.

\begin{acks}[Acknowledgments]
\textbf{Statement on the use of AI tools.} A general-purpose AI assistant (Claude, Anthropic) was used in a supporting role, under the author's direction. \emph{Proof development:} the author developed, wrote and checked all proofs of the paper and the supplement; the assistant was used as an additional check of the proofs (re-derivations, audits, and numerical and symbolic verification) and to help locate and correct errors. \emph{Writing and exposition:} the text was written by the author. \emph{Supporting tasks:} the code, the simulations, the data analysis, the literature review and the bibliography are the author's work; the assistant was used to help check and debug them. The author chose the problem and the direction of the research and is responsible for all content of the submission.
\end{acks}
\begin{supplement}
\stitle{Supplement to ``Honest confidence sets for the tail index under second-order bias of unknown exponent''}
\sdescription{Proofs of all results, numerical checks, computational details, the protocol of the pre-registered simulation, the exploratory studies and the realistic-sample-size study.}
\end{supplement}
\bibliographystyle{spr-ims-nameyear}
\bibliography{references}
\end{document}


\begin{frontmatter}
\title{Supplement to ``Honest confidence sets for the tail index under second-order bias of unknown exponent''}
\runtitle{Supplement: tail-index confidence sets}
\begin{aug}
\author[A]{\inits{Z.}\fnms{Ziyi}~\snm{Zhou}\ead[label=e1]{ellen.zy.syuu@gmail.com}}
\address[A]{Independent Researcher, Montr\'eal, Canada\printead[presep={,\ }]{e1}}
\end{aug}
\end{frontmatter}

Notation is that of the paper. $E\sim\mathrm{Exp}(1)$; $a_r(E)=(1-r)e^{rE}-1$; $s(r)=(1-r)/|r|$; $\beta(\rho,r)=\rho(1-r)(r-\rho)/\{r(1-\rho)(1-\rho-r)\}$; $\psi_r$ is the influence function of the extended-Pareto estimator at working value $r$, divided by $\xi$: $\psi_r(E)=A_r(E-1)-B_r(1-r)\{e^{rE}-(1-r)^{-1}\}$ with $A_r=(1-r)^2r^{-2}$ and $B_r=(1-2r)(1-r)r^{-3}$, so that $\E\psi_r(E)=0$, $\operatorname{var}\psi_r(E)=s(r)^2$ (Lemma~\ref{lem:lin}) and the bias factor is $\beta(\rho,r)$ (proof of Theorem~1). These facts are derived here and do not rely on \citet{zhou2026v1}. Algebraic identities are also checked by computer algebra (\texttt{scripts/verify\_lemmas\_symbolic.py}) and, independently of the paper's closed forms, in \texttt{scripts/audit/independent\_checks.py}. Section and result numbers without the prefix S refer to the paper.

\section{The model class}

\begin{lemma}\label{lem:H}
Under Assumption~1, for $u\ge x_0$ and $y\ge1$, with $\varepsilon=Du^{\rho/\xi}$ and $\varpi=u^{-\tau/\xi}$,
\[
\frac{q_u(y)}{p(y)}=1+\xi\varepsilon\,h_\rho(y)+r_u(y),\qquad
\frac{\bar F(uy)}{\bar F(u)}=y^{-1/\xi}\{1+\varepsilon(y^{\rho/\xi}-1)+\tilde r_u(y)\},
\]
where $q_u(y)=uf(uy)/\bar F(u)$, $p(y)=\xi^{-1}y^{-1/\xi-1}$, $h_\rho(y)=\xi^{-1}\{(1-\rho)y^{\rho/\xi}-1\}$ and $\sup_{y\ge1}(|r_u(y)|+|\tilde r_u(y)|)\le M_1(\varepsilon^2+\varpi)$ whenever $|\varepsilon|+M\varpi\le1/2$, with $M_1$ depending continuously on $(\rho,M)$ only. The Burr, Fr\'echet and absolute Student-$t$ distributions satisfy Assumption~1 with $\tau=2|\rho|$.
\end{lemma}

\begin{proof}
Integrating the density, $\bar F(x)=Cx^{-1/\xi}\{1+Dx^{\rho/\xi}+\bar r(x)\}$ with $|\bar r(x)|\le M(1+\tau)^{-1}x^{-\tau/\xi}$. Then $q_u(y)/p(y)=\{1+\varepsilon(1-\rho)y^{\rho/\xi}+r(uy)\}/\{1+\varepsilon+\bar r(u)\}$ with $|r(uy)|\le M\varpi$ since $y\ge1$. Expanding the denominator gives $1+\varepsilon\{(1-\rho)y^{\rho/\xi}-1\}+O(\varepsilon^2+\varpi)$ uniformly in $y\ge1$, and $\varepsilon\{(1-\rho)y^{\rho/\xi}-1\}=\xi\varepsilon h_\rho(y)$. The survival statement is the same computation with the integrated form. Members: for Burr, $\bar F(x)=x^{-1/\xi}(1+x^{\rho/\xi})^{1/\rho}$, so $D=1/\rho$ and the density is a convergent power series in $x^{\rho/\xi}$ for large $x$; for Fr\'echet, $f(x)=\xi^{-1}x^{-1/\xi-1}\exp(-x^{-1/\xi})$ gives $\rho=-1$, $D=-1/2$; for $|T|$ with $T\sim t_\nu$, $f(x)=c'x^{-\nu-1}\{1-\nu(\nu+1)x^{-2}/2+O(x^{-4})\}$, so $\xi=1/\nu$, $\rho=-2\xi$ and $x^{-4}=x^{2\rho/\xi}$.
\end{proof}

\section{The Pareto array: linearisation and limit covariance}

This section is self-contained. Let $V_1\ge\dots\ge V_k$ be the log-excesses, divided by $\xi$, of the $k$ largest observations of a Pareto sample over the $(k+1)$th largest. By R\'enyi's representation \citep{renyi1953} there are independent standard exponential variables $E_1,E_2,\dots$ (the normalised spacings, $E_q=q$ times the $q$th spacing of the log order statistics) with $V_i=\sum_{q=i}^kE_q/q$; the $E_q$ do not depend on $k$, and the multiset $\{V_i\}$ is an independent standard exponential sample of size $k$. Thresholds are indexed so that the threshold at $k_j$ is the $(k_j+1)$th largest observation; $k_j=\lfloor t_jK\rfloor$, $t_m=1$, and $k_j/K\to t_j$.

\begin{lemma}[linearisation]\label{lem:lin}
For a working value $r<0$ let $T^*=k^{1/2}\{\Psi(\bar v,\bar m)-1\}$ be the standardised estimator of the proof of Theorem~1 on the Pareto sample. Then, as $k\to\infty$,
\[
T^*=k^{-1/2}\sum_{i\le k}\psi_r(V_i)+o_P(1)=k^{-1/2}\sum_{q\le k}(E_q-1)\,w_r(q/k)+o_P(1),\qquad w_r(u)=A_r-B_rr\,u^{-r},
\]
and $\E\psi_r(E)=0$, $\operatorname{var}\psi_r(E)=\int_0^1w_r^2=s(r)^2$.
\end{lemma}

\begin{proof}
\emph{First equality.} $\bar v$ and $\bar m_0=k^{-1}\sum_ie^{rV_i}$ are means of an independent sample, with $\E e^{rE}=(1-r)^{-1}$, and $\bar m=\bar m_0-r(\bar v-1)k^{-1}\sum_iV_ie^{rV_i}+O_P(k^{-1})=\bar m_0-r(1-r)^{-2}(\bar v-1)+o_P(k^{-1/2})$. $\Psi$ is a polynomial with $\partial\Psi/\partial\bar v=1$ and $\partial\Psi/\partial\bar m=-c_rr/(1-r)$ at $(1,(1-r)^{-1})$, so the delta method gives the influence function
$(E-1)-c_rr(1-r)^{-1}[\{e^{rE}-(1-r)^{-1}\}-r(1-r)^{-2}(E-1)]$. Since $1+c_rr^2(1-r)^{-3}=1+(1-2r)r^{-2}=A_r$ and $c_rr(1-r)^{-1}=B_r(1-r)$, this is $\psi_r$. The mean and variance are elementary integrals.

\emph{Second equality.} Put $L=k^{-1/2}\sum_i\psi_r(V_i)$ and $\hat L=k^{-1/2}\sum_q(E_q-1)w_r(q/k)$. Then $\operatorname{var}L=s(r)^2$ exactly, $\operatorname{var}\hat L=k^{-1}\sum_qw_r(q/k)^2\to\int_0^1w_r^2=s(r)^2$ ($w_r$ is continuous on $[0,1]$), and we show $\operatorname{cov}(L,\hat L)\to\int_0^1w_r^2$, so that $\E(L-\hat L)^2\to0$. For a differentiable $g$ of at most linear growth, $\E\{g(E)(E-1)\}=\E\{Eg'(E)\}$ (integration by parts, since $\{-ee^{-e}\}'=(e-1)e^{-e}$). As $V_i$ depends on $E_q$ only for $q\ge i$, with derivative $1/q$,
\[
\operatorname{cov}(L,\hat L)=k^{-1}\sum_{q\le k}w_r(q/k)\,q^{-1}\sum_{i\le q}\E\{E_q\psi_r'(V_i)\}.
\]
$\psi_r'(e)=A_r-B_r(1-r)re^{re}$ is bounded and Lipschitz, $\E V_i=\sum_{q=i}^k1/q=\log(k/i)+O(1/i)$ and $\operatorname{var}V_i\le2/i$, so $|\E\{E_q\psi_r'(V_i)\}-\psi_r'(\log(k/i))|\le ci^{-1/2}$, and $q^{-1}\sum_{i\le q}\psi_r'(\log(k/i))=(q/k)^{-1}\int_0^{q/k}\psi_r'(-\log v)\,dv+O(q^{-1})$ because $v\mapsto\psi_r'(-\log v)=A_r-B_r(1-r)rv^{-r}$ is bounded and monotone. The integral equals $(q/k)\,w_r(q/k)$ by direct computation. Hence $\operatorname{cov}(L,\hat L)=k^{-1}\sum_qw_r(q/k)^2+O(k^{-1}\sum_qq^{-1/2})\to\int_0^1w_r^2$.
\end{proof}

\begin{proposition}\label{prop:sigma}
The Pareto array $T^*$ converges in distribution to $G\sim N(0,\Sigma)$ with
\begin{align*}
\Sigma_{(j,l),(j',l')}&=(t_jt_{j'})^{-1/2}\int_0^{t_j\wedge t_{j'}}w_{r_l}(s/t_j)\,w_{r_{l'}}(s/t_{j'})\,ds\\
&=\Bigl(\frac{t_j}{t_{j'}}\Bigr)^{1/2}\operatorname{cov}\bigl\{\psi_{r_l}(E),\psi_{r_{l'}}(E+\log(t_{j'}/t_j))\bigr\}\qquad(t_j\le t_{j'}).
\end{align*}
The second expression is the closed form used in the implementation (\texttt{limit\_cov}). $\Sigma$ is positive definite whenever the $t_j$ are distinct and the working values are distinct.
\end{proposition}

\begin{proof}
\emph{Convergence and the first expression.} By Lemma~\ref{lem:lin}, applied at each $(j,l)$ with the same $E_q$, $T^*_{jl}=k_j^{-1/2}\sum_{q\le k_j}(E_q-1)w_{r_l}(q/k_j)+o_P(1)$. Every linear combination is a sum of independent centred variables with coefficients $O(K^{-1/2})$, so the Lindeberg condition holds, and the covariance of two such sums is $(k_jk_{j'})^{-1/2}\sum_{q\le k_j\wedge k_{j'}}w_{r_l}(q/k_j)w_{r_{l'}}(q/k_{j'})$, a Riemann sum of a continuous function that converges to the first expression.

\emph{The second expression.} Let $\varphi_l(v)=\psi_{r_l}(-\log v)$ on $(0,1]$, so that $\psi_{r_l}(E)=\varphi_l(e^{-E})$ with $e^{-E}$ uniform, and let $(\mathsf Cf)(u)=u^{-1}\int_0^uf$. Integrating by parts, $u\,w_{r_l}(u)=\int_0^u\{-v\varphi_l'(v)\}dv=-u\varphi_l(u)+\int_0^u\varphi_l$ (the boundary term vanishes because $v\varphi_l(v)\to0$), that is $w_{r_l}=(\mathsf C-I)\varphi_l$. Two facts about $\mathsf C$ on $L^2[0,1]$: (i) it commutes with the dilations $(\mathsf D_\theta f)(u)=f(\theta u)$, $0<\theta\le1$, since $u^{-1}\int_0^uf(\theta v)dv=(\theta u)^{-1}\int_0^{\theta u}f$; (ii) $\langle(\mathsf C-I)f,(\mathsf C-I)g\rangle=\langle f,g\rangle-\int f\int g$. For (ii), with $F(u)=\int_0^uf$, $G(u)=\int_0^ug$, integration by parts gives $\int_0^1FGu^{-2}du=-F(1)G(1)+\langle f,\mathsf Cg\rangle+\langle\mathsf Cf,g\rangle$, the boundary term at $0$ vanishing because $|F(u)G(u)|/u\le\|f1_{[0,u]}\|\,\|g1_{[0,u]}\|$. Now let $t_j\le t_{j'}$ and $\theta=t_j/t_{j'}$. Substituting $s=t_ju$, the first expression is $\theta^{1/2}\int_0^1w_{r_l}(u)w_{r_{l'}}(\theta u)\,du=\theta^{1/2}\langle(\mathsf C-I)\varphi_l,(\mathsf C-I)\mathsf D_\theta\varphi_{l'}\rangle$ by (i), which by (ii) and $\int\varphi_l=\E\psi_{r_l}(E)=0$ equals $\theta^{1/2}\langle\varphi_l,\mathsf D_\theta\varphi_{l'}\rangle=\theta^{1/2}\E\{\psi_{r_l}(E)\psi_{r_{l'}}(E-\log\theta)\}$.

\emph{Positive definiteness.} $\Sigma$ is the Gram matrix of $g_{jl}(s)=t_j^{-1/2}w_{r_l}(s/t_j)1\{s\le t_j\}$ in $L^2[0,1]$. Suppose $\sum_{jl}c_{jl}g_{jl}=0$ almost everywhere. On $(t_{m-1},t_m]$ only $j=m$ contributes, so $c_{m1}w_{r_1}(s)+c_{m2}w_{r_2}(s)=0$ on an interval; since $A_r\ne0$, $B_rr\ne0$ and $1,s^{-r_1},s^{-r_2}$ are linearly independent on any interval, $c_{m1}=c_{m2}=0$. Proceed downwards in $j$.
\end{proof}

\emph{Remarks.} (a) The second expression also has a direct derivation: the top $k_j$ excesses over the threshold at $k_j$ are independent of that threshold and of the observations below it, and each equals its excess over the lower threshold at $k_{j'}$ minus the gap between the two thresholds, which converges to $\log(t_{j'}/t_j)$. (b) All identities of this section, for symbolic $r_1,r_2<0$ and a symbolic gap, are verified by computer algebra in \texttt{scripts/audit/verify\_covariance\_symbolic.py}, including the transcription of the implemented closed form; regression tests compare both expressions on random designs. (c) For the design of the paper the eigenvalues of $\Sigma$ lie between \sigMinEig{} and \sigMaxEig{}, and a Monte Carlo covariance of the exact Pareto array at $K=20000$ (\covSims{} samples) agreed with $\Sigma$: the eigenvalues of $\Sigma^{-1/2}\hat\Sigma\Sigma^{-1/2}$ lay in $[\covWhiteMin,\covWhiteMax]$.

\section{The coupling and Theorem 1}

Given $X_{n-K,n}=u>x_0$, the $K$ largest observations divided by $u$ are, in random order, an independent sample $Y_1,\dots,Y_K$ with survival function $\bar Q_u(y)=\bar F(uy)/\bar F(u)$. Put $E^*_i=-\log\bar Q_u(Y_i)$; these are independent standard exponential for every $u$.

\begin{lemma}\label{lem:coupling}
Under Assumption~1 there is $\varepsilon_0>0$ such that for $|\varepsilon(u)|+\varpi(u)\le\varepsilon_0$ the map $E^*\mapsto\xi^{-1}\log Y$ is increasing and $\xi^{-1}\log Y_i=E^*_i+\varepsilon(e^{\rho E^*_i}-1)+\varrho_i$ with $\max_i|\varrho_i|\le M_2(\varepsilon^2+\varpi)$.
\end{lemma}

\begin{proof}
Write $w=\xi^{-1}\log y$. By Lemma~\ref{lem:H}, $E^*=w-g(w)$ with $g(w)=\log\{1+\varepsilon(e^{\rho w}-1)+\tilde r_u(e^{\xi w})\}=\varepsilon(e^{\rho w}-1)+O(\varepsilon^2+\varpi)$ uniformly in $w\ge0$. Moreover $dE^*/dw=\{q_u(y)/p(y)\}/\{\bar Q_u(y)y^{1/\xi}\}=1-\varepsilon\rho e^{\rho w}+O(\varepsilon^2+\varpi)$ uniformly, so $dE^*/dw\in[1/2,2]$ for small $\varepsilon_0$ and the map is an increasing bijection of $[0,\infty)$. Hence $|w-E^*|=|g(w)|=O(|\varepsilon|+\varpi)$ and $w=E^*+\varepsilon(e^{\rho E^*}-1)+\varepsilon\{e^{\rho w}-e^{\rho E^*}\}+O(\varepsilon^2+\varpi)=E^*+\varepsilon(e^{\rho E^*}-1)+O(\varepsilon^2+\varpi)$, because $|e^{\rho w}-e^{\rho E^*}|\le|\rho||w-E^*|$.
\end{proof}

\begin{proof}[Proof of Theorem 1]
\emph{Threshold.} $X_{n-K,n}/U(n/K)\to1$ in probability and $\varepsilon$, $\varpi$ are power functions, so $\varepsilon(X_{n-K,n})=O_P(|\varepsilon_n|)$, $\varpi(X_{n-K,n})=O_P(\varpi_n)$ and $X_{n-K,n}>x_0$ with probability tending to one. Write $\varepsilon$, $\varpi$ for the values at the random threshold.

\emph{Order statistics.} By Lemma~\ref{lem:coupling} the order of the $Y_i$ is the order of the $E^*_i$. Let $E^*_{(1)}>\dots>E^*_{(K)}$ and $E^*_{(K+1)}=0$. At threshold $k_j$ the log-excesses are $V_i^{(j)}=\xi^{-1}\log\{Y_{(i)}/Y_{(k_j+1)}\}$, $i\le k_j$, and with $V^{*(j)}_i=E^*_{(i)}-E^*_{(k_j+1)}$ and $d_j=E^*_{(k_j+1)}$,
\[
V_i^{(j)}=V_i^{*(j)}+\varepsilon e^{\rho d_j}\bigl(e^{\rho V_i^{*(j)}}-1\bigr)+\varrho^{(j)}_i,\qquad\max_i|\varrho^{(j)}_i|\le2M_2(\varepsilon^2+\varpi).
\]
The array $V^*$ is the log-excess array of an exact Pareto sample. Let $T^*$ be the estimator array computed from it.

\emph{Smooth structure.} With $\bar v=k^{-1}\sum_iV_i$ and $\bar m=k^{-1}\sum_i\exp(rV_i/\bar v)$, the estimator at working value $r$ is $\hat\xi/\xi=\Psi(\bar v,\bar m)=\bar v-c_r\bar v\{\bar m-(1-r)^{-1}\}r/(1-r)$, $c_r=(1-2r)(1-r)^3r^{-4}$, a polynomial. The function $g_r(v,\bar v)=\exp(rv/\bar v)$ has first and second partial derivatives bounded by a constant multiple of $(1+v+v^2)e^{rv/(2\bar v)}$, which is bounded on $v\ge0$, $\bar v\in[1/2,2]$, because $r<0$.

\emph{Perturbation.} On the event $\bar v^*\in[1/2,2]$, whose probability tends to one, the displayed relation and the bounds on $g_r$ give $\bar v=\bar v^*+\varepsilon e^{\rho d_j}\overline{\phi(V^*)}+O(\varepsilon^2+\varpi)$ and $\bar m=\bar m^*+\varepsilon e^{\rho d_j}L'_j+O(\varepsilon^2+\varpi)$, where $\phi(v)=e^{\rho v}-1$, $L'_j$ is a finite combination of sample means of $\partial_vg_r(V^*_i,\bar v^*)\phi(V^*_i)$, $\partial_{\bar v}g_r(V_i^*,\bar v^*)$ and $\phi(V^*_i)$, and the $O(\cdot)$ terms are bounded by deterministic multiples of $\varepsilon^2+\varpi$. Hence $\hat\xi_j(r)/\xi-\hat\xi^*_j(r)/\xi=\varepsilon e^{\rho d_j}L_j+O(\varepsilon^2+\varpi)$, with $L_j$ a smooth function of finitely many sample means of bounded functions of $V^{*(j)}$.

\emph{The linear term.} Given $d_j$, the multiset $\{V^{*(j)}_i\}$ is an independent standard exponential sample of size $k_j$ \citep{renyi1953}, so $L_j=\ell(\rho,r)+O_P(k_j^{-1/2})$, where $\ell(\rho,r)$ is the derivative at $\epsilon=0$ of $\Psi$ evaluated at the law of $E+\epsilon\phi(E)$. At $\epsilon=0$, $\bar v=1$, $\bar m=(1-r)^{-1}$, $\partial\Psi/\partial\bar v=1$, $\partial\Psi/\partial\bar m=-c_rr/(1-r)$, $d\bar v/d\epsilon=\E\phi(E)=\rho/(1-\rho)$ and
$d\bar m/d\epsilon=r\,\E[e^{rE}\{\phi(E)-E\rho/(1-\rho)\}]=r\{(1-r-\rho)^{-1}-(1-r)^{-1}-\rho(1-\rho)^{-1}(1-r)^{-2}\}=\rho^2r^2/\{(1-r)^2(1-r-\rho)(1-\rho)\}$, so
\[
\ell(\rho,r)=\frac{\rho}{1-\rho}-\frac{(1-2r)\rho^2}{r(1-r-\rho)(1-\rho)}=\frac{\rho(1-r)(r-\rho)}{r(1-\rho)(1-\rho-r)}=\beta(\rho,r).
\]
Also $d_j=\log(K/k_j)+O_P(k_j^{-1/2})$, so $e^{\rho d_j}=t_j^{-\rho}\{1+O_P(K^{-1/2})\}$.

\emph{Assembly.} $k_j^{1/2}\varepsilon e^{\rho d_j}L_j=K^{1/2}\varepsilon\,t_j^{1/2-\rho}\{\beta(\rho,r_l)+O_P(K^{-1/2})\}=\Lambda_nb_{jl}(\rho)+O_P(|\varepsilon|)$ and $k_j^{1/2}O(\varepsilon^2+\varpi)=O\{K^{1/2}(\varepsilon^2+\varpi)\}$.
\end{proof}

\section{Coverage and length}

Throughout, $Y_{jl}=k_j^{1/2}\hat\xi_j(r_l)=\xi\{k_j^{1/2}+T_{jl}\}$ and $|k_j^{1/2}-(t_jK)^{1/2}|\le k_j^{-1/2}$, so $Y=\xi\{K^{1/2}d+T^*+\Lambda_nb(\rho)+R\}$ with the rounding error included in $R$; under the conditions of Theorems~2 and 3, $R=o_P(1)$. For $\rho'\in\cR$ write $A(\rho')=WD(\rho')$, $A^+=(A^{\rm T}A)^{-1}A^{\rm T}$, $a(\rho')=W^{\rm T}A(\rho')^{+\rm T}e_1$, so that $\|W^{-\rm T}a(\rho')\|=\sigma(\rho')$, and $P_{\rho'}$ for the projection on the columns of $A(\rho')$.

\begin{proof}[Proof of Theorem 2]
Let $A=A(\rho)$ at the true $\rho$. Since $e_1^{\rm T}A^+Wd=1$ and $e_1^{\rm T}A^+Wb(\rho)=0$,
$\hat\xi(\rho)=\xi\{1+K^{-1/2}a(\rho)^{\rm T}(T^*+R)\}$, so the pivot $K^{1/2}\{\hat\xi(\rho)/\xi-1\}=a(\rho)^{\rm T}(T^*+R)$ converges to $N\{0,\sigma(\rho)^2\}$ whatever $\Lambda_n$ is. Likewise $(I-P_\rho)W$ annihilates $d$ and $b(\rho)$, so $J(\rho)=\{\xi/\hat\xi(\rho)\}^2\|(I-P_\rho)W(T^*+R)\|^2\dto\|(I-P_\rho)WG\|^2\sim\chi^2_{N-2}$, jointly with the pivot. In the limit $WG\sim N(0,I)$ (Proposition~\ref{prop:sigma}); $a(\rho)^{\rm T}G$ is a function of $P_\rho WG$ and the residual a function of $(I-P_\rho)WG$, so the two limits are independent. Their joint law puts no mass on the boundary of $\{|z|\le c_1\sigma(\rho),\,w\le c_2\}$, so the probability of that event tends to $(1-\alpha_1)(1-\alpha_2)=1-\alpha$. On the event, $\hat\xi(\rho)>0$ eventually, $\rho$ is in the index set of the union, and $\xi$ lies in the interval indexed by $\rho$, which is equivalent to $|K^{1/2}\{\hat\xi(\rho)/\xi-1\}|\le c_1\sigma(\rho)$.
\end{proof}

\begin{proof}[Proof of Theorem 3]
\emph{Uniform remainders.} Write $\bar u=u^{\rho/\xi}$, so that $\varepsilon(u)=D\bar u$ and $|\varepsilon|\le\bar D\bar u$. In Lemmas~\ref{lem:H} and \ref{lem:coupling} every remainder is bounded by a constant times $\bar u^2+\varpi$, with a constant that depends continuously on $(\rho,\bar D,\bar M)$, and in the proof of Theorem~1 the stochastic terms are sample means of functions of standard exponential variables that are bounded uniformly in $\rho\in\cR$, so Chebyshev's inequality bounds them uniformly. Hence over $\Hclass$ the remainder in Theorem~1 is $O_P\{\bar u+K^{1/2}(\bar u^2+\varpi)\}$ uniformly, evaluated at the random threshold, and the bias term is $\Lambda_nb(\rho)$ with $\Lambda_n=K^{1/2}D\bar u(X_{n-K,n})$, which may be arbitrarily small or large; the proof of Theorem~2 does not use its size.

\emph{Rate, with each $F$'s own $\xi$.} There is $x_1$, depending on the constants of $\Hclass$ only, such that $\tfrac12Cx^{-1/\xi}\le\bar F(x)\le\tfrac32Cx^{-1/\xi}$ for $x\ge x_1$ and all $F\in\Hclass$. The lower bound gives $U_F(t)^{1/\xi}\ge\tfrac12C_{\rm lo}t$ once $t$ is large enough that $U_F(t)\ge x_1$, which holds uniformly because $\bar F(x_1)\ge\tfrac12C_{\rm lo}x_1^{-1/\xi_{\rm lo}}$. Since $\rho<0$ and $\tau\ge\tau_*$, $\bar u_n=\{U_F(n/K)^{1/\xi}\}^{\rho}\le c(n/K)^{\rho_{\rm hi}}$ and $\varpi_n\le c(n/K)^{-\tau_*}$ uniformly; thus $\sup_FK^{1/2}(\bar u_n^2+\varpi_n)\le c'K^{1/2}(n/K)^{-\tau^\circ}\to0$.

\emph{Threshold.} Let $x_n=\tfrac12U_F(n/K)$. By the two-sided bound on $\bar F$ and its expansion, $\bar F(x_n)/\bar F\{U_F(n/K)\}\ge2^{1/\xi_{\rm hi}}\{1-o(1)\}$ uniformly, so $n\bar F(x_n)\ge(1+2\gamma)K$ for large $n$ with $\gamma=(2^{1/\xi_{\rm hi}}-1)/4>0$. By Chebyshev's inequality, $\Prob_F(X_{n-K,n}<x_n)=\Prob\{\mathrm{Bin}(n,\bar F(x_n))<K\}\le n\bar F(x_n)/\{n\bar F(x_n)-K\}^2\le(1+2\gamma)/(4\gamma^2K)\to0$ uniformly in $F$ (the bound is decreasing in $n\bar F(x_n)$ on $[(1+2\gamma)K,\infty)$). On the complement, $\bar u(X_{n-K,n})\le2^{|\rho_{\rm lo}|/\xi_{\rm lo}}\bar u_n$ and $\varpi(X_{n-K,n})\le2^{\tau/\xi_{\rm lo}}\varpi_n$, and $X_{n-K,n}>\bar x$ eventually, uniformly. (If $\tau$ is unbounded over the class replace $\varpi$ by $u^{-\tau_*/\xi}$ throughout.) Hence $\sup_F\Prob_F(\|R\|>\eta)\to0$ for every $\eta>0$.

\emph{The $F$-free part, uniformly in $\rho$.} The array $T^*$ has a law that depends on neither $F$ nor $\rho$, and $T^*\dto G$, which has a nonsingular Gaussian law. For $\rho\in\cR$ the pair $(\text{pivot},J)$ at the true $\rho$ is $(a(\rho)^{\rm T}(T^*+R),\ \{\xi/\hat\xi(\rho)\}^2\|B_\rho(T^*+R)\|^2)$ with $B_\rho=(I-P_\rho)W$ and $\xi/\hat\xi(\rho)=\{1+K^{-1/2}a(\rho)^{\rm T}(T^*+R)\}^{-1}$; $a(\rho)$ and $B_\rho$ are continuous on the compact $\cR$, hence bounded. Fix $\eta>0$. On an event whose probability tends to one uniformly in $F$, $\|R\|\le\eta$ and $|\hat\xi(\rho)/\xi-1|\le\eta$, and there the event $\{|\text{pivot}|\le c_1\sigma(\rho),\ J\le c_2\}$ contains $\{T^*\in S_\rho^{-}\}$, where $S_\rho^{-}=\{g:\ |a(\rho)^{\rm T}g|\le c_1\sigma(\rho)-c\eta,\ \|B_\rho g\|\le c_2^{1/2}(1-\eta)-c\eta\}$ and $c=\sup_\rho(\|a(\rho)\|+\|B_\rho\|)$. We claim $\sup_{\rho\in\cR}|\Prob(T^*\in S^{-}_\rho)-\Prob(G\in S^{-}_\rho)|\to0$. If not, there are $\delta>0$ and $\rho_n\to\rho_0\in\cR$ (along a subsequence, by compactness) with $|\Prob(T^*\in S^-_{\rho_n})-\Prob(G\in S^-_{\rho_n})|\ge\delta$. The map $(g,\rho)\mapsto(a(\rho)^{\rm T}g,\|B_\rho g\|)$ is jointly continuous, so $(a(\rho_n)^{\rm T}T^*,\|B_{\rho_n}T^*\|)$ and $(a(\rho_n)^{\rm T}G,\|B_{\rho_n}G\|)$ both converge in distribution to $(a(\rho_0)^{\rm T}G,\|B_{\rho_0}G\|)$, whose law has a continuous distribution function on $\R\times(0,\infty)$; the thresholds $c_1\sigma(\rho_n)-c\eta$ converge, and by P\'olya's theorem convergence of distribution functions to a continuous limit is uniform, so both probabilities converge to $\Prob(G\in S^-_{\rho_0})$, a contradiction. (The sets $S^-_\rho$ are convex, and the claim also follows from the classical fact that convex sets form a uniformity class for weak convergence to an absolutely continuous law; the argument above avoids that citation.) Finally, the law of $(a(\rho)^{\rm T}G/\sigma(\rho),\|B_\rho G\|^2)$ is $N(0,1)\otimes\chi^2_{N-2}$ for every $\rho$ and $\sigma$ is bounded away from $0$ on $\cR$, so $\Prob(G\in S^{-}_\rho)\to(1-\alpha_1)(1-\alpha_2)$ as $\eta\to0$ uniformly in $\rho$. Let $n\to\infty$ and then $\eta\to0$.
\end{proof}

\begin{proof}[Proof of Theorem 4]
Let $g(\rho',\rho)=a(\rho')^{\rm T}b(\rho)$, the bias of the centre at $\rho'$ per unit of $\Lambda$, $\kappa(\rho',\rho)=\|(I-P_{\rho'})Wb(\rho)\|$, $\bar\sigma=\max_{\cR}\sigma$ and $M=\sup_{\rho'\ne\rho}|g|/\kappa$, which is finite by Lemma~1 (see the proof of Theorem~7). Put $Z=W(T^*+R)$; by the proof of Theorem~3, $\|Z\|$ is bounded in probability uniformly over $\Hclass$. For every $\rho'\in\cR$,
\[
\hat\xi(\rho')/\xi=1+K^{-1/2}\{a(\rho')^{\rm T}W^{-1}Z+\Lambda_ng(\rho',\rho)\},\qquad
(I-P_{\rho'})WY/\xi=(I-P_{\rho'})Z+\Lambda_n(I-P_{\rho'})Wb(\rho),
\]
and $|a(\rho')^{\rm T}W^{-1}Z|\le\bar\sigma\|Z\|$. If $\rho'$ is accepted then $\hat\xi(\rho')>0$ and $\|(I-P_{\rho'})WY\|\le c_2^{1/2}\hat\xi(\rho')$, so
\[
|\Lambda_n|\kappa(\rho',\rho)\le\|Z\|+c_2^{1/2}\hat\xi(\rho')/\xi\le\|Z\|+c_2^{1/2}\{1+K^{-1/2}(\bar\sigma\|Z\|+M|\Lambda_n|\kappa(\rho',\rho))\}.
\]
For $K^{1/2}\ge2c_2^{1/2}M$ this gives $|\Lambda_n|\kappa(\rho',\rho)\le2S$ with $S=\|Z\|+c_2^{1/2}(1+\bar\sigma\|Z\|)$, and therefore
$|K^{1/2}\{\hat\xi(\rho')/\xi-1\}|\le\bar\sigma\|Z\|+M|\Lambda_n|\kappa(\rho',\rho)\le\bar\sigma\|Z\|+2MS=:V$, simultaneously for all accepted $\rho'$ and whatever the value of $\Lambda_n$. Every point $x$ of the interval indexed by an accepted $\rho'$ satisfies $(1-VK^{-1/2})/(1+c_1\bar\sigma K^{-1/2})\le x/\xi\le(1+VK^{-1/2})/(1-c_1\bar\sigma K^{-1/2})$, so $|\log(x/\xi)|\le2(V+c_1\bar\sigma)K^{-1/2}$ once $(V+c_1\bar\sigma)K^{-1/2}\le1/2$. Since $V$ is bounded in probability uniformly over $\Hclass$, the claim follows with $B=2(B_0+c_1\bar\sigma)$, $B_0$ a uniform $(1-\eta)$-quantile bound for $V$.
\end{proof}

\begin{lemma}[validity in the local experiment]\label{lem:localvalid}
In the local experiment of Section~5, $\liminf_K\Prob_\theta(\xi_K\in C_K)\ge1-\alpha$ for every $\theta=(h,\rho,\Lambda)\in\R\times\cR\times\R$, where $C_K$ is the profiled set computed from the $K$ relative excesses (with the grid $k_j=\lfloor t_jK\rfloor$ inside the sample, the largest threshold being $K-1$).
\end{lemma}

\begin{proof}
The survival function of $p_{\xi}(1+\eta h_{\rho,\xi})$ is exactly $y^{-1/\xi}\{1+\eta\xi^{-1}(y^{\rho/\xi}-1)\}$, so Lemma~\ref{lem:coupling} holds with $\varepsilon=\eta_K/\xi_K=\Lambda K^{-1/2}$, $\varpi=0$ and a remainder $O(\varepsilon^2)$ uniformly. The proof of Theorem~1 then applies, with no threshold step, and gives $T=T^*+\Lambda b(\rho)+O_P(K^{-1/2}+\Lambda^2K^{-1/2})$ with $\xi_K$ in place of $\xi$. The proof of Theorem~2 applies.
\end{proof}

\section{Classes and the honest rate}

\begin{proof}[Proof of Proposition 1]
A member of $\Eclass(\tau_*,\bar M)$ satisfies Assumption~1 with $D=0$, $\tau=\tau_*$ and any $\rho\in\cR$. For $F\in\Hclass$ and $x\ge x_0\ge1$, $|D(1-\rho)x^{\rho/\xi}+r(x)|\le\bar D(1+|\rho_{\rm lo}|)x^{\rho_{\rm hi}/\xi}+\bar Mx^{-\tau_*/\xi}\le A_1x^{-|\rho_{\rm hi}|/\xi}$ because $\tau_*>|\rho_{\rm hi}|$. \emph{Strictness.} If $D\ne0$ and $|\rho|<\tau_*\le\tau$, the bracket of the density is $1+D(1-\rho)x^{\rho/\xi}\{1+o(1)\}$, which is not $1+O(x^{-\beta/\xi})$ for any $\beta>|\rho|$; the constants $(\xi,C)$ of a representation are determined by $F$, so no other representation exists. For the oscillating density, suppose it satisfied Assumption~1 with some $(\rho',D',\tau',M')$, $\rho'\in\cR$, $\tau'\ge\tau_*$. Then $c\sin(\log x)x^{\rho_{\rm hi}/\xi}=D'(1-\rho')x^{\rho'/\xi}+r'(x)$ and, multiplying by $x^{-\rho_{\rm hi}/\xi}$, $c\sin(\log x)=D'(1-\rho')x^{(\rho'-\rho_{\rm hi})/\xi}+o(1)$. The right side converges as $x\to\infty$ (to $D'(1-\rho')$ if $\rho'=\rho_{\rm hi}$ and to $0$ otherwise) and the left side does not.
\end{proof}

\begin{proof}[Proof of Theorem 5]
Fix $\eta\in(0,1-\alpha)$, and let $p=p_n=\{2\eta/(c_\beta A)\}^{2/(2\beta+1)}n^{-1/(2\beta+1)}$, $x_n=p^{-\xi_0}$ and $\theta_n=\xi_0c_\beta Ap^{\beta}$. For $\theta\in[0,\theta_n]$ put $\xi_\theta=\xi_0+\theta$ and let $F_\theta$ have survival function $x^{-1/\xi_0}$ on $[1,x_n]$ and $x_n^{-1/\xi_0}(x/x_n)^{-1/\xi_\theta}$ on $(x_n,\infty)$.

\emph{Membership.} $F_\theta$ has tail index $\xi_\theta$ and density $C_\theta\xi_\theta^{-1}x^{-1/\xi_\theta-1}\{1+r_\theta(x)\}$ with $C_\theta=x_n^{-a}$, $a=1/\xi_0-1/\xi_\theta=\theta/(\xi_0\xi_\theta)$, $r_\theta=0$ on $(x_n,\infty)$ and $1+r_\theta(x)=(\xi_\theta/\xi_0)(x_n/x)^{a}$ on $[1,x_n]$. Since $\theta_n\log x_n\to0$, for large $n$ we have $a\log x_n\le1$, $C_\theta\in[C_{\rm lo},C_{\rm hi}]$, $\xi_\theta\in[\xi_{\rm lo},\xi_{\rm hi}]$ and $\theta/\xi_0\le1$. With $v=\log(x_n/x)\in[0,\log x_n]$ and $e^{t}\le1+2t$ on $[0,1]$,
$0\le r_\theta(x)\le\theta/\xi_0+2av(1+\theta/\xi_0)\le(\theta/\xi_0)(1+4v/\xi_\theta)$, while $Ax^{-\beta/\xi_\theta}=Ax_n^{-\beta/\xi_\theta}e^{\beta v/\xi_\theta}\ge Ap^{\beta}(1+\beta v/\xi_\theta)$. As $(1+4t)/(1+\beta t)\le1/c_\beta$ for $t\ge0$, $r_\theta(x)\le Ax^{-\beta/\xi_\theta}$ follows from $\theta/\xi_0\le c_\beta Ap^{\beta}$. So $F_\theta\in\Eclass(\beta,A)$ with $x_0=1$.

\emph{Distance.} $F_0$ and $F_\theta$ agree on $[1,x_n]$, which has probability $1-p$, and beyond $x_n$ their conditional laws are Pareto with indices $\xi_0$ and $\xi_\theta$. With $a_0=1/\xi_0>a_\theta=1/\xi_\theta$ the Hellinger affinity of these is $2(a_0a_\theta)^{1/2}/(a_0+a_\theta)$, so $1-\int(f_0f_\theta)^{1/2}=p(a_0^{1/2}-a_\theta^{1/2})^2/(a_0+a_\theta)\le p(a_0-a_\theta)^2/(8a_\theta^2)=p\theta^2/(8\xi_0^2)$. For the product measures the total variation distance is at most $\{2n(1-\int(f_0f_\theta)^{1/2})\}^{1/2}\le\theta(np)^{1/2}/(2\xi_0)\le c_\beta Ap^{\beta+1/2}n^{1/2}/2=\eta$.

\emph{Integration.} For large $n$ and every $\theta\in[0,\theta_n]$, $\Prob_{F_0}(\xi_\theta\in C_n)\ge\Prob_{F_\theta}(\xi_\theta\in C_n)-\eta\ge1-\alpha-\eta-o(1)$, where the $o(1)$ is uniform in $\theta$ by the uniform coverage assumption. Let $\mathcal L_n=\mathrm{Leb}(C_n\cap[\xi_0,\xi_0+\theta_n])\le\theta_n$. By Tonelli's theorem (the set $\{(x,t):t\in C_n(x)\}$ is assumed measurable) $\E_{F_0}\mathcal L_n=\int_0^{\theta_n}\Prob_{F_0}(\xi_0+\theta\in C_n)\,d\theta\ge\theta_n\{1-\alpha-\eta-o(1)\}$, and $\theta_n=\xi_0(2\eta)^{2\beta/(2\beta+1)}(c_\beta A)^{1/(2\beta+1)}n^{-\beta/(2\beta+1)}$. This gives (a) on taking the supremum over $\eta$. For (b), Markov's inequality applied to $\theta_n-\mathcal L_n\ge0$ gives $\Prob_{F_0}(\mathcal L_n<\theta_n/2)\le2\,\E_{F_0}(\theta_n-\mathcal L_n)/\theta_n\le2(\alpha+\eta)+o(1)$.
\end{proof}

The construction was checked numerically (\texttt{check\_lower\_bound\_construction}): for four parameter settings and $n$ up to $10^8$ the ratio of $r_\theta$ to the envelope stayed below \lbEnvMax{} and the total variation bound was at most $\eta$.

\section{The local lower bound and the Gaussian limit}

\begin{lemma}[transfer]\label{lem:transfer}
Under Assumption~1, if $u=u_n$ satisfies $K^{1/2}\varepsilon(u)\to\Lambda$ and $K^{1/2}\varpi(u)\to0$, the squared Hellinger distance between $q_u^{\otimes K}$ and $\{p(1+\xi\varepsilon(u)h_\rho)\}^{\otimes K}$ is $O\{K(\varepsilon^2+\varpi)^2\}\to0$.
\end{lemma}

\begin{proof}
With $g=p(1+\xi\varepsilon h_\rho)\ge p/2$ for small $\varepsilon$ and $|\sqrt a-\sqrt b|\le|a-b|/\sqrt b$, $H^2(q_u,g)\le\int(q_u-g)^2/g=\int pr_u^2/(1+\xi\varepsilon h_\rho)\le2M_1^2(\varepsilon^2+\varpi)^2$ by Lemma~\ref{lem:H}; the Hellinger affinity of products is the product of affinities, so $H^2(q_u^{\otimes K},g^{\otimes K})\le KH^2(q_u,g)$.
\end{proof}

\emph{Scope.} Theorem~6 is a statement about the local experiment. Lemma~\ref{lem:transfer} shows that, conditionally on a threshold at which the remainder is negligible, the relative excesses of a member of the class are asymptotically indistinguishable from it. We do not claim a lower bound for procedures that use the whole sample; the rate statement for those is Theorem~5.

\begin{proof}[Proof of Theorem 6]
\emph{Local asymptotic normality (direct).} Work with $E_i=\xi^{-1}\log Y_i$, standard exponential under the Pareto base $\Prob_0$. Under $\theta=(h,\rho,\Lambda)$, with $\delta=hK^{-1/2}$, the variable $E_i e^{-\delta}$ has density $e^{-x}\{1+\Lambda K^{-1/2}a_\rho(x)\}$, because $\eta_Kh_{\rho,\xi_K}=\Lambda K^{-1/2}a_\rho(\xi_K^{-1}\log y)$. Hence
\[
\log\frac{d\Prob_\theta}{d\Prob_0}=\sum_{i\le K}\Bigl[-\delta+E_i(1-e^{-\delta})+\log\bigl\{1+\Lambda K^{-1/2}a_\rho(E_ie^{-\delta})\bigr\}\Bigr].
\]
The function $a_\rho$ is bounded with bounded derivatives, $E_i(1-e^{-\delta})-\delta=\delta(E_i-1)-\tfrac12\delta^2E_i+O(\delta^3E_i)$, $a_\rho(E_ie^{-\delta})=a_\rho(E_i)-\delta E_ia_\rho'(E_i)+O(\delta^2E_i^2)$ and $\log(1+x)=x-\tfrac12x^2+O(x^3)$. By the law of large numbers, with $\E\{Ea_\rho'(E)\}=\E\{(E-1)a_\rho(E)\}=\langle E-1,a_\rho\rangle$ (integration by parts),
\[
\log\frac{d\Prob_\theta}{d\Prob_0}=\Delta_K\{h(E-1)+\Lambda a_\rho\}-\tfrac12\|h(E-1)+\Lambda a_\rho\|^2+o_P(1),\qquad\Delta_K(f)=K^{-1/2}\sum_if(E_i),
\]
under $\Prob_0$, and jointly for finitely many $\theta$ by the multivariate central limit theorem. No general differentiability-in-quadratic-mean theorem is needed. For $\theta_A=(0,\rho,\Lambda)$ and $\theta_B=(h,\rho^*,\Lambda^*)$ it follows, by Le Cam's third lemma \citep[Chapter~6]{vandervaart1998}, that $L_K=\log d\Prob_A/d\Prob_B$ converges under $\Prob_B$ to $N(-D^2/2,D^2)$ and under $\Prob_A$ to $N(D^2/2,D^2)$, with $D=\|h(E-1)+\Lambda^*a_{\rho^*}-\Lambda a_\rho\|$.

\emph{Two points.} Let $\phi_K=1\{\xi_{K,h}\notin C_K\}$, a test of $\Prob_B$ with $\limsup\E_B\phi_K\le\alpha$. For every $K$ and $c$, the Neyman--Pearson lemma gives $\E_A\phi_K-e^c\E_B\phi_K\le\E_A1\{L_K>c\}-e^c\E_B1\{L_K>c\}$, and the right side converges to the same quantity for the Gaussian pair. Choosing $c$ so that the Gaussian likelihood ratio test has level $\alpha$ yields $\limsup\E_A\phi_K\le1-\Phi(z_{1-\alpha}-D)$, that is $\liminf\Prob_A(\xi_{K,h}\in C_K)\ge\Phi(z_{1-\alpha}-D)$. Taking the supremum over a countable dense set of $(\rho^*,\Lambda^*)$ replaces $D$ by $D_{\rho,\Lambda}(h)$.

\emph{Integration.} By Fubini's theorem, $K^{1/2}\E_A\mathrm{Leb}(\log C_K)=\int\Prob_A(\xi_{K,h}\in C_K)\,dh$ with $\xi_{K,h}=\xi e^{h/K^{1/2}}$, and Fatou's lemma gives the bound.

(a) At $\Lambda=0$, $\min_{\Lambda^*}\|h(E-1)+\Lambda^*a_{\rho^*}\|^2=h^2\{1-c^2/d\}$ with $c=\rho^*/(1-\rho^*)$, $d=\rho^{*2}/(1-2\rho^*)$, which equals $h^2/s(\rho^*)^2$; so $D=|h|/\max_{\cR}s$ and $\int\Phi(z_{1-\alpha}-|h|/\sigma)dh=\sigma\ell_\alpha$.

(b) Write $f_0=E-1$, $a=a_\rho$, $a'=\partial_\rho a_\rho$, and let $s_3$ be defined by $\min_{v,u}\|hf_0+va+ua'\|=|h|/s_3$. \emph{Upper bound on $D$}: with $\rho^*=\rho+u/\Lambda$ (admissible for large $|\Lambda|$ because $\rho$ is interior) and $\Lambda^*=\Lambda+v$, $\Lambda^*a_{\rho^*}-\Lambda a=va+ua'+O\{(u^2+|uv|)/|\Lambda|\}$ in $L^2$, so $D_{\rho,\Lambda}(h)\le|h|/s_3+o(1)$ for each $h$ and $\liminf\mathrm{LB}_\alpha\ge\ell_\alpha s_3$ by Fatou's lemma. \emph{Lower bound on $D$}: fix $\tau>0$. If $|\rho^*-\rho|\ge\tau$, then $\|hf_0+\Lambda^*a_{\rho^*}-\Lambda a\|\ge|\Lambda|\operatorname{dist}(a,\operatorname{span}\{f_0,a_{\rho^*}\})\ge|\Lambda|c_\tau$ with $c_\tau>0$, because $E$ is not a linear combination of $1,e^{\rho E},e^{\rho^*E}$ for $\rho^*\ne\rho$ and the distance is continuous on the compact set of such $\rho^*$. If $|\rho^*-\rho|<\tau$, put $v=\Lambda^*-\Lambda$ and $u=\Lambda^*(\rho^*-\rho)$; Taylor's theorem in $L^2$ gives $\Lambda^*a_{\rho^*}-\Lambda a=va+ua'+r$ with $\|r\|\le C_\cR\tau|u|$. The Gram matrix of $(f_0,a,a')$ is positive definite with smallest eigenvalue $\gamma>0$, so $\|hf_0+va+ua'\|\ge\max(|h|/s_3,\gamma^{1/2}|u|)$ and $D\ge(1-C_\cR\tau\gamma^{-1/2})|h|/s_3$ when $C_\cR\tau<\gamma^{1/2}$ and $|\Lambda|\ge|h|/(c_\tau s_3)$. \emph{Domination}: for every $(\rho^*,\Lambda^*)$, $D\ge|h|\operatorname{dist}(f_0,\operatorname{span}\{a_\rho,a_{\rho^*}\})\ge c_0|h|$ with $c_0=\inf_{r,r'\in\cR}\operatorname{dist}(f_0,\operatorname{span}\{a_r,a_{r'}\})>0$, where on the diagonal the span is read as $\operatorname{span}\{a_r,\partial_ra_r\}$; positivity follows from linear independence of $E$ from $\{1,e^{rE},e^{r'E}\}$ and from $\{1,e^{rE},Ee^{rE}\}$, and continuity on the compact $\cR^2$. Dominated convergence with the integrable bound $\Phi(z_{1-\alpha}-c_0|h|)$ gives $\limsup\mathrm{LB}_\alpha\le\ell_\alpha s_3/(1-C_\cR\tau\gamma^{-1/2})$; let $\tau\to0$.

(c) The information matrix of $(E-1,a_\rho,\partial_\rho a_\rho-\E\partial_\rho a_\rho)$ under $\mathrm{Exp}(1)$ has entries in closed form; its inverse has $(1,1)$ entry $\{(1-\rho)/\rho\}^4=s(\rho)^4$, while the inverse of the leading $2\times2$ block has $(1,1)$ entry $s(\rho)^2$ (symbolic verification, function \texttt{journal\_info\_matrix}). So $s_3=s^2$.
\end{proof}

\begin{proof}[Proof of Lemma 1]
Whitening by the invertible $W$ preserves linear independence, so work with $d_{jl}=t_j^{1/2}$ and $b_{jl}(\rho)=t_j^{1/2-\rho}\beta(\rho,r_l)$. Recall that $\beta(\rho,r)=0$ if and only if $r=\rho$, the other factors being nonzero for $\rho,r<0$; so $\beta(\rho,r_1)$ and $\beta(\rho,r_2)$ are not both zero. Suppose $c_0d+c_1b(\rho)+c_2b(\rho')=0$ with $\rho\ne\rho'$. Dividing the $(j,l)$ entry by $t_j^{1/2}$, for each $l$ the function $c_0+c_1\beta(\rho,r_l)t^{-\rho}+c_2\beta(\rho',r_l)t^{-\rho'}$ vanishes at the $m\ge3$ points $t_j$. By Rolle's theorem its derivative $t^{-\rho-1}\{-\rho c_1\beta(\rho,r_l)-\rho'c_2\beta(\rho',r_l)t^{\rho-\rho'}\}$ has two positive zeros; the factor in braces is monotone in $t$, so it vanishes identically, and since $\rho,\rho'\ne0$ and $\rho\ne\rho'$, $c_1\beta(\rho,r_l)=c_2\beta(\rho',r_l)=0$, whence also $c_0=0$. This holds for $l=1,2$, so $c_1=c_2=0$. For the derivative, $\partial_\rho\{t^{-\rho}\beta(\rho,r)\}=t^{-\rho}\{\partial_\rho\beta(\rho,r)-\beta(\rho,r)\log t\}$, and $c_0d+c_1b(\rho)+c_2\partial_\rho b(\rho)=0$ gives, for each $l$, with $v=\log t$, a function $c_0+e^{-\rho v}(\gamma_1+\gamma_2v)$, $\gamma_2=-c_2\beta(\rho,r_l)$, with three real zeros. Its derivative $e^{-\rho v}\{\gamma_2-\rho\gamma_1-\rho\gamma_2v\}$ then has two zeros, so the linear factor vanishes identically: $\rho\gamma_2=0$ and $\gamma_2=\rho\gamma_1$, hence $\gamma_1=\gamma_2=0$ and $c_0=0$. So $c_2\beta(\rho,r_l)=0$ for both $l$, hence $c_2=0$, and then $\gamma_1=c_1\beta(\rho,r_l)+c_2\partial_\rho\beta(\rho,r_l)=0$ gives $c_1=0$.
\end{proof}

\begin{proof}[Proof of Theorem 7]
Coverage in $\cG$: at the true $\rho$, $\hat h(\rho)-h=a(\rho)^{\rm T}(X-hd-\Lambda b(\rho))\sim N(0,\sigma(\rho)^2)$ and $J_\infty(\rho)\sim\chi^2_{N-2}$ are independent, as in the proof of Theorem~2, and the event that both are within their critical values has probability exactly $1-\alpha$. \emph{Length.} With $g$ and $\kappa$ as in the proof of Theorem~4, both are smooth on $\cR^2$ and vanish on the diagonal; $\kappa(\rho',\rho)>0$ off the diagonal and $\kappa(\rho',\rho)/|\rho'-\rho|\to\|(I-P_\rho)W\partial_\rho b(\rho)\|>0$ on it, by Lemma~1, while $g(\rho',\rho)/(\rho'-\rho)$ extends continuously. Hence $M=\sup|g|/\kappa<\infty$ on the compact $\cR^2$. Write $G_0=W(X-hd-\Lambda b(\rho))\sim N(0,I)$. If $\rho'$ is accepted, $\|(I-P_{\rho'})(G_0+\Lambda Wb(\rho))\|\le c_2^{1/2}$, so $|\Lambda|\kappa(\rho',\rho)\le c_2^{1/2}+\|G_0\|$ and $|\hat h(\rho')-h|\le\bar\sigma\|G_0\|+M(c_2^{1/2}+\|G_0\|)$. The union is contained in an interval of length $2\sup_{\rm accepted}|\hat h(\rho')-h|+2c_1\bar\sigma$, and $\E\|G_0\|\le N^{1/2}$. Hence $\sup_{\rho,\Lambda}\E\,\mathrm{Leb}(C_\infty)\le2c_1\bar\sigma+2\bar\sigma N^{1/2}+2M(c_2^{1/2}+N^{1/2})$.
\end{proof}

For $t=(1/16,\dots,1)$ and $\cR=[-2,-0.5]$, on a $401\times401$ log-spaced grid of $\cR^2$: $\min\kappa/|\log(-\rho')-\log(-\rho)|=\condNkappa$, $\min\|(I-P_\rho)W\partial_\rho b\|=\condNderiv$, and $M=\Mconst$ (\texttt{scripts/journal\_condition\_N.py}; an independent implementation on a $161\times161$ grid gave the same first two values). Positivity is Lemma~1; the values are numerical.

\section{The refined set and the minimax constant}

In this section we whiten: replace $X$, $d$, $b$ by $WX$, $Wd$, $Wb$, so that $\cG$ is $X\sim N\{hd+\Lambda b(\rho),I_N\}$, $N\ge4$, and write $G=X-hd-\Lambda b(\rho)$. $P_r$ is the projection on $\operatorname{span}\{d,b(r)\}$, $Q_r=I-P_r$, $J_\infty(r)=\|Q_rX\|^2$. Let $a_3(r)$ be the vector of $\operatorname{span}\{d,b(r),b'(r)\}$ with $\langle a_3,d\rangle=1$ and $\langle a_3,b(r)\rangle=\langle a_3,b'(r)\rangle=0$, so $\hat h_3(r)=\langle a_3(r),X\rangle$ and $\sigma_3(r)=\|a_3(r)\|$; these are well defined and smooth by Lemma~1. Constants: $B_2=\max_{\cR}\|b''\|$; $L_a$ a Lipschitz constant of $r\mapsto a_3(r)$ on $\cR$; $\bar\sigma_3=\max_\cR\sigma_3$; $|\cR|=\rho_{\rm hi}-\rho_{\rm lo}$.

\begin{lemma}\label{lem:ident}
$\kappa_0:=\inf_{r\ne\rho\in\cR}\|Q_rb(\rho)\|/|r-\rho|>0$. If $r\in\cA$ then $|\Lambda||r-\rho|\le\mathcal T:=(c_2^{1/2}+\|G\|)/\kappa_0$.
\end{lemma}

\begin{proof}
$Q_rb(\rho)=(\rho-r)Q_r\bar b(r,\rho)$ with $\bar b(r,\rho)=\int_0^1b'\{r+v(\rho-r)\}dv$, continuous on $\cR^2$ and equal to $b'(r)$ on the diagonal; $\|Q_r\bar b(r,\rho)\|$ is continuous and positive by Lemma~1. If $r\in\cA$, $c_2^{1/2}\ge\|Q_rX\|\ge|\Lambda|\|Q_rb(\rho)\|-\|G\|$ because $Q_rd=0$.
\end{proof}

\begin{lemma}\label{lem:second}
$|\langle a_3(r),b(\rho)\rangle|\le\tfrac12\sigma_3(r)B_2(\rho-r)^2$ for $r,\rho\in\cR$.
\end{lemma}

\begin{proof}
$a_3(r)\perp b(r),b'(r)$, so $\langle a_3(r),b(\rho)\rangle=\langle a_3(r),b(\rho)-b(r)-(\rho-r)b'(r)\rangle$, and the Taylor remainder has norm at most $\tfrac12B_2(\rho-r)^2$.
\end{proof}

\begin{proof}[Proof of Proposition 2]
(a) At the true $\rho$, as in the proof of Theorem~2 with the three-column design, $K^{1/2}\{\hat\xi_3(\rho)/\xi-1\}=a_3(\rho)^{\rm T}W(T^*+R)$ in the unwhitened notation, which converges to $N\{0,\sigma_3(\rho)^2\}$ whatever $\Lambda_n$ is, uniformly over $\Hclass$ by the argument of Theorem~3 (slabs are convex). So $\Prob\{|K^{1/2}(\hat\xi_3(\rho)/\xi-1)|>c_1^\circ\sigma_3(\rho)\}\to\alpha-\alpha_2$ and $\Prob\{J(\rho)>c_2\}\to\alpha_2$ uniformly, and on the complement of both events $\xi\in H$.

(b) Coverage: in $\cG$ the two events have probabilities exactly $\alpha-\alpha_2$ and $\alpha_2$. Length: if $\cA=\emptyset$ the length is $0$. Otherwise $\mathrm{Leb}(H_\infty)\le2c_1^\circ\bar\sigma_3+2\sup_{r\in\cA}|\hat h_3(r)-h|$ and $\hat h_3(r)-h=\langle a_3(r),G\rangle+\Lambda\langle a_3(r),b(\rho)\rangle$. The first term is at most $\bar\sigma_3\|G\|$; by Lemmas~\ref{lem:second} and \ref{lem:ident}, $|\Lambda||\langle a_3(r),b(\rho)\rangle|\le\tfrac12\bar\sigma_3B_2|\Lambda||r-\rho|\cdot|r-\rho|\le\tfrac12\bar\sigma_3B_2\mathcal T|\cR|$. Hence
$\sup_{\rho,\Lambda}\E\,\mathrm{Leb}(H_\infty)\le2c_1^\circ\bar\sigma_3+2\bar\sigma_3N^{1/2}+\bar\sigma_3B_2|\cR|(c_2^{1/2}+N^{1/2})/\kappa_0$.

(c) Let $r\in\cA$. Since $\langle a_3(\cdot),d\rangle=1$ and $\langle a_3(\rho),b(\rho)\rangle=0$, $\hat h_3(r)-\hat h_3(\rho)=\langle a_3(r)-a_3(\rho),G\rangle+\Lambda\langle a_3(r),b(\rho)\rangle$, so by the two lemmas $|\hat h_3(r)-\hat h_3(\rho)|\le L_a\|G\|\mathcal T/|\Lambda|+\tfrac12\bar\sigma_3B_2\mathcal T^2/|\Lambda|$ and $|\sigma_3(r)-\sigma_3(\rho)|\le L_a\mathcal T/|\Lambda|$. On $\{\cA\ne\emptyset\}$ every interval of $H_\infty$ lies in $[\hat h_3(\rho)\pm(c_1^\circ\sigma_3(\rho)+e)]$ with $e=(L_a\|G\|\mathcal T+\tfrac12\bar\sigma_3B_2\mathcal T^2+c_1^\circ L_a\mathcal T)/|\Lambda|$, and $H_\infty$ contains an interval of half-length at least $c_1^\circ\{\sigma_3(\rho)-L_a\mathcal T/|\Lambda|\}$. Take expectations, using $\E\|G\|\le N^{1/2}$, $\E\|G\|^2=N$, to obtain the claim with
\[
K_1=2L_a\{(c_2N)^{1/2}+N\}/\kappa_0+2c_1^\circ L_a(c_2^{1/2}+N^{1/2})/\kappa_0+\bar\sigma_3B_2(c_2^{1/2}+N^{1/2})^2/\kappa_0^2 .
\]
The bounds on $\Prob(\cA\ne\emptyset)$ hold because $\rho\in\cA$ with probability $1-\alpha_2$.
\end{proof}

For the design of the paper, $\kappa_0\approx0.033$, $L_a\approx27$, $\bar\sigma_3=\sigThreeBar$ and $K_1\approx3.7\times10^5$ at $\alpha_2=0.02$ (numerical, on a grid); the bound in (c) is a rate statement and is not numerically useful at the values of $\Lambda$ in our simulations. If $\rho$ is interior, $\Prob(\cA\ne\emptyset)\to F_{\chi^2_{N-3}}(c_2)$ as $|\Lambda|\to\infty$; about one per cent of the limiting length at $\alpha_2=0.02$ is therefore due to empty sets. Adding to $H_\infty$ the interval at the minimiser of $J_\infty$ makes the set non-empty, keeps its coverage, and increases its expected length by at most $2c_1^\circ\bar\sigma_3\alpha_2$.

\subsection*{A mixture lower bound for confidence sets}

A randomised confidence procedure is a measurable $\varphi:\R^N\times\R\to[0,1]$, with coverage $\E_\theta\varphi(X,h)$ and expected length $\E_\theta\int\varphi(X,h')\,dh'$. Write $\gamma=(\rho,\Lambda)$, $m_\gamma=\Lambda b(\rho)$, $p_\gamma(y)=\phi_N(y-m_\gamma)$ and $g_\gamma(y)=\int_\R\phi_N(y-vd-m_\gamma)\,dv$. For a probability $\pi_0$ and a finite measure $\nu_0$ on a Borel set $\Gamma'\subset\cR\times\R$ put $f_\nu=\int p_\gamma\,d\nu_0$, $g_\pi=\int g_\gamma\,d\pi_0$ and
\[
\mathcal D(\pi_0,\nu_0)=\int\min(f_\nu,g_\pi)\,dy-\alpha\,\nu_0(\Gamma').
\]

\begin{lemma}[weak duality]\label{lem:dual}
If $\varphi$ has coverage at least $1-\alpha$ at every $(h,\gamma)$ with $\gamma\in\Gamma'$, then $\sup_{h,\gamma\in\Gamma'}\E_{h,\gamma}\int\varphi(X,h')dh'\ge\mathcal D(\pi_0,\nu_0)$.
\end{lemma}

\begin{proof}
\emph{Step 1.} Let $\pi$ be a probability on $\R\times\Gamma'$ with marginal density $q_\pi$ of $X$, and $\nu(dh,d\gamma)=n(h)\,dh\,\nu_0(d\gamma)$ a finite measure. By Tonelli's theorem $\int\E_\theta\!\int\varphi\,dh'\,d\pi=\iint\varphi(x,h')q_\pi(x)\,dx\,dh'$ and $\int\E_\theta\varphi(X,h_\theta)\,d\nu=\iint\varphi(x,h')F(x,h')\,dx\,dh'$ with $F(x,h')=n(h')f_\nu(x-h'd)$. Coverage gives $\int\E_\theta\varphi(X,h_\theta)\,d\nu\ge(1-\alpha)\nu(\R\times\Gamma')$. Hence the supremum of the expected length is at least $(1-\alpha)\nu(\R\times\Gamma')-\iint[F-q_\pi]^+\,dx\,dh'$.
\emph{Step 2.} Take $n(h)=c1\{|h|\le M_0\}$, $c=1/\{2(M_0+T_0)\}$, and $\pi=\mathrm{Unif}[-M_0-T_0,M_0+T_0]\otimes\pi_0$. For $|h'|\le M_0$ and $y=x-h'd$, $q_\pi(x)\ge c\{g_\pi(y)-t(y)\}$ with $t(y)=\int d\pi_0\int_{|v|>T_0}\phi_N(y-vd-m_\gamma)\,dv\le g_\pi(y)$. For $a=f_\nu-g_\pi$ and $0\le t\le g_\pi$ one has $[a+t]^+\le a^++\min(t,f_\nu)$. Integrating,
the supremum is at least $\{M_0/(M_0+T_0)\}\{(1-\alpha)\nu_0(\Gamma')-\int[f_\nu-g_\pi]^+dy-\int\min(t,f_\nu)\,dy\}$.
\emph{Step 3.} $t\downarrow0$ pointwise as $T_0\to\infty$ and $\min(t,f_\nu)\le f_\nu$ is integrable; let $M_0\to\infty$, then $T_0\to\infty$, and use $\int[f_\nu-g_\pi]^+=\nu_0(\Gamma')-\int\min(f_\nu,g_\pi)$.
\end{proof}

For tests of a composite null hypothesis the corresponding statement, that the power of any valid test is bounded by that of the Neyman--Pearson test against a mixture over the null, is Lemma~1 of \citet{emw2015}; Lemma~\ref{lem:dual} integrates it over $h'$ with a single multiplier measure, which translation invariance in $h$ permits. Let $U=\langle X,d\rangle/\|d\|$ and let $W_\perp$ be the coordinates of $X$ in $d^\perp$. At $h=0$, $U=\Lambda\beta_\perp(\rho)+\epsilon_1$ with $\beta_\perp(\rho)=\langle b(\rho),d\rangle/\|d\|$, independent of $W_\perp$ given $\gamma$, and a direct computation gives, for $\nu_0=\kappa\pi_0$,
\begin{equation}\label{eq:pred}
\mathcal D(\pi_0,\kappa\pi_0)=\kappa\Bigl\{\E_{\pi_0}\int\min\bigl(p(u\mid W_\perp),\,(\kappa\|d\|)^{-1}\bigr)\,du-\alpha\Bigr\},
\end{equation}
where $p(\cdot\mid w)$ is the conditional density of $U$ given $W_\perp=w$ when $\gamma\sim\pi_0$; the inner integral lies in $[0,1]$.

\begin{lemma}[linear experiment]\label{lem:linear}
Suppose the nuisance mean is $B\mathbf c$, $\mathbf c\in\R^q$, with prior $\mathbf c\sim N(\mathbf c_0,S)$, $S$ positive definite, and let $\beta_B=B^{\rm T}d/\|d\|$, $B_\perp$ the part of $B$ in $d^\perp$. Then $\max_\kappa\mathcal D(\pi_0,\kappa\pi_0)=2z_{1-\alpha/2}s_S/\|d\|$ with $s_S^2=1+\beta_B^{\rm T}(B_\perp^{\rm T}B_\perp+S^{-1})^{-1}\beta_B$, attained at $\kappa_S=s_S/\{\|d\|\phi(z_{1-\alpha/2})\}$, and $s_S/\|d\|\uparrow1/\|Q_Bd\|$ as $S^{-1}\to0$, $Q_B$ the projection on the orthogonal complement of the columns of $B$.
\end{lemma}

\begin{proof}
By normal conjugacy $U\mid W_\perp\sim N(\mu(W_\perp),s_S^2)$. With $e$ the half-width of $\{u:N(u;\mu,s_S^2)\ge(\kappa\|d\|)^{-1}\}$, \eqref{eq:pred} is $\kappa\{2(1-\Phi(e/s_S))-\alpha\}+2e/\|d\|$, concave in $\kappa$ with derivative $2\{1-\Phi(e/s_S)\}-\alpha$, which vanishes at $e=zs_S$. For the limit, $B^{\rm T}B=B_\perp^{\rm T}B_\perp+\beta_B\beta_B^{\rm T}$ and the Sherman--Morrison formula give $\|Q_Bd\|^2=\|d\|^2/\{1+\beta_B^{\rm T}(B_\perp^{\rm T}B_\perp)^{-1}\beta_B\}$.
\end{proof}

\begin{lemma}[stability]\label{lem:stab}
Let $\pi_0,\pi_0'$ be priors on the nuisance parameters of two experiments of the above form with the same $d$ and $N$, and $P,P'$ the laws of $(U,W_\perp)$ at $h=0$. For every $\kappa>0$, $|\mathcal D(\pi_0,\kappa\pi_0)-\mathcal D'(\pi_0',\kappa\pi_0')|\le6\kappa\,\mathrm{TV}(P,P')$.
\end{lemma}

\begin{proof}
Let $\chi(w)=\int\min\{p(u\mid w),(\kappa\|d\|)^{-1}\}du\in[0,1]$ and $\zeta,\zeta'$ the densities of $W_\perp$. Then $\int\zeta\chi-\int\zeta'\chi'=\int(\zeta-\zeta')\chi+\int\zeta'(\chi-\chi')$; the first term is at most $2\mathrm{TV}$, and $\int\zeta'|\chi-\chi'|\le\iint|\zeta'p'-\zeta p|+\int|\zeta-\zeta'|\le4\mathrm{TV}$.
\end{proof}

\begin{lemma}[lower bound]\label{lem:G}
Let $\rho_0$ be an interior point of $\cR$, $\delta_0$ its distance to the boundary, $B_1=\max_\cR\|b'\|$, $S$ a positive definite $2\times2$ matrix and $L\ge0$. For $|\Lambda_0|>L$ let $\pi_0$ be the law of $(\rho_0+a/\Lambda_0,\Lambda_0+v)$ with $(a,v)\sim N(0,S)$ conditioned on $\mathcal E=\{|a|\le\delta_0|\Lambda_0|,\ |v|\le|\Lambda_0|-L\}$. Then, with $s_S$ and $\kappa_S$ from Lemma~\ref{lem:linear} for $B=[b'(\rho_0),b(\rho_0)]$,
\[
V_L\ \ge\ 2z_{1-\alpha/2}\,s_S/\|d\|-6\kappa_S\bigl\{\Prob(\mathcal E^c)+\E(B_1|av|+\tfrac12B_2a^2)/((2\pi)^{1/2}|\Lambda_0|)\bigr\}.
\]
Consequently $V_L\ge2z_{1-\alpha/2}\sigma_3(\rho_0)$ for every interior $\rho_0$ and every $L\ge0$.
\end{lemma}

\begin{proof}
On $\mathcal E$ the support lies in $\cR\times\{|\Lambda|\ge L\}$, and Taylor's theorem gives $\Lambda b(\rho)=\Lambda_0b(\rho_0)+vb(\rho_0)+ab'(\rho_0)+\mathbf r$ with $\|\mathbf r\|\le(\tfrac12B_2a^2+B_1|av|)/|\Lambda_0|$. Let $P'$ be the law in the linear experiment with mean $\Lambda_0b(\rho_0)+vb(\rho_0)+ab'(\rho_0)$, $(a,v)\sim N(0,S)$; the constant shift does not change $\mathcal D$, so its value at $\kappa_S$ is $2zs_S/\|d\|$. Coupling the two priors through the same $(a,v)$ on $\mathcal E$, $\mathrm{TV}(P,P')\le\Prob(\mathcal E^c)+\E\{2\Phi(\|\mathbf r\|/2)-1\}\le\Prob(\mathcal E^c)+\E\|\mathbf r\|/(2\pi)^{1/2}$. Apply Lemmas~\ref{lem:stab} and \ref{lem:dual} with $\Gamma'=\cR\times\{|\Lambda|\ge L\}$. Let $|\Lambda_0|\to\infty$ with $S$ fixed, then $S^{-1}\to0$; $1/\|Q_Bd\|=\sigma_3(\rho_0)$.
\end{proof}

\begin{proof}[Proof of Theorem 8]
Lower bound: Lemma~\ref{lem:G} and continuity of $\sigma_3$ (the supremum over interior $\rho_0$ equals $\bar\sigma_3$). Upper bound: $H_\infty$ is valid everywhere and, by Proposition~2(c), $\E\,\mathrm{Leb}(H_\infty)\le2c_1^\circ\sigma_3(\rho)+K_1/|\Lambda|\le2z_{1-(\alpha-\alpha_2)/2}\bar\sigma_3+K_1/L$ for $|\Lambda|\ge L$ and every $\rho\in\cR$, end points included. Rate: for $\alpha_2\le\alpha/2$, $z_{1-(\alpha-\alpha_2)/2}-z_{1-\alpha/2}\le\alpha_2/\{2\phi(z_{1-\alpha/4})\}$ by the mean value theorem, and $c_2=\chi^2_{N-2,1-\alpha_2}\le4\log(1/\alpha_2)+2(N-2)\log2$, because $\Prob(\chi^2_\nu>x)\le\E e^{\chi^2_\nu/4}e^{-x/4}=2^{\nu/2}e^{-x/4}$; so $K_1(\alpha_2)=O\{\log(1/\alpha_2)\}$; take $\alpha_2=1/L$. The inequalities are non-asymptotic in $(L,\alpha_2)$; no iterated limit is involved.
\end{proof}

\emph{The unrestricted constant.} The lower bound of Lemma~\ref{lem:G} is approached only by priors that escape to $|\Lambda|=\infty$. For any pair, $\mathcal D(\pi_0,\nu_0)\le\int\E_\gamma\mathrm{Leb}(H_\infty)\,d\pi_0\le2c_1^\circ\bar\sigma_3+K_1/L+\sup\E\,\mathrm{Leb}(H_\infty)\,\pi_0(|\Lambda|<L)$, so a mixture bound exceeding $2z\bar\sigma_3$ would have to keep prior mass at bounded $|\Lambda|$. Numerical searches over such priors (dual values up to about 22 for the design of the paper, against $2z\bar\sigma_3=\Vlower$) were far from the threshold and are uninformative; they are recorded in the research branch of the repository and not used here.

\section{Computation}

The union over the continuum $\cR$ is computed on a 201-point grid with a global search for $\min J$, so that a narrow accepted interval is not missed when the bias is large, Brent root-finding at the boundaries of $\{J\le c_2\}$, and bounded optimisation of both end points within each accepted interval; the reported set is the smallest interval containing the union. Doubling the grid to 801 points changed the end points by at most \gridDiag{} in relative terms on \gridDiagN{} samples (\texttt{scripts/journal\_numerics.py}). The residual in $J$ is formed as a whitened QR residual vector; the quadratic form loses about three significant digits when $\Lambda\approx10^6$ (unit test). Critical values are the normal and $\chi^2$ limits; no Monte Carlo enters the method.

\section{Numerical checks of Theorem 1}

\texttt{scripts/journal\_verify\_bias.py} builds Burr samples from the coupling of Lemma~\ref{lem:coupling} and the exact Pareto sample from the same exponentials, for $(\xi,\rho)\in\{(0.5,-0.5),(1,-1),(0.7,-2)\}$, $K\in\{10^3,10^4,10^5\}$ and $\Lambda\in\{0.5,5,50\}$ (with $\Lambda K^{-1/2}\le0.5$). The ratio $\max_{jl}|T-T^*-\Lambda b|/(|\varepsilon|+K^{1/2}\varepsilon^2)$ was at most \coupMaxRatio{} in all cases. An independent implementation of the coupling (\texttt{scripts/audit/independent\_checks.py}, three settings, 40 samples each) gave ratios of at most \coupAuditMax.

\section{The pre-registered simulation}

The protocol (\texttt{docs/journal/protocol.md}) fixed, before the confirmatory run on test seed 2039, the method, the grid rule $K=\lfloor n^{0.65}\rfloor$, the comparators, 400 replications per setting, and two decision rules: (D1) coverage of $C$ at least 0.85 in all 20 settings within $\cR$; (D2) median length of $C$ at most that of the intersection of the union band in at least 14 of the 20. The SHA-256 hashes of the source files were recorded and re-checked by the runner. One deviation is recorded: a first start in an unpinned software environment was stopped before any setting was written and restarted in the pinned environment with the same seed and code. \benchRulesSentence

\section{Exploratory sensitivity study}

\texttt{scripts/audit/sensitivity\_exploratory.py}, seed 9201, \sensReps{} replications per setting, $\xi=1$, samples $X=V^{-1}(1+V^{|\rho|}+a_2V^{|\rho_2|})$ with $V$ uniform. Not pre-registered. Table~\ref{tab:sens} reports every setting that was run. The last two columns give $K^{1/2}(n/K)^{\rho}$, the order of the leading bias in units of the standard error, and $K^{1/2}(n/K)^{2\rho}$, the quantity that Theorem~2 requires to be small.

\begin{table}[h]
\centering\footnotesize
\caption{Exploratory sensitivity study: coverage (nominal $0.90$), fraction of empty sets and median length of $C$.}
\label{tab:sens}
\begin{tabular}{llrrlrrrrrr}
\toprule
study & $\rho$ & $n$ & $K$ & $\cR$ & $(a_2,\rho_2)$ & cov. & empty & length & $K^{1/2}(n/K)^{\rho}$ & $K^{1/2}(n/K)^{2\rho}$\\
\midrule
$K$ & -0.5 & 2000 & 44 & $[-2,-0.5]$ & -- & 0.933 & 0.023 & 3.829 & 0.98 & 0.146\\
$K$ & -0.5 & 2000 & 139 & $[-2,-0.5]$ & -- & 0.953 & 0.010 & 1.081 & 3.11 & 0.819\\
$K$ & -0.5 & 2000 & 299 & $[-2,-0.5]$ & -- & 0.947 & 0.007 & 0.631 & 6.69 & 2.585\\
$K$ & -0.5 & 2000 & 639 & $[-2,-0.5]$ & -- & 0.920 & 0.023 & 0.415 & 14.29 & 8.076\\
$K$ & -0.5 & 20000 & 141 & $[-2,-0.5]$ & -- & 0.950 & 0.010 & 1.074 & 1.00 & 0.084\\
$K$ & -0.5 & 20000 & 624 & $[-2,-0.5]$ & -- & 0.947 & 0.010 & 0.428 & 4.41 & 0.779\\
$K$ & -0.5 & 20000 & 1681 & $[-2,-0.5]$ & -- & 0.943 & 0.010 & 0.259 & 11.89 & 3.446\\
$K$ & -0.5 & 20000 & 4527 & $[-2,-0.5]$ & -- & 0.900 & 0.010 & 0.181 & 32.01 & 15.230\\
$K$ & -1 & 2000 & 44 & $[-2,-0.5]$ & -- & 0.953 & 0.003 & 3.645 & 0.15 & 0.003\\
$K$ & -1 & 2000 & 139 & $[-2,-0.5]$ & -- & 0.967 & 0.017 & 1.057 & 0.82 & 0.057\\
$K$ & -1 & 2000 & 299 & $[-2,-0.5]$ & -- & 0.973 & 0.010 & 0.672 & 2.59 & 0.386\\
$K$ & -1 & 2000 & 639 & $[-2,-0.5]$ & -- & 0.977 & 0.007 & 0.466 & 8.08 & 2.580\\
$K$ & -1 & 20000 & 141 & $[-2,-0.5]$ & -- & 0.927 & 0.023 & 1.046 & 0.08 & 0.001\\
$K$ & -1 & 20000 & 624 & $[-2,-0.5]$ & -- & 0.953 & 0.013 & 0.436 & 0.78 & 0.024\\
$K$ & -1 & 20000 & 1681 & $[-2,-0.5]$ & -- & 0.940 & 0.020 & 0.263 & 3.45 & 0.290\\
$K$ & -1 & 20000 & 4527 & $[-2,-0.5]$ & -- & 0.993 & 0.007 & 0.216 & 15.23 & 3.447\\
$\cR$ & -0.5 & 20000 & 624 & $[-2,-0.5]$ & -- & 0.940 & 0.013 & 0.436 & 4.41 & 0.779\\
$\cR$ & -0.5 & 20000 & 624 & $[-4,-0.25]$ & -- & 0.967 & 0.007 & 0.809 & 4.41 & 0.779\\
$\cR$ & -0.5 & 20000 & 624 & $[-1.5,-0.75]$ & -- & 0.953 & 0.017 & 0.328 & 4.41 & 0.779\\
$\cR$ & -0.5 & 20000 & 624 & $[-1.1,-0.9]$ & -- & 0.870 & 0.027 & 0.294 & 4.41 & 0.779\\
$\cR$ & -1 & 20000 & 624 & $[-2,-0.5]$ & -- & 0.933 & 0.013 & 0.437 & 0.78 & 0.024\\
$\cR$ & -1 & 20000 & 624 & $[-4,-0.25]$ & -- & 0.950 & 0.017 & 0.802 & 0.78 & 0.024\\
$\cR$ & -1 & 20000 & 624 & $[-1.5,-0.75]$ & -- & 0.923 & 0.027 & 0.330 & 0.78 & 0.024\\
$\cR$ & -1 & 20000 & 624 & $[-1.1,-0.9]$ & -- & 0.897 & 0.013 & 0.305 & 0.78 & 0.024\\
remainder & -0.5 & 20000 & 624 & $[-2,-0.5]$ & $(1,-0.6)$ & 0.960 & 0.007 & 0.438 & 4.41 & 0.779\\
remainder & -0.5 & 20000 & 624 & $[-2,-0.5]$ & $(1,-0.75)$ & 0.940 & 0.013 & 0.437 & 4.41 & 0.779\\
remainder & -0.5 & 20000 & 624 & $[-2,-0.5]$ & $(5,-0.6)$ & 0.920 & 0.023 & 0.435 & 4.41 & 0.779\\
remainder & -0.5 & 20000 & 624 & $[-2,-0.5]$ & $(5,-0.75)$ & 0.973 & 0.007 & 0.456 & 4.41 & 0.779\\
remainder & -1 & 20000 & 624 & $[-2,-0.5]$ & $(1,-1.2)$ & 0.933 & 0.010 & 0.446 & 0.78 & 0.024\\
remainder & -1 & 20000 & 624 & $[-2,-0.5]$ & $(1,-1.5)$ & 0.930 & 0.013 & 0.439 & 0.78 & 0.024\\
remainder & -1 & 20000 & 624 & $[-2,-0.5]$ & $(5,-1.2)$ & 0.957 & 0.003 & 0.452 & 0.78 & 0.024\\
remainder & -1 & 20000 & 624 & $[-2,-0.5]$ & $(5,-1.5)$ & 0.957 & 0.013 & 0.443 & 0.78 & 0.024\\
\bottomrule
\end{tabular}
\end{table}

\section{The refined set on samples: exploratory study}

Protocol: \texttt{docs/manuscript/refined\_validation\_protocol.md}, committed before the first run; implementation \texttt{tailfm/refined\_set.py}; runner \texttt{scripts/audit/refined\_validation.py}, seed 9301, \rvReps{} replications in each of \rvCells{} settings. \textbf{Exploratory}: designed after the confirmatory study and after the Gaussian-limit results were known. Samples are the $K+1$ largest of $n$ draws from $U(t)=t^{\xi}(1+at^{\rho}+a_2t^{\rho_2})$ (block marked $^L$: $U(t)=t^{\xi}(1+at^{\rho}\log t)$, outside the class), generated exactly from exponential spacings; $K=\lfloor n^{0.6}\rfloor$, five doubling thresholds, $\cR=[-2,-0.5]$, $\alpha_2=0.02$. $\Lambda$ and $\Lambda_2$ are the standardised second- and third-order terms at $K$; $\Lambda^2/K^{1/2}$ is the quantity that Theorems~2--4 require to be small. Blocks: A, identification ladder; B, remainders; C, $\rho=-0.25\notin\cR$; D, $\xi=0.5$. An empty set counts as non-coverage. Intervals for coverage are Wilson intervals; intervals for medians are distribution-free. No set had an infinite end point. $^\ddagger$: the generating quantile function is not monotone at the top threshold (the bias is as large as the Pareto term) and \rvFailures{} of \rvReps{} samples were rejected; the remaining samples of that setting are reported but are not from a valid model. The snooping interval uses the rule-of-thumb bias bound as coded in the confirmatory study; the oracle is the known-$\rho$ interval at $K$. The pre-specified problem criteria (coverage of $H$ with interval below $0.90$ in a valid setting; numerical failures; empty-set rate with interval above $\alpha_2+0.02$) were not met in any setting that satisfies the assumptions.

\begin{table}[h]
\centering
\caption{Refined set on samples (exploratory): coverage, empty sets and median length of $C$ and $H$.}
\resizebox{\textwidth}{!}{\begin{tabular}{lrrrrrr|rlrl|rlrl}
\toprule
block & $\xi$ & $n$ & $\rho$ & $\Lambda$ & $\Lambda_2$ & $\Lambda^2/K^{1/2}$ & \multicolumn{4}{c|}{profiled set $C$} & \multicolumn{4}{c}{refined set $H$}\\
 & & & & & & & cov. & 95\% int. & empty & median length [95\% int.] & cov. & 95\% int. & empty & median length [95\% int.]\\
\midrule
A & 1 & $10^{6}$ & -0.5 & 0 & 0 & 0.00 & 0.958 & [0.933,0.973] & 0.010 & 0.1659 [0.1650,0.1669] & 0.985 & [0.968,0.993] & 0.010 & 0.5505 [0.5416,0.5577]\\
A & 1 & $10^{6}$ & -0.5 & 1 & 0 & 0.02 & 0.948 & [0.921,0.965] & 0.013 & 0.1672 [0.1663,0.1681] & 0.978 & [0.958,0.988] & 0.013 & 0.5430 [0.5347,0.5525]\\
A & 1 & $10^{6}$ & -0.5 & 4 & 0 & 0.25 & 0.943 & [0.915,0.961] & 0.010 & 0.1665 [0.1651,0.1674] & 0.975 & [0.955,0.986] & 0.010 & 0.5327 [0.5254,0.5468]\\
A & 1 & $10^{6}$ & -0.5 & 16 & 0 & 4.06 & 0.940 & [0.912,0.959] & 0.015 & 0.1693 [0.1666,0.1733] & 0.958 & [0.933,0.973] & 0.015 & 0.5385 [0.5306,0.5480]\\
A & 1 & $10^{6}$ & -0.5 & 64 & 0 & 64.92 & 0.695 & [0.648,0.738] & 0.018 & 0.2071 [0.2024,0.2104] & 0.940 & [0.912,0.959] & 0.018 & 0.5527 [0.5404,0.5640]\\
A & 1 & $10^{6}$ & -1 & 0 & 0 & 0.00 & 0.930 & [0.901,0.951] & 0.018 & 0.1675 [0.1667,0.1690] & 0.943 & [0.915,0.961] & 0.018 & 0.5464 [0.5364,0.5555]\\
A & 1 & $10^{6}$ & -1 & 1 & 0 & 0.02 & 0.920 & [0.889,0.943] & 0.018 & 0.1676 [0.1668,0.1687] & 0.953 & [0.927,0.969] & 0.018 & 0.5509 [0.5419,0.5563]\\
A & 1 & $10^{6}$ & -1 & 4 & 0 & 0.25 & 0.950 & [0.924,0.967] & 0.010 & 0.1695 [0.1685,0.1708] & 0.960 & [0.936,0.975] & 0.010 & 0.5344 [0.5273,0.5421]\\
A & 1 & $10^{6}$ & -1 & 16 & 0 & 4.06 & 0.995 & [0.982,0.999] & 0.003 & 0.2302 [0.2254,0.2359] & 0.968 & [0.945,0.981] & 0.003 & 0.5342 [0.5240,0.5440]\\
A & 1 & $10^{6}$ & -1 & 64 & 0 & 64.92 & 0.998 & [0.986,1.000] & 0.003 & 0.3798 [0.3766,0.3844] & 0.983 & [0.964,0.991] & 0.003 & 0.5367 [0.5277,0.5451]\\
A & 1 & $10^{6}$ & -2 & 0 & 0 & 0.00 & 0.943 & [0.915,0.961] & 0.010 & 0.1664 [0.1655,0.1673] & 0.973 & [0.951,0.985] & 0.010 & 0.5501 [0.5438,0.5592]\\
A & 1 & $10^{6}$ & -2 & 1 & 0 & 0.02 & 0.950 & [0.924,0.967] & 0.015 & 0.1696 [0.1685,0.1703] & 0.963 & [0.939,0.977] & 0.015 & 0.5417 [0.5313,0.5499]\\
A & 1 & $10^{6}$ & -2 & 4 & 0 & 0.25 & 0.948 & [0.921,0.965] & 0.013 & 0.1869 [0.1822,0.1902] & 0.960 & [0.936,0.975] & 0.013 & 0.5154 [0.5087,0.5252]\\
A & 1 & $10^{6}$ & -2 & 16 & 0 & 4.06 & 0.958 & [0.933,0.973] & 0.005 & 0.3301 [0.3262,0.3355] & 0.960 & [0.936,0.975] & 0.005 & 0.4873 [0.4806,0.4921]\\
A$^{\ddagger}$ & 1 & $10^{6}$ & -2 & 64 & 0 & 64.92 & 0.003 & [0.000,0.014] & 0.323 & 0.1164 -- & 0.003 & [0.000,0.014] & 0.323 & 0.1357 --\\
A & 1 & $10^{9}$ & -0.5 & 0 & 0 & 0.00 & 0.895 & [0.861,0.921] & 0.035 & 0.0209 [0.0209,0.0209] & 0.945 & [0.918,0.963] & 0.035 & 0.0648 [0.0647,0.0650]\\
A & 1 & $10^{9}$ & -0.5 & 1 & 0 & 0.00 & 0.932 & [0.904,0.953] & 0.013 & 0.0209 [0.0208,0.0209] & 0.965 & [0.942,0.979] & 0.013 & 0.0649 [0.0648,0.0650]\\
A & 1 & $10^{9}$ & -0.5 & 4 & 0 & 0.03 & 0.950 & [0.924,0.967] & 0.007 & 0.0209 [0.0208,0.0209] & 0.980 & [0.961,0.990] & 0.007 & 0.0647 [0.0646,0.0649]\\
A & 1 & $10^{9}$ & -0.5 & 16 & 0 & 0.51 & 0.960 & [0.936,0.975] & 0.018 & 0.0225 [0.0222,0.0229] & 0.965 & [0.942,0.979] & 0.018 & 0.0648 [0.0646,0.0649]\\
A & 1 & $10^{9}$ & -0.5 & 64 & 0 & 8.17 & 0.902 & [0.869,0.928] & 0.013 & 0.0385 [0.0380,0.0388] & 0.953 & [0.927,0.969] & 0.013 & 0.0648 [0.0646,0.0650]\\
A & 1 & $10^{9}$ & -1 & 0 & 0 & 0.00 & 0.925 & [0.895,0.947] & 0.018 & 0.0209 [0.0209,0.0209] & 0.965 & [0.942,0.979] & 0.018 & 0.0648 [0.0647,0.0649]\\
A & 1 & $10^{9}$ & -1 & 1 & 0 & 0.00 & 0.927 & [0.898,0.949] & 0.018 & 0.0209 [0.0209,0.0209] & 0.950 & [0.924,0.967] & 0.018 & 0.0649 [0.0648,0.0651]\\
A & 1 & $10^{9}$ & -1 & 4 & 0 & 0.03 & 0.965 & [0.942,0.979] & 0.005 & 0.0209 [0.0209,0.0209] & 0.970 & [0.948,0.983] & 0.005 & 0.0647 [0.0646,0.0649]\\
A & 1 & $10^{9}$ & -1 & 16 & 0 & 0.51 & 0.990 & [0.975,0.996] & 0.010 & 0.0312 [0.0306,0.0318] & 0.960 & [0.936,0.975] & 0.010 & 0.0648 [0.0646,0.0649]\\
A & 1 & $10^{9}$ & -1 & 64 & 0 & 8.17 & 0.980 & [0.961,0.990] & 0.018 & 0.0656 [0.0651,0.0664] & 0.958 & [0.933,0.973] & 0.018 & 0.0652 [0.0650,0.0655]\\
A & 1 & $10^{9}$ & -2 & 0 & 0 & 0.00 & 0.930 & [0.901,0.951] & 0.030 & 0.0209 [0.0208,0.0209] & 0.953 & [0.927,0.969] & 0.030 & 0.0647 [0.0646,0.0648]\\
A & 1 & $10^{9}$ & -2 & 1 & 0 & 0.00 & 0.940 & [0.912,0.959] & 0.018 & 0.0209 [0.0209,0.0209] & 0.973 & [0.951,0.985] & 0.018 & 0.0648 [0.0647,0.0650]\\
A & 1 & $10^{9}$ & -2 & 4 & 0 & 0.03 & 0.948 & [0.921,0.965] & 0.018 & 0.0226 [0.0222,0.0230] & 0.960 & [0.936,0.975] & 0.018 & 0.0647 [0.0644,0.0648]\\
A & 1 & $10^{9}$ & -2 & 16 & 0 & 0.51 & 0.970 & [0.948,0.983] & 0.005 & 0.0353 [0.0326,0.0374] & 0.953 & [0.927,0.969] & 0.005 & 0.0538 [0.0487,0.0601]\\
A & 1 & $10^{9}$ & -2 & 64 & 0 & 8.17 & 0.945 & [0.918,0.963] & 0.020 & 0.0238 [0.0231,0.0245] & 0.915 & [0.884,0.939] & 0.020 & 0.0201 [0.0199,0.0204]\\
B & 1 & $10^{6}$ & -0.5 & 4 & 1 & 0.25 & 0.970 & [0.948,0.983] & 0.007 & 0.1664 [0.1655,0.1671] & 0.980 & [0.961,0.990] & 0.007 & 0.5414 [0.5340,0.5510]\\
B & 1 & $10^{6}$ & -0.5 & 4 & 4 & 0.25 & 0.945 & [0.918,0.963] & 0.010 & 0.1673 [0.1662,0.1687] & 0.975 & [0.955,0.986] & 0.010 & 0.5388 [0.5256,0.5468]\\
B$^{L}$ & 1 & $10^{6}$ & -0.5 & 4 & 0 & 0.25 & 0.910 & [0.878,0.934] & 0.022 & 0.1663 [0.1651,0.1673] & 0.963 & [0.939,0.977] & 0.022 & 0.5485 [0.5409,0.5607]\\
B & 1 & $10^{6}$ & -1 & 4 & 1 & 0.25 & 0.958 & [0.933,0.973] & 0.013 & 0.1704 [0.1695,0.1735] & 0.973 & [0.951,0.985] & 0.013 & 0.5317 [0.5222,0.5412]\\
B & 1 & $10^{6}$ & -1 & 4 & 4 & 0.25 & 0.988 & [0.971,0.995] & 0.010 & 0.1974 [0.1924,0.2023] & 0.970 & [0.948,0.983] & 0.010 & 0.5359 [0.5265,0.5466]\\
B$^{L}$ & 1 & $10^{6}$ & -1 & 4 & 0 & 0.25 & 0.938 & [0.909,0.957] & 0.018 & 0.1688 [0.1672,0.1698] & 0.960 & [0.936,0.975] & 0.018 & 0.5452 [0.5365,0.5559]\\
C & 1 & $10^{6}$ & -0.25 & 1 & 0 & 0.02 & 0.948 & [0.921,0.965] & 0.018 & 0.1672 [0.1662,0.1683] & 0.960 & [0.936,0.975] & 0.018 & 0.5513 [0.5406,0.5610]\\
C & 1 & $10^{6}$ & -0.25 & 4 & 0 & 0.25 & 0.915 & [0.884,0.939] & 0.035 & 0.1663 [0.1651,0.1676] & 0.950 & [0.924,0.967] & 0.035 & 0.5444 [0.5371,0.5618]\\
D & 0.5 & $10^{6}$ & -0.5 & 4 & 0 & 0.25 & 0.940 & [0.912,0.959] & 0.020 & 0.0833 [0.0829,0.0838] & 0.965 & [0.942,0.979] & 0.020 & 0.2739 [0.2684,0.2789]\\
D & 0.5 & $10^{6}$ & -2 & 4 & 0 & 0.25 & 0.958 & [0.933,0.973] & 0.007 & 0.0906 [0.0891,0.0929] & 0.970 & [0.948,0.983] & 0.007 & 0.2537 [0.2505,0.2587]\\
\bottomrule
\end{tabular}}
\end{table}

\begin{table}[h]
\centering
\caption{Refined set on samples (exploratory): mean length (finite sets), snooping interval and oracle.}
\resizebox{0.85\textwidth}{!}{\begin{tabular}{lrrrrrr|rr|rr|rr|r}
\toprule
block & $\xi$ & $n$ & $\rho$ & $\Lambda$ & $\Lambda_2$ & $\Lambda^2/K^{1/2}$ & \multicolumn{2}{c|}{$C$: mean length} & \multicolumn{2}{c|}{$H$: mean length} & \multicolumn{2}{c|}{snooping} & oracle\\
 & & & & & & & mean & s.e. & mean & s.e. & cov. & median & cov.\\
\midrule
A & 1 & $10^{6}$ & -0.5 & 0 & 0 & 0.00 & 0.1675 & 0.00049 & 0.5513 & 0.00377 & 1.000 & 0.2825 & 0.917\\
A & 1 & $10^{6}$ & -0.5 & 1 & 0 & 0.02 & 0.1692 & 0.00064 & 0.5486 & 0.00435 & 1.000 & 0.2809 & 0.880\\
A & 1 & $10^{6}$ & -0.5 & 4 & 0 & 0.25 & 0.1680 & 0.00059 & 0.5452 & 0.00387 & 1.000 & 0.2776 & 0.922\\
A & 1 & $10^{6}$ & -0.5 & 16 & 0 & 4.06 & 0.1774 & 0.00112 & 0.5479 & 0.00425 & 0.998 & 0.2591 & 0.905\\
A & 1 & $10^{6}$ & -0.5 & 64 & 0 & 64.92 & 0.2070 & 0.00151 & 0.5698 & 0.00494 & 0.000 & 0.2004 & 0.680\\
A & 1 & $10^{6}$ & -1 & 0 & 0 & 0.00 & 0.1689 & 0.00057 & 0.5552 & 0.00451 & 1.000 & 0.2819 & 0.907\\
A & 1 & $10^{6}$ & -1 & 1 & 0 & 0.02 & 0.1698 & 0.00059 & 0.5521 & 0.00380 & 1.000 & 0.2804 & 0.877\\
A & 1 & $10^{6}$ & -1 & 4 & 0 & 0.25 & 0.1752 & 0.00099 & 0.5464 & 0.00422 & 1.000 & 0.2726 & 0.905\\
A & 1 & $10^{6}$ & -1 & 16 & 0 & 4.06 & 0.2315 & 0.00179 & 0.5449 & 0.00418 & 0.830 & 0.2201 & 0.863\\
A & 1 & $10^{6}$ & -1 & 64 & 0 & 64.92 & 0.3783 & 0.00165 & 0.5432 & 0.00362 & 0.000 & 0.0502 & 0.435\\
A & 1 & $10^{6}$ & -2 & 0 & 0 & 0.00 & 0.1683 & 0.00052 & 0.5542 & 0.00395 & 1.000 & 0.2824 & 0.912\\
A & 1 & $10^{6}$ & -2 & 1 & 0 & 0.02 & 0.1720 & 0.00074 & 0.5465 & 0.00412 & 1.000 & 0.2797 & 0.915\\
A & 1 & $10^{6}$ & -2 & 4 & 0 & 0.25 & 0.1929 & 0.00137 & 0.5265 & 0.00371 & 1.000 & 0.2633 & 0.912\\
A & 1 & $10^{6}$ & -2 & 16 & 0 & 4.06 & 0.3118 & 0.00352 & 0.4624 & 0.00509 & 0.050 & 0.1603 & 0.912\\
A$^{\ddagger}$ & 1 & $10^{6}$ & -2 & 64 & 0 & 64.92 & 0.1164 & -- & 0.1357 & -- & 0.000 & -- & 0.237\\
A & 1 & $10^{9}$ & -0.5 & 0 & 0 & 0.00 & 0.0212 & 0.00007 & 0.0656 & 0.00022 & 1.000 & 0.2104 & 0.868\\
A & 1 & $10^{9}$ & -0.5 & 1 & 0 & 0.00 & 0.0211 & 0.00005 & 0.0656 & 0.00017 & 1.000 & 0.2103 & 0.905\\
A & 1 & $10^{9}$ & -0.5 & 4 & 0 & 0.03 & 0.0212 & 0.00005 & 0.0656 & 0.00019 & 1.000 & 0.2099 & 0.902\\
A & 1 & $10^{9}$ & -0.5 & 16 & 0 & 0.51 & 0.0231 & 0.00013 & 0.0656 & 0.00018 & 1.000 & 0.2073 & 0.938\\
A & 1 & $10^{9}$ & -0.5 & 64 & 0 & 8.17 & 0.0380 & 0.00019 & 0.0669 & 0.00025 & 1.000 & 0.1892 & 0.877\\
A & 1 & $10^{9}$ & -1 & 0 & 0 & 0.00 & 0.0211 & 0.00004 & 0.0655 & 0.00018 & 1.000 & 0.2104 & 0.887\\
A & 1 & $10^{9}$ & -1 & 1 & 0 & 0.00 & 0.0212 & 0.00006 & 0.0657 & 0.00017 & 1.000 & 0.2102 & 0.907\\
A & 1 & $10^{9}$ & -1 & 4 & 0 & 0.03 & 0.0219 & 0.00010 & 0.0652 & 0.00020 & 1.000 & 0.2095 & 0.892\\
A & 1 & $10^{9}$ & -1 & 16 & 0 & 0.51 & 0.0311 & 0.00021 & 0.0653 & 0.00023 & 1.000 & 0.2010 & 0.897\\
A & 1 & $10^{9}$ & -1 & 64 & 0 & 8.17 & 0.0635 & 0.00040 & 0.0636 & 0.00039 & 1.000 & 0.1613 & 0.855\\
A & 1 & $10^{9}$ & -2 & 0 & 0 & 0.00 & 0.0211 & 0.00005 & 0.0658 & 0.00021 & 1.000 & 0.2104 & 0.927\\
A & 1 & $10^{9}$ & -2 & 1 & 0 & 0.00 & 0.0213 & 0.00005 & 0.0655 & 0.00016 & 1.000 & 0.2101 & 0.880\\
A & 1 & $10^{9}$ & -2 & 4 & 0 & 0.03 & 0.0232 & 0.00015 & 0.0650 & 0.00029 & 1.000 & 0.2081 & 0.917\\
A & 1 & $10^{9}$ & -2 & 16 & 0 & 0.51 & 0.0340 & 0.00052 & 0.0518 & 0.00086 & 1.000 & 0.1933 & 0.925\\
A & 1 & $10^{9}$ & -2 & 64 & 0 & 8.17 & 0.0241 & 0.00026 & 0.0202 & 0.00008 & 1.000 & 0.1324 & 0.885\\
B & 1 & $10^{6}$ & -0.5 & 4 & 1 & 0.25 & 0.1711 & 0.00084 & 0.5505 & 0.00401 & 1.000 & 0.2752 & 0.892\\
B & 1 & $10^{6}$ & -0.5 & 4 & 4 & 0.25 & 0.1721 & 0.00088 & 0.5468 & 0.00405 & 1.000 & 0.2705 & 0.885\\
B$^{L}$ & 1 & $10^{6}$ & -0.5 & 4 & 0 & 0.25 & 0.1683 & 0.00066 & 0.5550 & 0.00403 & 1.000 & 0.2783 & 0.873\\
B & 1 & $10^{6}$ & -1 & 4 & 1 & 0.25 & 0.1798 & 0.00111 & 0.5415 & 0.00401 & 1.000 & 0.2686 & 0.870\\
B & 1 & $10^{6}$ & -1 & 4 & 4 & 0.25 & 0.1994 & 0.00142 & 0.5451 & 0.00415 & 1.000 & 0.2535 & 0.922\\
B$^{L}$ & 1 & $10^{6}$ & -1 & 4 & 0 & 0.25 & 0.1729 & 0.00093 & 0.5561 & 0.00458 & 1.000 & 0.2742 & 0.895\\
C & 1 & $10^{6}$ & -0.25 & 1 & 0 & 0.02 & 0.1694 & 0.00058 & 0.5569 & 0.00415 & 1.000 & 0.2816 & 0.895\\
C & 1 & $10^{6}$ & -0.25 & 4 & 0 & 0.25 & 0.1694 & 0.00071 & 0.5576 & 0.00454 & 1.000 & 0.2788 & 0.880\\
D & 0.5 & $10^{6}$ & -0.5 & 4 & 0 & 0.25 & 0.0851 & 0.00034 & 0.2787 & 0.00226 & 0.995 & 0.1385 & 0.882\\
D & 0.5 & $10^{6}$ & -2 & 4 & 0 & 0.25 & 0.0948 & 0.00066 & 0.2585 & 0.00169 & 1.000 & 0.1318 & 0.902\\
\bottomrule
\end{tabular}}
\end{table}

\section{Sets of order \texorpdfstring{$p$}{p}: proof of Theorem 9}\label{sec:s-orderp}

Notation: $\bar u(x)=x^{\rho/\xi}$, $\varpi(x)=x^{-\tau/\xi}$, $S(v)=1+\sum_{q\le p}D_qv^q$. Integrating Assumption~2, $\bar F(x)=Cx^{-1/\xi}\{S(\bar u(x))+\bar r(x)\}$ with $|\bar r(x)|\le M(1+\tau)^{-1}x^{-\tau/\xi}$.

\begin{lemma}[coupling of order $p$]\label{lem:coupp}
Given $X_{n-K,n}=u>x_0$, let $Y_i$ be the relative excesses, $E^*_i=-\log\{\bar F(uY_i)/\bar F(u)\}$ and $w_i=\xi^{-1}\log Y_i$. There are $\varepsilon_0>0$, $M_2<\infty$ and polynomials $g_1,\dots,g_p$, $g_a$ of degree at most $a$ with $g_a(1)=0$ and coefficients polynomial in $(D_1,\dots,D_p,\rho)$, such that for $\bar u(u)+\varpi(u)\le\varepsilon_0$ the map $E^*\mapsto w$ is increasing and
\[
w_i=E^*_i+\sum_{a=1}^p\bar u^ag_a(e^{\rho E^*_i})+\varrho_i,\qquad\max_i|\varrho_i|\le M_2(\bar u^{p+1}+\varpi),\qquad\bar u=\bar u(u),\ \varpi=\varpi(u).
\]
Moreover $g_1(z)=D_1(z-1)$, and $\varepsilon_0$, $M_2$ depend continuously on $(\rho,\bar D,\bar M)$.
\end{lemma}

\begin{proof}
With $z(w)=e^{\rho w}\in(0,1]$, $E^*=w-h(w)+O(\varpi)$ uniformly in $w\ge0$, where $h(w)=\log S(\bar uz(w))-\log S(\bar u)$ is smooth with $\sup|h|+\sup|h'|\le c\bar u$. As in Lemma~\ref{lem:coupling}, $dE^*/dw=\{1+\sum_qD_q(1-q\rho)\bar u^qz^q+r\}/\{S(\bar uz)+\bar r\}=1+O(\bar u+\varpi)>0$, so the map is an increasing bijection of $[0,\infty)$. Put $w^{(0)}=E^*$ and $w^{(i+1)}=E^*+h(w^{(i)})$. Since $h$ is a contraction with constant $c\bar u\le1/2$, $|w-w^{(p)}|\le(c\bar u)^p|w-E^*|+2\cdot O(\varpi)=O(\bar u^{p+1}+\varpi)$. By induction on $i$, $w^{(i)}=E^*+\sum_{a\le p}\bar u^ag_a^{(i)}(z)+O(\bar u^{p+1})$ with $z=e^{\rho E^*}$ and $g^{(i)}_a$ a polynomial of degree at most $a$: if this holds for $i$, then $e^{\rho w^{(i)}}=z\{1+\sum_a\bar u^a\pi_a(z)\}+O(\bar u^{p+1})$ with $\deg\pi_a\le a$, so $(\bar ue^{\rho w^{(i)}})^q=\sum_{a\ge0}\bar u^{q+a}z^q\pi_{q,a}(z)$ with $\deg\pi_{q,a}\le a$; $\log S$ is a power series in its argument, so $h(w^{(i)})$ has the same form, the coefficient of $\bar u^b$ being a polynomial in $z$ of degree at most $b$. All $O(\cdot)$ are uniform because $z\in(0,1]$. At $E^*=0$ we have $w=0$, so $g_a(1)=0$. For $a=1$, $h(w)=D_1\bar u(z-1)+O(\bar u^2)$.
\end{proof}

\begin{proof}[Proof of Theorem 9(a): representation]
\emph{Step 1.} Let $u_j=X_{n-k_j,n}$ and $V^{*(j)}_i=E^*_{(i)}-E^*_{(k_j+1)}$. Given $u_j>x_0$, the $k_j$ larger observations divided by $u_j$ are an independent sample with survival function $\bar F(u_j\cdot)/\bar F(u_j)$, and Lemma~\ref{lem:coupp} applied at $u_j$ gives $V^{(j)}_i=V^{*(j)}_i+G_{\bar u_j}(V^{*(j)}_i)+\varrho^{(j)}_i$, with $G_v(e)=\sum_{a\le p}v^ag_a(e^{\rho e})$, $\bar u_j=\bar u(u_j)$ and $|\varrho^{(j)}_i|\le M_2\{\bar u_j^{p+1}+\varpi(u_j)\}$. By R\'enyi's representation the multiset $\{V^{*(j)}_i\}$ is an independent standard exponential sample of size $k_j$, independent of $E^*_{(k_j+1)}$, and $u_K$ is independent of all $E^*$; so conditionally on $(u_K,E^*_{(k_j+1)})$, $\bar u_j$ is fixed and $\{V^{*(j)}_i\}$ is an i.i.d.\ $\mathrm{Exp}(1)$ sample.

\emph{Step 2 (population bias).} For a working value $r$ and small $v\ge0$ let $\mathfrak B_r(v)=\Psi_r[\mathcal L\{E+G_v(E)\}]-1$, where for the law $Q$ of a variable $V$, $\Psi_r[Q]=\Psi(\E_QV,\E_Q\exp(rV/\E_QV))$ with $\Psi$ the polynomial of the proof of Theorem~1. Since $G_v$ is a polynomial in $v$ whose coefficients are bounded smooth functions of $E$, $\mathfrak B_r(v)=\sum_{a=1}^pB_a(r)v^a+O(v^{p+1})$, and $B_1(r)=D_1\beta(\rho,r)$ by the computation of $\ell(\rho,r)$ in the proof of Theorem~1 (with $\varepsilon=D_1v$).

\emph{Step 3 (stochastic part).} Fix $j$, $r$ and condition as in Step~1; write $k=k_j$, $v=\bar u_j$. For $c\in[1/2,2]$ let $F(c)=k^{-1}\sum_i\exp(rV_i/c)$ and $F^*(c)=k^{-1}\sum_i\exp(rV^*_i/c)$. Then $F(c)-F^*(c)=k^{-1}\sum_i\Delta_c(V^*_i)+O(v^{p+1}+\varpi)$ with $\Delta_c(e)=\exp[r\{e+G_v(e)\}/c]-\exp(re/c)$, and $\sup_{c,e}(|\Delta_c|+|\partial_c\Delta_c|)\le c'v$. Chebyshev's inequality applied at $c=1$ and to the $c$-derivative gives $\sup_c|k^{-1}\sum_i\Delta_c(V^*_i)-\E\Delta_c(E)|=O_P(k^{-1/2}v)$; likewise $\bar v-\bar v^*=\E G_v(E)+O_P(k^{-1/2}v)+O(v^{p+1}+\varpi)$, and $\sup_c|F^*(c)-\varphi_0(c)-\{F^*(1)-\varphi_0(1)\}|\le|c-1|O_P(k^{-1/2})$ with $\varphi_0(c)=(1-r/c)^{-1}$. Since $\bar v^*-1=O_P(k^{-1/2})$ and $\Psi$ is a polynomial, a second-order Taylor expansion around the population values gives
\[
k^{1/2}\{\hat\xi_j(r)-\hat\xi_j^*(r)\}/\xi=k^{1/2}\mathfrak B_r(v)+O_P(v)+O\{k^{1/2}(v^{p+1}+\varpi)\},
\]
each cross term being the product of an $O_P(k^{-1/2})$ fluctuation and an $O(v)$ shift.

\emph{Step 4 (from $\bar u_j$ to $\bar u_K$).} $u_j/u_K=Y_{(k_j+1)}$, so $\bar u_j=\bar u_K\theta_j$ with $\theta_j=\exp\{\rho w(d_j)\}$, $d_j=E^*_{(k_j+1)}=-\log t_j+O_P(K^{-1/2})$. By Lemma~\ref{lem:coupp}, with $x_j=t_j^{-\rho}$, $\theta_j=x_j\{1+\sum_{a\le p}\bar u_K^aP_a(x_j)\}\{1+O_P(K^{-1/2})+O(\bar u_K^{p+1}+\varpi)\}$ with $P_a$ polynomials of degree at most $a$. Therefore
\[
k_j^{1/2}\mathfrak B_{r_l}(\bar u_j)=K^{1/2}\sum_{q=1}^pt_j^{1/2-q\rho}c_{q,l}+O_P(\bar u_K)+O(K^{1/2}\bar u_K^{p+1}),
\]
where the coefficient of $x_j$ comes from $a=1$ in Step~2 only: $c_{1,l}=D_1\beta(\rho,r_l)\bar u_K\{1+\sum_a\bar u_K^aP_a(0)\}$, a common scalar multiple of $\beta(\rho,r_l)$; and $c_{q,l}=O(\bar u_K^q)$ for $q\ge2$. The sum is an element of $V_p(\rho)$. The relative error $O_P(K^{-1/2})$ of $\theta_j$ contributes $K^{1/2}\bar u_K\,O_P(K^{-1/2})=O_P(\bar u_K)$, and the rounding of $k_j$ is negligible.

\emph{Step 5.} $\bar u(X_{n-K,n})=O_P(\bar u_n)$ and $\varpi(X_{n-K,n})=O_P(\varpi_n)$ as in the proof of Theorem~1. This proves the representation.

\emph{Coverage.} At the true $\rho$, the coefficient functional $a_p(\rho)$ of $d$ annihilates $V_p(\rho)$, and $(I-P^{(p)}_\rho)W$ annihilates $d$ and $V_p(\rho)$. So the pivot is $a_p(\rho)^{\rm T}(T^*+R)$ and $J_p(\rho)=\{\xi/\hat\xi_p(\rho)\}^2\|(I-P_\rho^{(p)})W(T^*+R)\|^2$, whatever $\mu_n$ is. The proof of Theorem~2 applies with $N-2$ replaced by $N-n_p$.
\end{proof}

\begin{proof}[Proof of Theorem 9(b)]
The proof of Theorem~3 applies: the remainders of Lemma~\ref{lem:coupp} and of Steps 1--5 are bounded by constants depending continuously on $(\rho,\bar D,\bar M)$, and over $\Hclass_p$, $\bar u_n\le c(n/K)^{\rho_{\rm hi}}$ and $\varpi_n\le c(n/K)^{-\tau_*}$ uniformly, so $K^{1/2}(\bar u_n^{p+1}+\varpi_n)\le c'K^{1/2}(n/K)^{-\tau^\circ_p}\to0$.
\end{proof}

\begin{lemma}[non-degeneracy of order $p$]\label{lem:Np}
(a) For $m\ge p+1$ distinct thresholds the vectors $(t_j^{-q\rho})_{j\le m}$, $q=0,\dots,p$, are linearly independent for every $\rho<0$. (b) For $m\ge2p+1$, $\kappa_p:=\inf_{\rho,\rho'\in\cR}\operatorname{dist}_W\{d,V_p(\rho)+V_p(\rho')\}>0$, where $\operatorname{dist}_W$ is the distance in the norm $x\mapsto\|Wx\|$.
\end{lemma}

\begin{proof}
\emph{Zero counting.} A real function $f\not\equiv0$ on $\R$ with $\prod_{k=1}^n(D-\mu_k)f=0$, $\mu_k$ real, has at most $n-1$ zeros. For $n=1$, $f=ce^{\mu v}$. If the claim holds for $n-1$ and $f$ has $z$ zeros, then $e^{-\mu_nv}f$ has $z$ zeros, its derivative has at least $z-1$ by Rolle's theorem, and $g=(D-\mu_n)f=e^{\mu_nv}D(e^{-\mu_nv}f)$ solves the equation of order $n-1$; if $g\equiv0$ then $f=ce^{\mu_nv}$ has no zero, and otherwise $z-1\le n-2$. Part (a) follows with $\mu=(0,-\rho,\dots,-p\rho)$ in the variable $v=\log t$.

\emph{A continuous basis.} For $\lambda=(\lambda_1,\dots,\lambda_n)\in[a,b]^n$, $0<a<b$, let $h_i(v;\lambda)$ be the divided difference of $\lambda\mapsto e^{\lambda v}$ at the nodes $\lambda_1,\dots,\lambda_i$. By the Hermite--Genocchi formula, $h_i(v;\lambda)=v^{i-1}\int_{\Delta_{i-1}}\exp\{v\sum_ks_k\lambda_k\}\,ds$, so $h_i$ and its $v$-derivatives are continuous in $(v,\lambda)$, also when nodes coincide. For distinct nodes $h_i$ is a combination of $e^{\lambda_kv}$, $k\le i$, and $(D-\lambda_1)h_i$ is the divided difference at $\lambda_2,\dots,\lambda_i$; by continuity, for all $\lambda$, $\prod_{k\le i}(D-\lambda_k)h_i=0$, and $\prod_{k<n}(D-\lambda_k)$ applied to $\sum_ic_ih_i$ leaves $c_ne^{\lambda_nv}$. Hence $h_1,\dots,h_n$ are linearly independent, and so are $1,h_1,\dots,h_n$, because $\prod_k(D-\lambda_k)$ maps the constant $c_0$ to $c_0\prod_k(-\lambda_k)\ne0$. Every combination $c_0+\sum_ic_ih_i$ solves $D\prod_k(D-\lambda_k)f=0$, so if it is not identically zero it has at most $n$ zeros. By Newton's interpolation formula, valid with repeated nodes, each $e^{\lambda_kv}$ belongs to $\operatorname{span}\{h_1,\dots,h_n\}$.

\emph{Compactness.} Take $n=2p$ and $\lambda=(-\rho,\dots,-p\rho,-\rho',\dots,-p\rho')\in[|\rho_{\rm hi}|,p|\rho_{\rm lo}|]^{2p}$, and evaluate at $v_j=\log t_j$, $j\le m$. Since $m\ge2p+1$ exceeds the number of zeros, the vectors $\vec1,h_1(v_\cdot;\lambda),\dots,h_{2p}(v_\cdot;\lambda)$ are linearly independent in $\R^m$ for every $\lambda$; their Gram determinant is continuous and positive on a compact set, so the Euclidean distance of $\vec1$ from $\operatorname{span}\{h_i(v_\cdot;\lambda)\}$ is at least some $\kappa^\circ>0$. Every element of $V_p(\rho)+V_p(\rho')$ has the form $\sum_le_l\otimes(t_j^{1/2}f_l(v_j))_j$ with $f_l\in\operatorname{span}\{h_i(\cdot;\lambda)\}$, and $d=\sum_le_l\otimes(t_j^{1/2})_j$. Hence the Euclidean distance of $d$ from $V_p(\rho)+V_p(\rho')$ is at least $(Lt_1)^{1/2}\kappa^\circ$, and $\kappa_p\ge\{Lt_1/\lambda_{\max}(\Sigma)\}^{1/2}\kappa^\circ$.
\end{proof}

For $p=1$ the argument also yields Lemma~1 of the paper, including the confluent case $\rho'=\rho$.

\begin{proof}[Proof of Theorem 9(c)]
Let $v\in V_p(\rho)$, $\rho'\in\cR$, $S'=WV_p(\rho')$ and $Q'$ the projection onto the orthogonal complement of $S'$. The coefficient of $d$ in the design $D_p(\rho')$ applied to $v$ is $a_p(\rho')^{\rm T}v=\langle Q'Wd,Q'Wv\rangle/\|Q'Wd\|^2$, and the residual is $Q'Wv-a_p(\rho')^{\rm T}v\cdot Q'Wd$. If $\phi$ is the angle between $Q'Wv$ and $Q'Wd$, then $|a_p(\rho')^{\rm T}v|=\|Q'Wv\||\cos\phi|/\|Q'Wd\|$ and $\|(I-P^{(p)}_{\rho'})Wv\|=\|Q'Wv\|\sin\phi$, while $\|Q'Wd\|\sin\phi\ge\operatorname{dist}(Q'Wd,Q'WV_p(\rho))=\operatorname{dist}_W\{d,V_p(\rho)+V_p(\rho')\}\ge\kappa_p$. Hence
\begin{equation}\label{eq:stab}
|a_p(\rho')^{\rm T}v|\le\kappa_p^{-1}\|(I-P^{(p)}_{\rho'})Wv\|\qquad(v\in V_p(\rho),\ \rho,\rho'\in\cR);
\end{equation}
if $Q'Wv=0$ both sides vanish. Now repeat the proof of Theorem~4 with $\Lambda_nb(\rho)$ replaced by $\mu_n\in V_p(\rho)$, $g$ by $a_p(\rho')^{\rm T}\mu_n$, $\Lambda_n\kappa(\rho',\rho)$ by $\|(I-P^{(p)}_{\rho'})W\mu_n\|$ and $M$ by $1/\kappa_p$: for accepted $\rho'$, $\|(I-P^{(p)}_{\rho'})W\mu_n\|\le2S$ and $|K^{1/2}\{\hat\xi_p(\rho')/\xi-1\}|\le\bar\sigma_p\|Z\|+2S/\kappa_p$, whatever the size of $\mu_n$.
\end{proof}

\begin{proof}[Proof of Theorem 9(d)]
In the Gaussian limit $X\sim N(hd+\mu,\Sigma)$, $\mu\in V_p(\rho)$, at the true $\rho$ the pivot $\hat h_p(\rho)-h\sim N(0,\sigma_p(\rho)^2)$ and $J_{p,\infty}(\rho)\sim\chi^2_{N-n_p}$ are independent, as in the proof of Theorem~7, so the coverage is at least $1-\alpha$. For the length, \eqref{eq:stab} replaces the constant $M$ of the proof of Theorem~7: $\sup_{\rho,\mu}\E\,\mathrm{Leb}(C_{p,\infty})\le2c_1\bar\sigma_p+2\bar\sigma_pN^{1/2}+2\kappa_p^{-1}(c_2^{1/2}+N^{1/2})$.
\end{proof}

\emph{Validity in the local experiment of order $p$.} Under $\theta=(h,\rho,\Lambda)$ the survival function of the relative excesses is $y^{-1/\xi_K}\{1+\sum_q\eta_q(y^{q\rho/\xi_K}-1)\}$, $\eta_q=\Lambda_qK^{-1/2}$. The argument of Lemma~\ref{lem:coupp}, with all coefficients of order $K^{-1/2}$, gives $w_i=E^*_i+\sum_q\eta_q(e^{q\rho E^*_i}-1)+O(K^{-1})$ uniformly, and Steps 2--4 give $T=T^*+\mu_K+O_P(K^{-1/2})$ with $\mu_K\in V_p(\rho)$, its first component proportional to $b(\rho)$ (all terms are linear in $\eta$). The coverage argument then applies with $\xi_K$ in place of $\xi$.

\emph{Numerical checks} (\texttt{scripts/audit/higher\_order\_checks.py}, seed 9401). On samples from $U(t)=t^\xi(1+at^\rho)$ and the exact Pareto sample built from the same uniforms, the whitened norm of $T-T^*$ after projection onto $V_1(\rho)$ grew like $K^{1/2}\varepsilon^2$, while after projection onto $V_2(\rho)$ it was proportional to $\varepsilon$, as part (a) states. For the design of the paper ($m=5$, $t=1/16,\dots,1$, working values $-2,-0.5$; $81\times81$ grid of $\cR^2$): $\kappa_1=0.109$, $M_1=8.65\le1/\kappa_1=9.1$; $\kappa_2=0.0197$, $M_2=50.4\le1/\kappa_2=50.7$. The design has exactly the $2p+1=5$ thresholds needed for $p=2$.

\emph{Exploratory study of $C_2$.} Protocol \texttt{docs/manuscript/higher\_order\_validation\_protocol.md}, committed before the run; runner \texttt{scripts/audit/higher\_order\_validation.py}, seed 9501, \hoReps{} replications in each of \hoCells{} settings; all settings are reported in \texttt{reports/audit/higher\_order\_validation.json}. Samples are the $K+1$ largest order statistics, generated exactly from exponential spacings. Empty sets count as non-coverage.

\section{M\"untz distances and the proof of Theorem 10}\label{sec:s-price}

\begin{proof}[Proof of Lemma 2]
Under $E\sim\mathrm{Exp}(1)$, $\E\{E^ae^{-cE}\}=a!/(1+c)^{a+1}$ for $c>-1$. Hence, for $r,r'<0$, $\langle E-1,E-1\rangle=1$, $\langle E-1,a_r\rangle=(1-r)\{(1-r)^{-2}-(1-r)^{-1}\}=r/(1-r)$ and $\langle a_r,a_{r'}\rangle=(1-r)(1-r')/(1-r-r')-1=rr'/(1-r-r')$. With $r=-\lambda$, $\tilde a_k=a_{-\lambda_k}/\lambda_k$ and $f_0=-(E-1)$, all inner products among $(f_0,\tilde a_1,\dots,\tilde a_p)$ equal $1/(1+\lambda_i+\lambda_j)$ with $\lambda_0=0$: a Cauchy matrix with nodes $x_i=\lambda_i+1/2$. By Cauchy's determinant formula $\det[1/(x_i+x_j)]_{i,j\in I}=\prod_{i<j\in I}(x_i-x_j)^2/\prod_{i,j\in I}(x_i+x_j)$, and $\operatorname{dist}^2=\det G(0,\dots,p)/\det G(1,\dots,p)$, the ratio of Gram determinants. Adding the index $0$ multiplies the numerator by $\prod_k(\lambda_k-0)^2$ and the denominator by $(1+0)\prod_k(1+\lambda_k)^2$. Since $\langle t^a,t^b\rangle_{L^2[0,1]}=1/(1+a+b)$, the same Gram matrix is that of $(1,t^{\lambda_1},\dots,t^{\lambda_p})$.
\end{proof}

\emph{Confluent form.} If nodes coincide, replace $\operatorname{span}\{a_{-\lambda_k}\}$ by the span of the corresponding divided differences in $\lambda$ (for a double node $\lambda_1$: $a_{-\lambda_1}$ and $\partial_\lambda a_{-\lambda}|_{\lambda_1}$). The Gram matrix of $(E-1,$ divided differences$)$ is the limit of the Gram matrices for distinct nodes, by dominated convergence, and the divided differences span the limit space, so the distance is continuous in $\lambda$ and the product formula holds for multisets. In particular, the distance from $E-1$ to $\operatorname{span}\{a_\rho,\partial_\rho a_\rho,a_{2\rho},\dots,a_{p\rho}\}$ is $1/\{s(\rho)\prod_{q\le p}s(q\rho)\}$, and to $\operatorname{span}\{a_{q\rho},\partial a_{q\rho}:q\le p\}$ it is $1/\prod_{q\le p}s(q\rho)^2$. These values were checked with 50-digit arithmetic for $\rho\in\{-0.5,-0.75,-1,-2\}$ and $p\le3$ (\texttt{scripts/final/muntz\_exp\_checks.py}).

\begin{proof}[Proof of Theorem 10]
\emph{Local asymptotic normality.} As in the proof of Theorem~6, with $\delta=hK^{-1/2}$ and $a_\theta=\sum_q\Lambda_qa_{q\rho}$, which is bounded with bounded derivatives,
\[
\log\frac{d\Prob_\theta}{d\Prob_0}=\Delta_K\{h(E-1)+a_\theta\}-\tfrac12\|h(E-1)+a_\theta\|^2+o_P(1)
\]
under the Pareto law $\Prob_0$, jointly for finitely many $\theta$; the expansion uses only that $a_\theta$ is bounded with bounded first and second derivatives and that $\E\{Ea_\theta'(E)\}=\langle E-1,a_\theta\rangle$, which holds for each $a_{q\rho}$ by integration by parts.

\emph{Two points and integration.} The argument of Theorem~6 gives, for every $h$, $\liminf_K\Prob_0(\xi_{K,h}\in C_K)\ge\Phi\{z_{1-\alpha}-D(h)\}$, where $D(h)=\inf\|h(E-1)+\sum_q\Lambda^*_qa_{q\rho^*}\|$ over $(\rho^*,\Lambda^*)\in\cR\times\R^p$ (for each $h$ the bound holds at every such point, hence at the infimum). Since the infimum over $\Lambda^*$ is a projection, $D(h)=|h|\inf_{\rho^*\in\cR}\operatorname{dist}(E-1,\operatorname{span}\{a_{q\rho^*}:q\le p\})=|h|/\max_{\rho^*\in\cR}\prod_qs(q\rho^*)$ by Lemma~2 with $\lambda_q=q|\rho^*|$. Each $s(q\rho^*)=1+1/(q|\rho^*|)$ decreases in $|\rho^*|$, so the maximum is at $\rho_{\rm hi}$. By Fubini's and Fatou's theorems, $\liminf K^{1/2}\E_0\mathrm{Leb}(\log C_K)\ge\int\Phi(z_{1-\alpha}-|h|/\Pi)\,dh=\ell_\alpha\Pi$, $\Pi=\prod_qs(q\rho_{\rm hi})$, because $\int_{\R}\Phi(z-|h|/\Pi)dh=2\Pi\int_{-\infty}^z\Phi(w)dw=2\Pi\{z\Phi(z)+\phi(z)\}$.

\emph{Known $\rho$.} The infimum is then over $\Lambda^*$ only, giving $\ell_\alpha\prod_qs(q\rho)$. The $(1,1)$ entry of the inverse of the Gram matrix of $(E-1,a_\rho,\dots,a_{p\rho})$ is $1/\operatorname{dist}(E-1,\operatorname{span}\{a_{q\rho}\})^2=\prod_qs(q\rho)^2$.

\emph{All orders.} If $C_K$ is valid in every local experiment of order $p$, the bound holds for every $p$, and $\prod_{q\le p}s(q\rho_{\rm hi})=\prod_{q\le p}\{1+1/(q|\rho_{\rm hi}|)\}\to\infty$ because $\sum_q1/q=\infty$. More precisely the product equals $\Gamma(p+1+1/\gamma)/\{\Gamma(1+1/\gamma)\Gamma(p+1)\}\sim p^{1/\gamma}/\Gamma(1+1/\gamma)$, $\gamma=|\rho_{\rm hi}|$.
\end{proof}

\section{Realistic sample sizes: exploratory study}\label{sec:s-realistic}

Protocol \texttt{protocols/realistic\_n\_protocol.md} of the code supplement, committed on 2026-11-23 before any run, with the interpretations of under-specified items in \texttt{protocols/realistic\_n\_protocol\_notes.md}, written before the run; runner \texttt{scripts/final/realistic\_n\_study.py}, seed 9701, \rnReps{} replications per setting. \textbf{Exploratory}. Families: Burr with $\rho\in\{-0.5,-1,-2\}$ and Fr\'echet with $\xi\in\{0.5,1\}$; $|t_2|$ and $|t_4|$; outside the class: survival function $x^{-1}(1+x^{-0.5}+x^{-0.8})/3$ (free third-order exponent), $U(t)=t(1+t^{-1/2}\log t)$ (logarithmic term), Burr with $\rho=-0.25$; a mixture $0.5\,$Pareto$(1)+0.5\,$Pareto$(1/2)$, which is in fact in the class with $\rho=-1$; and the exact Pareto law, added before the run to evaluate the Pareto-law bound. Empty sets count as non-coverage. Columns: coverage and median length ($\xi$ scale) of $C$ and $C_2$; coverage of the order-1 interval at the true $\rho$ (not computed for $\rho\notin\cR$), of the Hill interval at $K$, of the extended-Pareto interval with $\rho=-1$, and of the snooping interval $H^S$. Nominal $0.90$.

{\scriptsize\setlength{\tabcolsep}{3pt}
\begin{longtable}{lrrrrrrrrrr}
\caption{Realistic sample sizes (exploratory); settings with $n=10^3$, $\kappa=0.5$ omitted (smallest threshold $k=1$). Nominal $0.90$.}\label{tab:realistic}\\
\toprule
family & $n$ & $\kappa$ & \multicolumn{2}{c}{$C$} & \multicolumn{2}{c}{$C_2$} & known $\rho$ & Hill & EPD$_{-1}$ & $H^S$\\
 & & & cov & med & cov & med & cov & cov & cov & cov\\
\midrule
\endhead
burr-0.5-xi0.5 & 1000 & 0.65 & 0.945 & 0.727 & 0.953 & 0.818 & 0.881 & 0.267 & 0.876 & 0.935\\
burr-0.5-xi0.5 & 1000 & 0.8 & 0.945 & 0.433 & 0.933 & 1.292 & 0.761 & 0.000 & 0.751 & 0.019\\
burr-0.5-xi0.5 & 10000 & 0.5 & 0.940 & 0.681 & 0.960 & 0.888 & 0.910 & 0.791 & 0.910 & 0.928\\
burr-0.5-xi0.5 & 10000 & 0.65 & 0.946 & 0.282 & 0.963 & 0.762 & 0.884 & 0.096 & 0.848 & 0.983\\
burr-0.5-xi0.5 & 10000 & 0.8 & 0.933 & 0.233 & 0.919 & 0.309 & 0.723 & 0.000 & 0.385 & 0.000\\
burr-0.5-xi0.5 & 100000 & 0.5 & 0.943 & 0.314 & 0.949 & 0.944 & 0.896 & 0.823 & 0.897 & 0.977\\
burr-0.5-xi0.5 & 100000 & 0.65 & 0.946 & 0.133 & 0.952 & 0.281 & 0.896 & 0.006 & 0.802 & 1.000\\
burr-0.5-xi0.5 & 100000 & 0.8 & 0.941 & 0.132 & 0.921 & 0.125 & 0.624 & 0.000 & 0.011 & 0.000\\
burr-0.5-xi1 & 1000 & 0.65 & 0.946 & 1.421 & 0.960 & 1.616 & 0.876 & 0.261 & 0.873 & 0.934\\
burr-0.5-xi1 & 1000 & 0.8 & 0.941 & 0.861 & 0.939 & 2.567 & 0.747 & 0.000 & 0.742 & 0.011\\
burr-0.5-xi1 & 10000 & 0.5 & 0.942 & 1.376 & 0.956 & 1.601 & 0.905 & 0.798 & 0.902 & 0.932\\
burr-0.5-xi1 & 10000 & 0.65 & 0.938 & 0.566 & 0.957 & 1.545 & 0.876 & 0.087 & 0.841 & 0.984\\
burr-0.5-xi1 & 10000 & 0.8 & 0.934 & 0.468 & 0.921 & 0.614 & 0.726 & 0.000 & 0.383 & 0.000\\
burr-0.5-xi1 & 100000 & 0.5 & 0.934 & 0.633 & 0.955 & 1.910 & 0.890 & 0.797 & 0.884 & 0.975\\
burr-0.5-xi1 & 100000 & 0.65 & 0.942 & 0.265 & 0.940 & 0.563 & 0.892 & 0.009 & 0.797 & 0.999\\
burr-0.5-xi1 & 100000 & 0.8 & 0.941 & 0.263 & 0.908 & 0.248 & 0.608 & 0.000 & 0.011 & 0.000\\
burr-1-xi0.5 & 1000 & 0.65 & 0.943 & 0.731 & 0.958 & 0.882 & 0.905 & 0.874 & 0.905 & 0.910\\
burr-1-xi0.5 & 1000 & 0.8 & 0.963 & 0.338 & 0.960 & 1.305 & 0.899 & 0.254 & 0.895 & 0.974\\
burr-1-xi0.5 & 10000 & 0.5 & 0.935 & 0.678 & 0.960 & 0.889 & 0.896 & 0.889 & 0.895 & 0.913\\
burr-1-xi0.5 & 10000 & 0.65 & 0.930 & 0.276 & 0.960 & 0.761 & 0.902 & 0.872 & 0.901 & 0.981\\
burr-1-xi0.5 & 10000 & 0.8 & 0.974 & 0.139 & 0.966 & 0.300 & 0.901 & 0.024 & 0.898 & 0.998\\
burr-1-xi0.5 & 100000 & 0.5 & 0.936 & 0.315 & 0.960 & 0.949 & 0.892 & 0.900 & 0.892 & 0.974\\
burr-1-xi0.5 & 100000 & 0.65 & 0.940 & 0.126 & 0.956 & 0.281 & 0.895 & 0.879 & 0.896 & 0.999\\
burr-1-xi0.5 & 100000 & 0.8 & 0.979 & 0.064 & 0.958 & 0.113 & 0.903 & 0.000 & 0.903 & 1.000\\
burr-1-xi1 & 1000 & 0.65 & 0.949 & 1.496 & 0.959 & 1.664 & 0.903 & 0.855 & 0.903 & 0.923\\
burr-1-xi1 & 1000 & 0.8 & 0.950 & 0.678 & 0.950 & 2.590 & 0.895 & 0.237 & 0.890 & 0.964\\
burr-1-xi1 & 10000 & 0.5 & 0.948 & 1.349 & 0.954 & 1.606 & 0.904 & 0.908 & 0.903 & 0.908\\
burr-1-xi1 & 10000 & 0.65 & 0.935 & 0.547 & 0.965 & 1.514 & 0.896 & 0.872 & 0.897 & 0.983\\
burr-1-xi1 & 10000 & 0.8 & 0.964 & 0.278 & 0.951 & 0.599 & 0.892 & 0.035 & 0.890 & 0.999\\
burr-1-xi1 & 100000 & 0.5 & 0.940 & 0.636 & 0.959 & 1.938 & 0.914 & 0.899 & 0.914 & 0.977\\
burr-1-xi1 & 100000 & 0.65 & 0.933 & 0.250 & 0.953 & 0.553 & 0.895 & 0.873 & 0.894 & 0.998\\
burr-1-xi1 & 100000 & 0.8 & 0.977 & 0.128 & 0.957 & 0.225 & 0.893 & 0.000 & 0.893 & 1.000\\
burr-2-xi0.5 & 1000 & 0.65 & 0.946 & 0.748 & 0.962 & 0.824 & 0.907 & 0.893 & 0.913 & 0.901\\
burr-2-xi0.5 & 1000 & 0.8 & 0.938 & 0.351 & 0.963 & 1.269 & 0.896 & 0.881 & 0.899 & 0.971\\
burr-2-xi0.5 & 10000 & 0.5 & 0.942 & 0.689 & 0.963 & 0.845 & 0.898 & 0.903 & 0.903 & 0.912\\
burr-2-xi0.5 & 10000 & 0.65 & 0.944 & 0.275 & 0.962 & 0.748 & 0.908 & 0.907 & 0.904 & 0.981\\
burr-2-xi0.5 & 10000 & 0.8 & 0.938 & 0.132 & 0.955 & 0.299 & 0.892 & 0.882 & 0.894 & 0.998\\
burr-2-xi0.5 & 100000 & 0.5 & 0.953 & 0.315 & 0.962 & 0.954 & 0.907 & 0.913 & 0.917 & 0.976\\
burr-2-xi0.5 & 100000 & 0.65 & 0.927 & 0.126 & 0.959 & 0.280 & 0.892 & 0.901 & 0.895 & 1.000\\
burr-2-xi0.5 & 100000 & 0.8 & 0.938 & 0.052 & 0.960 & 0.113 & 0.890 & 0.873 & 0.901 & 1.000\\
burr-2-xi1 & 1000 & 0.65 & 0.939 & 1.534 & 0.960 & 1.704 & 0.903 & 0.903 & 0.901 & 0.900\\
burr-2-xi1 & 1000 & 0.8 & 0.943 & 0.706 & 0.965 & 2.582 & 0.907 & 0.879 & 0.906 & 0.965\\
burr-2-xi1 & 10000 & 0.5 & 0.944 & 1.360 & 0.968 & 1.528 & 0.907 & 0.903 & 0.908 & 0.906\\
burr-2-xi1 & 10000 & 0.65 & 0.935 & 0.555 & 0.965 & 1.523 & 0.897 & 0.904 & 0.900 & 0.981\\
burr-2-xi1 & 10000 & 0.8 & 0.931 & 0.265 & 0.959 & 0.597 & 0.899 & 0.881 & 0.901 & 0.998\\
burr-2-xi1 & 100000 & 0.5 & 0.936 & 0.634 & 0.953 & 1.930 & 0.901 & 0.897 & 0.901 & 0.966\\
burr-2-xi1 & 100000 & 0.65 & 0.937 & 0.252 & 0.955 & 0.558 & 0.903 & 0.897 & 0.904 & 0.999\\
burr-2-xi1 & 100000 & 0.8 & 0.938 & 0.105 & 0.965 & 0.225 & 0.896 & 0.882 & 0.890 & 1.000\\
frechet-xi0.5 & 1000 & 0.65 & 0.943 & 0.742 & 0.959 & 0.850 & 0.918 & 0.891 & 0.917 & 0.908\\
frechet-xi0.5 & 1000 & 0.8 & 0.948 & 0.343 & 0.956 & 1.273 & 0.896 & 0.663 & 0.894 & 0.975\\
frechet-xi0.5 & 10000 & 0.5 & 0.940 & 0.681 & 0.964 & 0.861 & 0.908 & 0.897 & 0.907 & 0.910\\
frechet-xi0.5 & 10000 & 0.65 & 0.927 & 0.275 & 0.967 & 0.750 & 0.889 & 0.890 & 0.887 & 0.981\\
frechet-xi0.5 & 10000 & 0.8 & 0.942 & 0.133 & 0.952 & 0.298 & 0.882 & 0.497 & 0.882 & 1.000\\
frechet-xi0.5 & 100000 & 0.5 & 0.938 & 0.318 & 0.960 & 0.981 & 0.894 & 0.905 & 0.894 & 0.973\\
frechet-xi0.5 & 100000 & 0.65 & 0.936 & 0.126 & 0.952 & 0.279 & 0.890 & 0.892 & 0.891 & 1.000\\
frechet-xi0.5 & 100000 & 0.8 & 0.962 & 0.054 & 0.961 & 0.113 & 0.895 & 0.153 & 0.896 & 1.000\\
frechet-xi1 & 1000 & 0.65 & 0.941 & 1.471 & 0.953 & 1.498 & 0.910 & 0.884 & 0.908 & 0.902\\
frechet-xi1 & 1000 & 0.8 & 0.944 & 0.691 & 0.963 & 2.558 & 0.903 & 0.700 & 0.901 & 0.975\\
frechet-xi1 & 10000 & 0.5 & 0.936 & 1.365 & 0.953 & 1.593 & 0.893 & 0.897 & 0.894 & 0.910\\
frechet-xi1 & 10000 & 0.65 & 0.940 & 0.551 & 0.963 & 1.534 & 0.901 & 0.892 & 0.903 & 0.982\\
frechet-xi1 & 10000 & 0.8 & 0.959 & 0.266 & 0.960 & 0.600 & 0.903 & 0.450 & 0.903 & 1.000\\
frechet-xi1 & 100000 & 0.5 & 0.940 & 0.630 & 0.964 & 1.910 & 0.894 & 0.896 & 0.893 & 0.977\\
frechet-xi1 & 100000 & 0.65 & 0.939 & 0.251 & 0.962 & 0.564 & 0.892 & 0.891 & 0.892 & 0.998\\
frechet-xi1 & 100000 & 0.8 & 0.959 & 0.107 & 0.956 & 0.225 & 0.902 & 0.164 & 0.902 & 1.000\\
abs-t2 & 1000 & 0.65 & 0.940 & 0.729 & 0.954 & 0.814 & 0.900 & 0.814 & 0.897 & 0.903\\
abs-t2 & 1000 & 0.8 & 0.966 & 0.346 & 0.964 & 1.267 & 0.883 & 0.036 & 0.879 & 0.938\\
abs-t2 & 10000 & 0.5 & 0.939 & 0.681 & 0.956 & 0.796 & 0.897 & 0.895 & 0.896 & 0.903\\
abs-t2 & 10000 & 0.65 & 0.957 & 0.273 & 0.966 & 0.756 & 0.912 & 0.843 & 0.910 & 0.982\\
abs-t2 & 10000 & 0.8 & 0.973 & 0.156 & 0.960 & 0.298 & 0.901 & 0.001 & 0.900 & 0.992\\
abs-t2 & 100000 & 0.5 & 0.942 & 0.318 & 0.961 & 0.962 & 0.906 & 0.897 & 0.907 & 0.976\\
abs-t2 & 100000 & 0.65 & 0.932 & 0.125 & 0.961 & 0.279 & 0.893 & 0.836 & 0.891 & 0.999\\
abs-t2 & 100000 & 0.8 & 0.983 & 0.077 & 0.958 & 0.113 & 0.897 & 0.000 & 0.897 & 1.000\\
abs-t4 & 1000 & 0.65 & 0.934 & 0.350 & 0.954 & 0.416 & 0.846 & 0.062 & 0.834 & 0.907\\
abs-t4 & 1000 & 0.8 & 0.899 & 0.250 & 0.926 & 0.636 & 0.600 & 0.000 & 0.651 & 0.000\\
abs-t4 & 10000 & 0.5 & 0.955 & 0.335 & 0.961 & 0.424 & 0.918 & 0.727 & 0.911 & 0.922\\
abs-t4 & 10000 & 0.65 & 0.947 & 0.145 & 0.947 & 0.388 & 0.866 & 0.004 & 0.795 & 0.919\\
abs-t4 & 10000 & 0.8 & 0.873 & 0.145 & 0.902 & 0.159 & 0.548 & 0.000 & 0.159 & 0.000\\
abs-t4 & 100000 & 0.5 & 0.944 & 0.158 & 0.963 & 0.473 & 0.906 & 0.757 & 0.899 & 0.975\\
abs-t4 & 100000 & 0.65 & 0.947 & 0.070 & 0.938 & 0.140 & 0.887 & 0.000 & 0.730 & 0.990\\
abs-t4 & 100000 & 0.8 & 0.893 & 0.078 & 0.891 & 0.070 & 0.356 & 0.000 & 0.000 & 0.000\\
free3 & 1000 & 0.65 & 0.945 & 1.462 & 0.958 & 1.645 & 0.919 & 0.597 & 0.887 & 0.805\\
free3 & 1000 & 0.8 & 0.903 & 0.676 & 0.963 & 2.530 & 0.882 & 0.050 & 0.733 & 0.560\\
free3 & 10000 & 0.5 & 0.956 & 1.373 & 0.950 & 1.715 & 0.912 & 0.863 & 0.912 & 0.899\\
free3 & 10000 & 0.65 & 0.943 & 0.546 & 0.960 & 1.534 & 0.911 & 0.269 & 0.864 & 0.919\\
free3 & 10000 & 0.8 & 0.865 & 0.277 & 0.952 & 0.597 & 0.844 & 0.000 & 0.324 & 0.088\\
free3 & 100000 & 0.5 & 0.942 & 0.635 & 0.957 & 1.921 & 0.904 & 0.833 & 0.903 & 0.969\\
free3 & 100000 & 0.65 & 0.948 & 0.251 & 0.960 & 0.561 & 0.905 & 0.033 & 0.804 & 0.992\\
free3 & 100000 & 0.8 & 0.688 & 0.148 & 0.949 & 0.236 & 0.667 & 0.000 & 0.002 & 0.000\\
logterm & 1000 & 0.65 & 0.930 & 1.345 & 0.958 & 1.550 & 0.899 & 0.863 & 0.878 & 0.833\\
logterm & 1000 & 0.8 & 0.876 & 0.616 & 0.952 & 2.323 & 0.791 & 0.938 & 0.796 & 0.909\\
logterm & 10000 & 0.5 & 0.939 & 1.310 & 0.957 & 1.485 & 0.905 & 0.818 & 0.897 & 0.876\\
logterm & 10000 & 0.65 & 0.878 & 0.507 & 0.953 & 1.470 & 0.853 & 0.494 & 0.775 & 0.939\\
logterm & 10000 & 0.8 & 0.517 & 0.243 & 0.903 & 0.558 & 0.465 & 0.485 & 0.375 & 0.966\\
logterm & 100000 & 0.5 & 0.925 & 0.615 & 0.958 & 1.910 & 0.896 & 0.682 & 0.884 & 0.955\\
logterm & 100000 & 0.65 & 0.791 & 0.236 & 0.935 & 0.543 & 0.775 & 0.026 & 0.530 & 0.984\\
logterm & 100000 & 0.8 & 0.017 & 0.098 & 0.775 & 0.211 & 0.015 & 0.000 & 0.001 & 0.991\\
burr-0.25 & 1000 & 0.65 & 0.829 & 1.706 & 0.907 & 2.029 & -- & 0.000 & 0.474 & 0.119\\
burr-0.25 & 1000 & 0.8 & 0.632 & 1.378 & 0.774 & 2.918 & -- & 0.000 & 0.054 & 0.000\\
burr-0.25 & 10000 & 0.5 & 0.878 & 1.508 & 0.941 & 1.789 & -- & 0.078 & 0.728 & 0.925\\
burr-0.25 & 10000 & 0.65 & 0.732 & 0.751 & 0.875 & 1.653 & -- & 0.000 & 0.132 & 0.000\\
burr-0.25 & 10000 & 0.8 & 0.421 & 0.827 & 0.614 & 0.810 & -- & 0.000 & 0.000 & 0.000\\
burr-0.25 & 100000 & 0.5 & 0.867 & 0.690 & 0.934 & 2.059 & -- & 0.009 & 0.658 & 0.919\\
burr-0.25 & 100000 & 0.65 & 0.518 & 0.407 & 0.835 & 0.632 & -- & 0.000 & 0.004 & 0.000\\
burr-0.25 & 100000 & 0.8 & 0.021 & 0.369 & 0.332 & 0.435 & -- & 0.000 & 0.000 & 0.000\\
mixture & 1000 & 0.65 & 0.950 & 1.575 & 0.963 & 1.804 & 0.913 & 0.832 & 0.913 & 0.874\\
mixture & 1000 & 0.8 & 0.960 & 0.754 & 0.959 & 2.629 & 0.891 & 0.310 & 0.892 & 0.872\\
mixture & 10000 & 0.5 & 0.938 & 1.387 & 0.960 & 1.657 & 0.901 & 0.905 & 0.901 & 0.910\\
mixture & 10000 & 0.65 & 0.944 & 0.565 & 0.963 & 1.539 & 0.903 & 0.830 & 0.904 & 0.978\\
mixture & 10000 & 0.8 & 0.979 & 0.297 & 0.963 & 0.607 & 0.880 & 0.009 & 0.880 & 0.963\\
mixture & 100000 & 0.5 & 0.931 & 0.635 & 0.961 & 1.926 & 0.895 & 0.896 & 0.893 & 0.980\\
mixture & 100000 & 0.65 & 0.946 & 0.254 & 0.964 & 0.558 & 0.897 & 0.810 & 0.898 & 1.000\\
mixture & 100000 & 0.8 & 0.995 & 0.145 & 0.971 & 0.226 & 0.857 & 0.000 & 0.856 & 1.000\\
pareto & 1000 & 0.65 & 0.941 & 1.511 & 0.961 & 1.683 & 0.901 & 0.901 & 0.898 & 0.898\\
pareto & 1000 & 0.8 & 0.934 & 0.722 & 0.956 & 2.534 & 0.893 & 0.902 & 0.892 & 0.959\\
pareto & 10000 & 0.5 & 0.939 & 1.371 & 0.955 & 1.585 & 0.900 & 0.884 & 0.900 & 0.912\\
pareto & 10000 & 0.65 & 0.934 & 0.555 & 0.962 & 1.516 & 0.910 & 0.892 & 0.911 & 0.984\\
pareto & 10000 & 0.8 & 0.946 & 0.268 & 0.958 & 0.602 & 0.900 & 0.905 & 0.901 & 0.998\\
pareto & 100000 & 0.5 & 0.933 & 0.636 & 0.971 & 1.916 & 0.891 & 0.905 & 0.889 & 0.975\\
pareto & 100000 & 0.65 & 0.933 & 0.252 & 0.966 & 0.559 & 0.893 & 0.899 & 0.892 & 0.999\\
pareto & 100000 & 0.8 & 0.940 & 0.105 & 0.960 & 0.224 & 0.901 & 0.897 & 0.901 & 1.000\\
\bottomrule
\end{longtable}}

\bibliographystyle{spr-ims-nameyear}
\bibliography{references}